\documentclass[12pt,oneside]{amsart}
\usepackage[margin=1in]{geometry}
\usepackage{enumitem,verbatim}
\usepackage{microtype}
\allowdisplaybreaks

\usepackage{amsmath,amssymb,amsthm,mathtools}
\usepackage{graphicx}
\usepackage{tikz, tikz-cd}
\usetikzlibrary{decorations.markings, arrows.meta}
\tikzset{
    partial ellipse/.style args={#1:#2:#3}{
        insert path={+ (#1:#3) arc (#1:#2:#3)}
    }
}
\usetikzlibrary{decorations.pathmorphing}
\tikzset{snake it/.style={decorate, decoration=snake}}

\usepackage[hyphens]{url}
\usepackage[pdfusetitle]{hyperref}
\usepackage[nameinlink]{cleveref}
\usepackage{color}
\hypersetup{colorlinks,linkcolor=blue,citecolor=cyan}
\usepackage{physics}
\usepackage{bbm}
\usepackage{float}

\usepackage{alphabeta}

\newtheorem{thm}{Theorem}[section]
\newtheorem{mainthm}{Theorem}[section]

\newtheorem{cor}[thm]{Corollary}

\newtheorem{conj}[thm]{Conjecture}

\theoremstyle{definition}
\newtheorem{defn}[thm]{Definition}
\newtheorem{eg}[thm]{Example}

\newtheorem{rmk}[thm]{Remark}

\newcommand{\qbin}[2]{\begin{bmatrix}{#1}\\ {#2}\end{bmatrix}}

\definecolor{darkgreen}{rgb}{0,0.7,0}

\title{Knot holders for braided open books}
\author{Sunghyuk Park}
\address{Institute for Pure and Applied Mathematics, 
University of California, 
Los Angeles, 
Los Angeles, CA 90095, USA}
\email{\href{mailto:pshedron@gmail.com}{pshedron@gmail.com}}
\urladdr{\url{https://www.categorical.center}}


\begin{document}

\maketitle

\begin{abstract}
Braided open book decompositions of $S^3$ can be described by P-fibered braids, with their mutual braiding encoded combinatorially by Rampichini diagrams. 
We construct a canonical knot holder directly from the movie of band word presentations encoded by a Rampichini diagram. 
We use it to prove, for all P-fibered knots, the conjecture of [\href{https://arxiv.org/abs/2605.21382}{arXiv:2605.21382}] identifying flow loop counts in fibered knot complements with their quantum invariants. 
\end{abstract}

\tableofcontents

\section{Introduction}
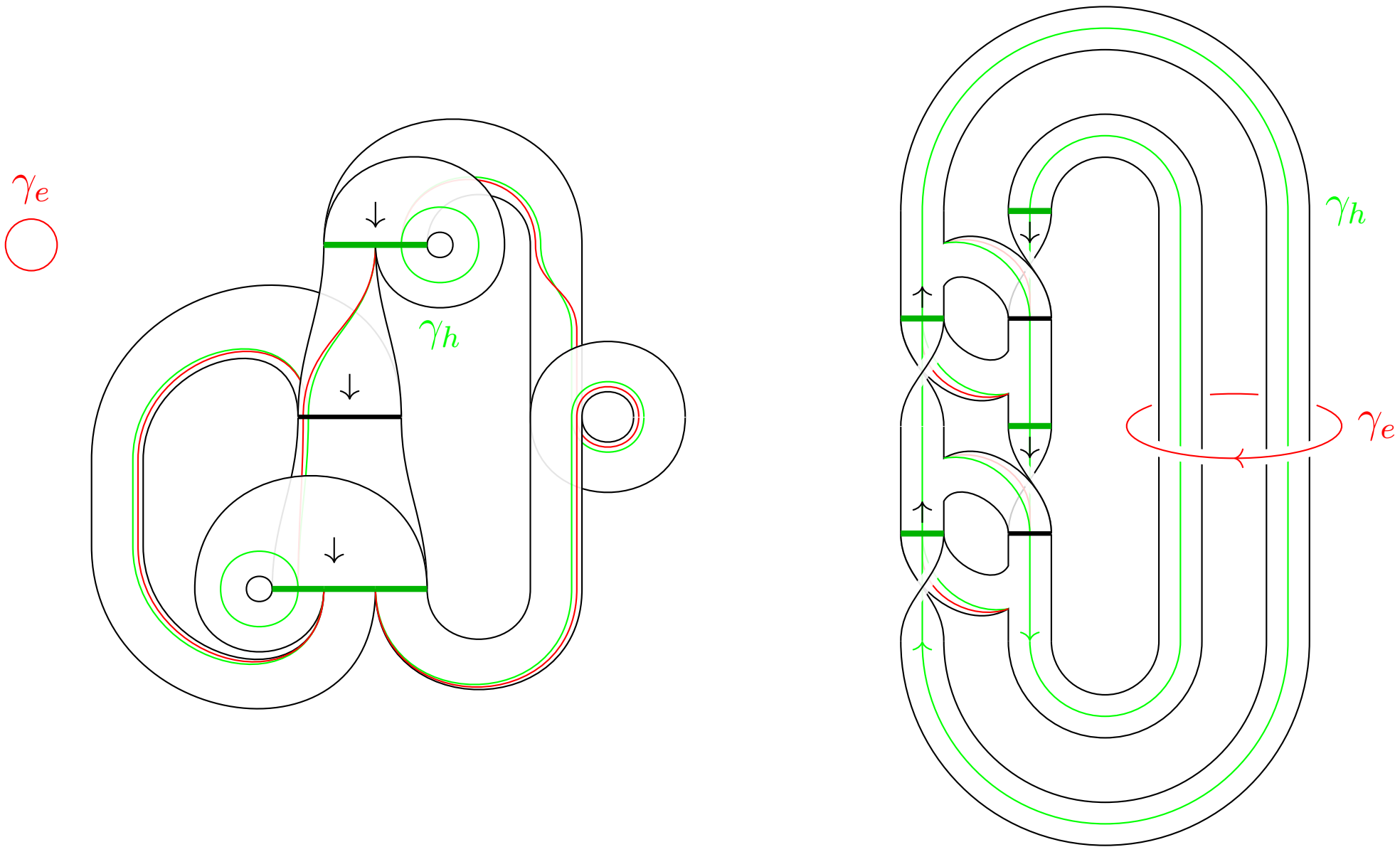
\begin{figure}[htbp]
\centering
\[
\vcenter{\hbox{
\begin{tikzpicture}[scale=0.8]
\begin{scope}[xscale=0.6]

\draw[green] (0.7, 2) to[out=-90, in=90] (0.5, 0);
\draw[red] (0.6, 2) to[out=-90, in=90] (0.5, 0);

\draw (0.5, 2) to[out=-90, in=90] (0, 0);
\draw (2.5, 2) to[out=-90, in=90] (3, 0);
\filldraw[white, opacity=0.9] (-1.5, 0) to[out=90, in=90] (3, 0) -- (0, 0) to[out=90, in=90] (-0.5, 0) -- cycle;
\draw (0, 0) to[out=-90, in=-90] (-0.5, 0) to[out=90, in=90] (0, 0);
\draw (1, 0) to[out=-90, in=-90] (-1.5, 0) to[out=90, in=90] (3, 0);
\draw (1, 0) to[out=-90, in=-90] (-2.5, 0.5) -- (-2.5, 1.5) to[out=90, in=90] (0.5, 2);
\draw (2, 0) to[out=-90, in=-90] (-3.5, 0.5) -- (-3.5, 1.5) to[out=90, in=90] (2.5, 2);

\draw[green] (1, 0) to[out=-92, in=-90] (-2.7, 0.5) -- (-2.7, 1.5) to[out=90, in=90] (0.7, 2);
\draw[red] (1, 0) to[out=-91, in=-90] (-2.6, 0.5) -- (-2.6, 1.5) to[out=90, in=90] (0.7, 2);

\filldraw[white, opacity=0.9] (1, 4) to[out=-90, in=90] (0.5, 2) -- (2.5, 2) to[out=90, in=-90] (2, 4) -- cycle;
\draw (1, 4) to[out=-90, in=90] (0.5, 2);
\draw (2, 4) to[out=-90, in=90] (2.5, 2);
\draw (1, 4) to[out=90, in=90] (6, 4) -- (6, 2) to[out=-90, in=-90] (7, 2);
\draw (3, 4) to[out=90, in=90] (5, 4) -- (5, 2) to[out=-90, in=-90] (8, 2);

\draw[green] (2, 4) to[out=-90, in=90] (0.7, 2);
\draw[red] (2, 4) to[out=-90, in=90] (0.6, 2);

\draw[green] (7.2, 2) to[out=-90, in=-90] (5.8, 2) -- (5.8, 3) to[out=90, in=-90] (5.2, 4) to[out=90, in=90] (2.5, 4);
\draw[red] (7.1, 2) to[out=-90, in=-90] (5.9, 2) -- (5.9, 3) to[out=90, in=-90] (5.1, 4) to[out=90, in=90] (2.5, 4);

\filldraw[white, opacity=0.9] (5, 0) -- (5, 2) to[out=90, in=90] (8, 2) -- (7, 2) to[out=90, in=90] (6, 2) -- (6, 0);
\draw (3, 0) to[out=-90, in=-90] (5, 0) -- (5, 2) to[out=90, in=90] (8, 2);
\draw (2, 0) to[out=-90, in=-90] (6, 0) -- (6, 2) to[out=90, in=90] (7, 2);
\filldraw[white, opacity=0.9] (1, 4) to[out=90, in=90] (4.5, 4) -- (3.5, 4) to[out=90, in=90] (3, 4) -- cycle;
\draw (3, 4) to[out=90, in=90] (3.5, 4) to[out=-90, in=-90] (3, 4);
\draw (1, 4) to[out=90, in=90] (4.5, 4) to[out=-90, in=-90] (2, 4);

\draw[green] (2, 0) to[out=-88, in=-90] (5.8, 0) -- (5.8, 2) to[out=90, in=90] (7.2, 2);
\draw[red] (2, 0) to[out=-89, in=-90] (5.9, 0) -- (5.9, 2) to[out=90, in=90] (7.1, 2);

\draw[green] (0.5, 0) to[out=90, in=90] (-1, 0) to[out=-90, in=-90] cycle;
\draw[green] (2.5, 4) to[out=90, in=90] (4, 4) to[out=-90, in=-90] cycle;
\node[green, below] at (3.25, 3.3){$\gamma_h$};

\draw[darkgreen, ultra thick] (0, 0) -- (1, 0);
\draw[darkgreen, ultra thick] (1, 0) -- (2, 0);
\draw[darkgreen, ultra thick] (2, 0) -- (3, 0);
\draw[very thick] (0.5, 2) -- (2.5, 2);
\draw[darkgreen, ultra thick] (1, 4) -- (3, 4);

\draw[->] (1.2, 0.6) -- (1.2, 0.3);
\draw[->] (1.5, 2.5) -- (1.5, 2.2);
\draw[->] (2, 4.5) -- (2, 4.2);


\end{scope}
\draw[red] (-2.8, 4) circle (0.3);
\node[red, above] at (-2.8, 4.3){$\gamma_e$};
\end{tikzpicture}
}}
\qquad\qquad
\vcenter{\hbox{
\begin{tikzpicture}[
    mid/.style={
        postaction={
            decorate,
            decoration={
                markings,
                mark=at position 0.5 with {\arrow{>}} 
            }
        }
    },
    midback/.style={
        postaction={
            decorate,
            decoration={
                markings,
                mark=at position 0.5 with {\arrow{<}} 
            }
        }
    },
]
\draw (1.3, 0) -- (1.3, 0.3) to[out=-150, in=-90] (0.3, 1);

\draw[green] (1.3, 0.3) to[out=-170, in=-90] (0.5, 1);
\draw[red] (1.3, 0.3) to[out=-160, in=-90] (0.5, 0.8) -- (0.5, 1);
\filldraw[white, opacity=0.8] (0.3, 0) to[out=90, in=-90] (0.7, 1) -- (0.3, 1) to[out=-90, in=90] (0.7, 0) -- cycle;

\draw[green, ->] (0.5, 0) -- (0.5, 4) to[out=90, in=180] (2.2, 5.7) to[out=0, in=90] (3.9, 4) -- (3.9, 0) to[out=-90, in=0] (2.2, -1.7) to[out=180, in=-90] (0.5, 0);
\draw[green, <-] (1.5, 0) -- (1.5, 4) to[out=90, in=180] (2.2, 4.7) to[out=0, in=90] (2.9, 4) -- (2.9, 0) to[out=-90, in=0] (2.2, -0.7) to[out=180, in=-90] (1.5, 0);

\draw (1.7, 0) -- (1.7, 1);
\draw (0.7, 0) to[out=90, in=-90] (0.3, 1);
\draw[white, line width=4, opacity=0.9] (0.3, 0) to[out=90, in=-90] (0.7, 1);
\draw (0.3, 0) to[out=90, in=-90] (0.7, 1);
\draw (1.3, 1) -- (1.3, 0.7) to[out=-120, in=-90] (0.7, 1);

\draw (1.3, 1) to[out=90, in=-90] (1.7, 2);
\draw[white, line width=4, opacity=0.9] (1.7, 1) to[out=90, in=-90] (1.3, 2);
\draw (1.7, 1) to[out=90, in=-90] (1.3, 2);
\draw (0.3, 1) -- (0.3, 2);

\draw[red] (0.7, 1.7) to[out=20, in=90] (1.5, 1.2) -- (1.5, 1);

\filldraw[white, opacity=0.8] (0.7, 1.7) to[out=30, in=90] (1.7, 1) -- (1.3, 1) to[out=90, in=60] (0.7, 1.3) -- cycle;
\draw (0.7, 1) -- (0.7, 1.3) to[out=60, in=90] (1.3, 1);
\draw (0.7, 2) -- (0.7, 1.7) to[out=30, in=90] (1.7, 1);

\draw[green] (0.7, 1.7) to[out=10, in=90] (1.5, 1);

\begin{scope}[shift={(0, 2)}]
    \draw (1.3, 0) -- (1.3, 0.3) to[out=-150, in=-90] (0.3, 1);

    \draw[green] (1.3, 0.3) to[out=-170, in=-90] (0.5, 1);
    \draw[red] (1.3, 0.3) to[out=-160, in=-90] (0.5, 0.8) -- (0.5, 1);
    \filldraw[white, opacity=0.8] (0.3, 0) to[out=90, in=-90] (0.7, 1) -- (0.3, 1) to[out=-90, in=90] (0.7, 0) -- cycle;
    \draw[green] (0.5, 0) -- (0.5, 1);
    
    \draw (1.7, 0) -- (1.7, 1);
    \draw (0.7, 0) to[out=90, in=-90] (0.3, 1);
    \draw[white, line width=4, opacity=0.9] (0.3, 0) to[out=90, in=-90] (0.7, 1);
    \draw (0.3, 0) to[out=90, in=-90] (0.7, 1);
    \draw (1.3, 1) -- (1.3, 0.7) to[out=-120, in=-90] (0.7, 1);
    
    \draw (1.3, 1) to[out=90, in=-90] (1.7, 2);
    \draw[white, line width=4, opacity=0.9] (1.7, 1) to[out=90, in=-90] (1.3, 2);
    \draw (1.7, 1) to[out=90, in=-90] (1.3, 2);
    \draw (0.3, 1) -- (0.3, 2);

    \draw[red] (0.7, 1.7) to[out=20, in=90] (1.5, 1.2) -- (1.5, 1);
    
    \filldraw[white, opacity=0.8] (0.7, 1.7) to[out=30, in=90] (1.7, 1) -- (1.3, 1) to[out=90, in=60] (0.7, 1.3) -- cycle;
    \draw (0.7, 1) -- (0.7, 1.3) to[out=60, in=90] (1.3, 1);
    \draw (0.7, 2) -- (0.7, 1.7) to[out=30, in=90] (1.7, 1);

    \draw[green] (0.7, 1.7) to[out=10, in=90] (1.5, 1);
\end{scope}

\draw (1.7, 4) to[out=90, in=180] (2.2, 4.5) to[out=0, in=90] (2.7, 4) -- (2.7, 0) to[out=-90, in=0] (2.2, -0.5) to[out=180, in=-90] (1.7, 0);
\draw (1.3, 4) to[out=90, in=180] (2.2, 4.9) to[out=0, in=90] (3.1, 4) -- (3.1, 0) to[out=-90, in=0] (2.2, -0.9) to[out=180, in=-90] (1.3, 0);
\draw (0.7, 4) to[out=90, in=180] (2.2, 5.5) to[out=0, in=90] (3.7, 4) -- (3.7, 0) to[out=-90, in=0] (2.2, -1.5) to[out=180, in=-90] (0.7, 0);
\draw (0.3, 4) to[out=90, in=180] (2.2, 5.9) to[out=0, in=90] (4.1, 4) -- (4.1, 0) to[out=-90, in=0] (2.2, -1.9) to[out=180, in=-90] (0.3, 0);

\draw[ultra thick, darkgreen] (0.3, 1) -- (0.7, 1);
\draw[ultra thick, darkgreen] (0.3, 3) -- (0.7, 3);
\draw[very thick] (1.3, 1) -- (1.7, 1);
\draw[ultra thick, darkgreen] (1.3, 2) -- (1.7, 2);
\draw[very thick] (1.3, 3) -- (1.7, 3);
\draw[ultra thick, darkgreen] (1.3, 4) -- (1.7, 4);

\draw[->] (0.5, 1.1) -- (0.5, 1.3);
\draw[->] (0.5, 3.1) -- (0.5, 3.3);
\draw[->] (1.5, 1.9) -- (1.5, 1.7);
\draw[->] (1.5, 3.9) -- (1.5, 3.7);

\draw[white, line width=4] (3.4, 2) [partial ellipse = 40 : -220 : 1.0 and 0.3];
\draw[red, mid] (3.4, 2) [partial ellipse = 40 : -220 : 1.0 and 0.3];
\draw[red] (3.4, 2) [partial ellipse = 77 : 103 : 1.0 and 0.3];
\node[red, right] at (4.4, 2){$\gamma_e$};
\node[green, right] at (4.1, 4){$\gamma_h$};

\end{tikzpicture}
}}
\]
\caption{Two knot holders for the figure-eight knot}
\label{fig:figure-eight-knot-holders}
\end{figure}

\addtocontents{toc}{\protect\setcounter{tocdepth}{1}}
Knot holders are certain branched surfaces that encode the dynamics of three-dimensional flows; they ``hold'' knotted periodic orbits, and hence the name. 
They were introduced by Birman and Williams \cite{BirmanWilliams} in their study of knotted periodic orbits of the suspension flow in fibered knot complements. 
In particular, they determined two explicit knot holders (shown in Figure~\ref{fig:figure-eight-knot-holders}) for the figure-eight knot complement.\footnote{Knotted periodic orbits can undergo bifurcations under an isotopy of the monodromy. As a result, knot holders for a fibered knot complement are not unique and depend on the specific choice of monodromy (as a diffeomorphism, not merely as a mapping class).} 
In this paper, we systematically study knot holders for a much bigger class of fibered knots, known as \emph{P-fibered knots}.\footnote{This is a big class of fibered knots; see Remark~\ref{rmk:Pfibered_large}. 
In fact, it is conjectured \cite[Conj.~B]{BodeHsueh} that all fibered knots are P-fibered.} 

Recently, knot holders have found applications in the study of quantum invariants. 
In recent work \cite{Park_flow-loop}, by counting knotted periodic orbits in the $\mathrm{GL}_1$-skein module, a two-variable series invariant $\Phi_{S^3 \setminus K}(x,q) \in \mathbb{Z}[q^{\pm 1}][[x]]$ for fibered knot complements was defined. 
It was then conjectured that this dynamically defined invariant agrees with the BPS $q$-series $\widehat{Z}_{S^3 \setminus K}(x,q)$ of the knot complement \cite{GukovManolescu, Par_inverted-state-sum}, an invariant coming from Verma modules of quantum $\mathrm{SL}_2$:
\begin{conj}[\cite{Park_flow-loop}]\label{conj:flow-loop-count-equals-BPS}
For any fibered knot $K$, 
\[
\widehat{Z}_{S^3 \setminus K}(x, q)
=
(-1)^{1+\lambda}
q^{g-\lambda}
x^{-\frac12 + g}
\Phi_{S^3 \setminus K}(x,q),
\]
where $\lambda$ and $g$ denote the Hopf invariant and the Seifert genus of $K$, respectively. 
\end{conj}

\begin{rmk}
While the right-hand side of the above equation is defined for every fibered knot, the left-hand side is currently defined only for ``nice'' knots \cite{Park_Thesis}, i.e., knots admitting certain nice diagrams.\footnote{
While it is conjectured \cite{OSSS} that the class of nice knots agrees with the class of fibered knots, it is currently not known whether all fibered knots are nice. 
All braid-homogeneous knots \cite{Par_inverted-state-sum}, as well as every fibered knot up to 15 crossings \cite{ParkNiceFiberedKnots} (checked up to 10 crossings in \cite{Par_inverted-state-sum} and up to 12 crossings in \cite{OSSS} earlier) are known to be nice. 
} 
For $K$ which is not yet known to be ``nice,'' the conjecture should be understood by taking the perturbative expansion of both sides, i.e., expansion near $\hbar = 0$ after substituting $q=e^{\hbar}$. 
The left-hand side of the above equation should then be understood as the Melvin--Morton--Rozansky (MMR) expansion $(x^{\frac12} - x^{-\frac12})\mathrm{MMR}_{K}(\hbar, x)$ of colored Jones polynomials, expanded into a power series in $x$ with coefficients in $\mathbb{Q}[[\hbar]]$. 
Note that we don't lose any information by taking the perturbative series, as the natural map $\mathbb{Z}[q^{\pm 1}] \overset{q=e^\hbar}{\hookrightarrow} \mathbb{Q}[[\hbar]]$ is injective. 
\end{rmk}

In the same work, it was shown that:
\begin{thm}[\cite{Park_flow-loop}]\label{thm:flow-loop-braid-homogeneous}
Conjecture~\ref{conj:flow-loop-count-equals-BPS} is true for all braid-homogeneous knots. 
\end{thm}
One of the key ideas for the proof was the observation that braid-homogeneous knots admit knot holders that are adapted to the knot diagram, allowing us to compare the two state sum models directly. 
The main motivation for this work is to extend that construction.

\subsection*{Summary of main results}
Our main result is a construction of a knot holder for each Rampichini diagram, which is a combinatorial way of describing P-fibered knots. 
As a corollary, we obtain a state sum model on a Rampichini diagram which computes the $\mathrm{GL}_1$-skein-valued flow loop count $\Phi_{S^3 \setminus K}(x,q)$ of any P-fibered knot $K$. 

We then use this state sum model to prove our main theorem:
\begin{mainthm}\label{mainthm:flow-loop-Pfibered}
Conjecture~\ref{conj:flow-loop-count-equals-BPS} is true for all P-fibered knots. 
\end{mainthm}
The idea of the proof of this theorem is similar in spirit to that of Theorem~\ref{thm:flow-loop-braid-homogeneous}: 
we show that the flow loop count can be seen as an inverted state sum of a state sum model \cite{Ito} for the MMR expansion coming from the Lawrence representation \cite{Lawrence} of the braid group. 
The mutual braiding coming from the P-fiberedness is used crucially. 

This theorem has a number of immediate consequences:  
\begin{cor}
The finiteness conjecture for MMR expansions of fibered knots \cite[Conj.~1]{Par_inverted-state-sum} is true for all P-fibered knots. 
\end{cor}
\begin{cor}
The Gukov--Manolescu conjecture \cite[Conj.~1.5 \& 1.6]{GukovManolescu} is true for all P-fibered knots. 
\end{cor}
\begin{cor}
The conjecture of \cite[Conj.~1.3]{OSSS} regarding the leading term of the BPS $q$-series for fibered knots is true for all P-fibered knots. 
\end{cor}

\subsection*{Organization of the paper}
In Section~\ref{sec:Rampichini}, we review the notion of P-fibered knots, focusing on its convenient combinatorial description in terms of Rampichini diagrams. 

Section~\ref{sec:Rampichini-knot-holders} contains the first main result of this paper: an algorithm constructing a canonical knot holder for each Rampichini diagram. 
We also give several worked examples where we use this algorithm to construct the knot holder, compute the $\mathrm{GL}_1$-skein-valued flow loop count $\Phi_{S^3 \setminus K}(x,q)$, and test Conjecture~\ref{conj:flow-loop-count-equals-BPS}. 

Section~\ref{sec:state-sum-Rampichini} explains how the state sum model on the resulting knot holder can be easily read off from the Rampichini diagram, and especially how it can be interpreted as a state sum on the strands of the Rampichini diagram itself. 

Finally, in Section~\ref{sec:proof-of-main-thm}, we compare the inverted version of the state sum model introduced in the previous section with the MMR expansion, via the Lawrence representation. 
This leads to the proof of Theorem~\ref{mainthm:flow-loop-Pfibered}.

\subsection*{Conventions}
There are slightly different conventions in the literature. 
In this paper, we follow the convention of Bode--Hirasawa \cite{BodeHirasawa}, where:
\begin{itemize}
\item The band (i.e., Birman--Ko--Lee \cite{BirmanKoLee}) generators go \emph{over} the intermediate strands. 
\item We read braid words from bottom to top. 
\item The strands are labeled in the \emph{clockwise} order. 
\item As $\varphi$ goes from $2\pi - \epsilon$ to $+\epsilon$, the labels get shifted by $i \mapsto i-1$. 
\item The product of the transpositions along horizontal slices of the Rampichini diagram gives the cyclic permutation $(1\;2\; \cdots\;n)$. 
\end{itemize}

\subsection*{Acknowledgements}
I would like to thank Hyun Kyu Kim for his hospitality during my stay at the Korea Institute for Advanced Study (KIAS) in the summer of 2026, when the main results of this paper were obtained. 
The final preparation of this manuscript was carried out while participating in the Fall 2026 Long Program on Quantum Topology, Character Varieties and Low-Dimensional Geometry at the Institute for Pure and Applied Mathematics (IPAM), which is supported by the National Science Foundation (Grant No. DMS-2422832). 
I am grateful to the IPAM staff for their hospitality and to the other participants in the program for stimulating conversations.

\subsection*{AI statement}
All mathematical results and proofs in this paper are the work of the author. 
AI tools (ChatGPT-5.6 and Claude Opus 5.5) were used solely to assist with literature searches, proofreading, writing Python code to generate Figures~\ref{fig:t_slices_movie}-\ref{fig:singular_leaves_movie}, and writing a Python program \cite{ParkPFiberedKnots} implementing the state sum model obtained from the main construction.

\addtocontents{toc}{\protect\setcounter{tocdepth}{2}}
\section{P-fibered braids and Rampichini diagrams}\label{sec:Rampichini}

The purpose of this section is to review the notion of P-fibered braids and their combinatorial description in terms of Rampichini diagrams. 
We refer the readers to \cite{Bode_BraidedOpenBooks, BodeHirasawa} for a comprehensive introduction and discussion. 

Before we begin, since it will be used throughout the paper, let us recall that the \emph{band generators}, also called \emph{Birman--Ko--Lee (BKL) generators} \cite{BirmanKoLee}, of the braid group $B_n$ on $n$ strands are given by
\[
a_{i,j}
=
\vcenter{\hbox{
\begin{tikzpicture}
\draw (-0.9, 0) -- (-0.9, 1);
\node at (-0.6, 0.5){\tiny $\cdots$};
\draw (-0.3, 0) -- (-0.3, 1);
\node[below] at (-0.9, 0){$1$};

\draw (2.4, 0) -- (2.4, 1);
\node at (2.1, 0.5){\tiny $\cdots$};
\draw (1.8, 0) -- (1.8, 1);
\node[below] at (2.4, 0){$n$};

\draw (0.3, 0) -- (0.3, 1);
\draw (1.2, 0) -- (1.2, 1);
\draw[white, line width=5] (1.5, 0) -- (1.5, 0.1) to[out=90, in=-90] (0, 0.9) -- (0, 1);
\draw (1.5, 0) -- (1.5, 0.1) to[out=90, in=-90] (0, 0.9) -- (0, 1);
\draw[white, line width=5] (0, 0) -- (0, 0.1) to[out=90, in=-90] (1.5, 0.9) -- (1.5, 1);
\draw (0, 0) -- (0, 0.1) to[out=90, in=-90] (1.5, 0.9) -- (1.5, 1);
\node at (0.75, 0.7){$\cdots$};
\node at (0.75, 0.3){$\cdots$};
\node[below] at (0, 0){$i$};
\node[below] at (1.5, 0){$j$};
\end{tikzpicture}
}}
,\quad 1\leq i < j \leq n. 
\]
Expressed in terms of Artin generators, 
\[
a_{i,j}^{\pm 1} = 
\sigma_i
\sigma_{i+1}
\cdots
\sigma_{j-2}
\sigma_{j-1}^{\pm 1}
\sigma_{j-2}^{-1}
\cdots
\sigma_{i+1}^{-1}
\sigma_i^{-1}.
\]
By convention, we also set $a_{j,i} := a_{i,j}$ whenever $j > i$. 
These band generators satisfy the following BKL relations:\footnote{In our convention, we always read braids from bottom to top.}
\begin{equation}\label{eqn:BKL1}
a_{i,j} a_{j,k} = a_{k,i} a_{i,j} = a_{j,k} a_{k,i},\quad \text{for any } i < j < k,
\end{equation}
and
\begin{equation}\label{eqn:BKL2}
a_{i,j} a_{k,l} = a_{k,l} a_{i,j},\quad \text{whenever } (i-k)(i-l)(j-k)(j-l) > 0.
\end{equation}
The first relation \eqref{eqn:BKL1} can be understood topologically by sliding a band over another, 
and the inequality in the second relation \eqref{eqn:BKL2} is equivalent to the condition that, on the unit disk with $n$ marked points on the boundary, labeled $1, \cdots, n$ in clockwise order, 
the arc connecting $i$ and $j$ and the arc connecting $k$ and $l$ inside the disk do not intersect. 

Following Rudolph's terminology \cite[Fig.~2]{Rudolph_QuasipositivePlumbing}, we call the relations \eqref{eqn:BKL1} and its conjugations ``slides'', and call the relations \eqref{eqn:BKL2} ``slips''.

\subsection{P-fibered braids}
Let $\operatorname{UConf}_n(\mathbb{C}) = \operatorname{Conf}_n(\mathbb{C})/S_n$ denote the unordered configuration space of $n$ distinct points in $\mathbb{C}$. 
A \emph{geometric braid} in $n$ strands is a loop $\{z_1(t), \cdots, z_n(t)\}$, $t\in S^1$, in $\operatorname{UConf}_n(\mathbb{C})$. 
Equivalently, a geometric braid $\{z_1(t), \cdots, z_n(t)\}$ corresponds to a loop of complex monic polynomials $g_t(u) := \prod_{1\leq j\leq n} (u - z_j(t))$, $t \in S^1$, with simple roots. 
\begin{defn}[\cite{Bode_Pfibered}]
We say that a geometric braid $B$ is \emph{P-fibered} if 
\[
\arg g : (\mathbb{C} \times S^1) \setminus B \rightarrow S^1
\]
is a fibration, where $g : (u, t) \mapsto g_t(u)$ is the corresponding loop of polynomials. 

A link is called \emph{P-fibered} if it can be presented as a closure of a P-fibered braid. 
\end{defn}
Note that any P-fibered link $L$ is automatically fibered, as one can extend the fibration above to a fibration $\pi : S^3 \setminus L \rightarrow S^1$ whose fibers are Seifert surfaces.\footnote{That is, if $A \subset S^3 \setminus L$ denotes the braid axis, then $S^3 \setminus (L \sqcup A) \cong (\mathbb{C} \times S^1) \setminus B$, and the extended fibers are simply the meridional disks in the tubular neighborhood of $A$.} 

\begin{rmk}\label{rmk:Pfibered_large}
P-fibered links form a large class of fibered links. 
It contains:
\begin{itemize}
\item every canonically fibered link, and in particular every alternating fibered link \cite[Thm.~1.3]{BodeHsueh}
\item closure of every T-homogeneous braid, and in particular every braid-homogeneous link \cite[Cor.~6.1]{Bode_BraidedOpenBooks}
\item every fibered link with braid index $\leq 3$ \cite[Thm.~1.2]{Bode_BraidedOpenBooks}
\item every fibered knot with crossing number $\leq 13$ \cite{ParkPFiberedKnots}
\end{itemize}
It is conjectured \cite[Conj.~B]{BodeHsueh} that all fibered links are actually P-fibered. 
\end{rmk}

\begin{rmk}
While the terminology ``P-fibered'' was first used by Bode \cite{Bode_Pfibered}, equivalent notions had appeared earlier. 
In particular, Rudolph \cite{Rudolph_TotallyBraided, Rudolph_MutuallyBraided} introduced totally/mutually braided open book structures, while Morton and Rampichini \cite{MortonRampichini} studied generalized exchangeability and its description in terms of band presentations. 
These two notions were shown to be equivalent by Rampichini \cite{Rampichini_MutuallyBraided}, and Bode \cite{Bode_BraidedOpenBooks} subsequently showed the equivalence with P-fiberedness. 
\end{rmk}

In the rest of this subsection, we briefly review how to visualize the fibration $\pi : S^3 \setminus L \rightarrow S^1$ of the complement of a P-fibered link $L$. 

\begin{figure}[htbp]
\centering
\includegraphics[width=1.0\linewidth]{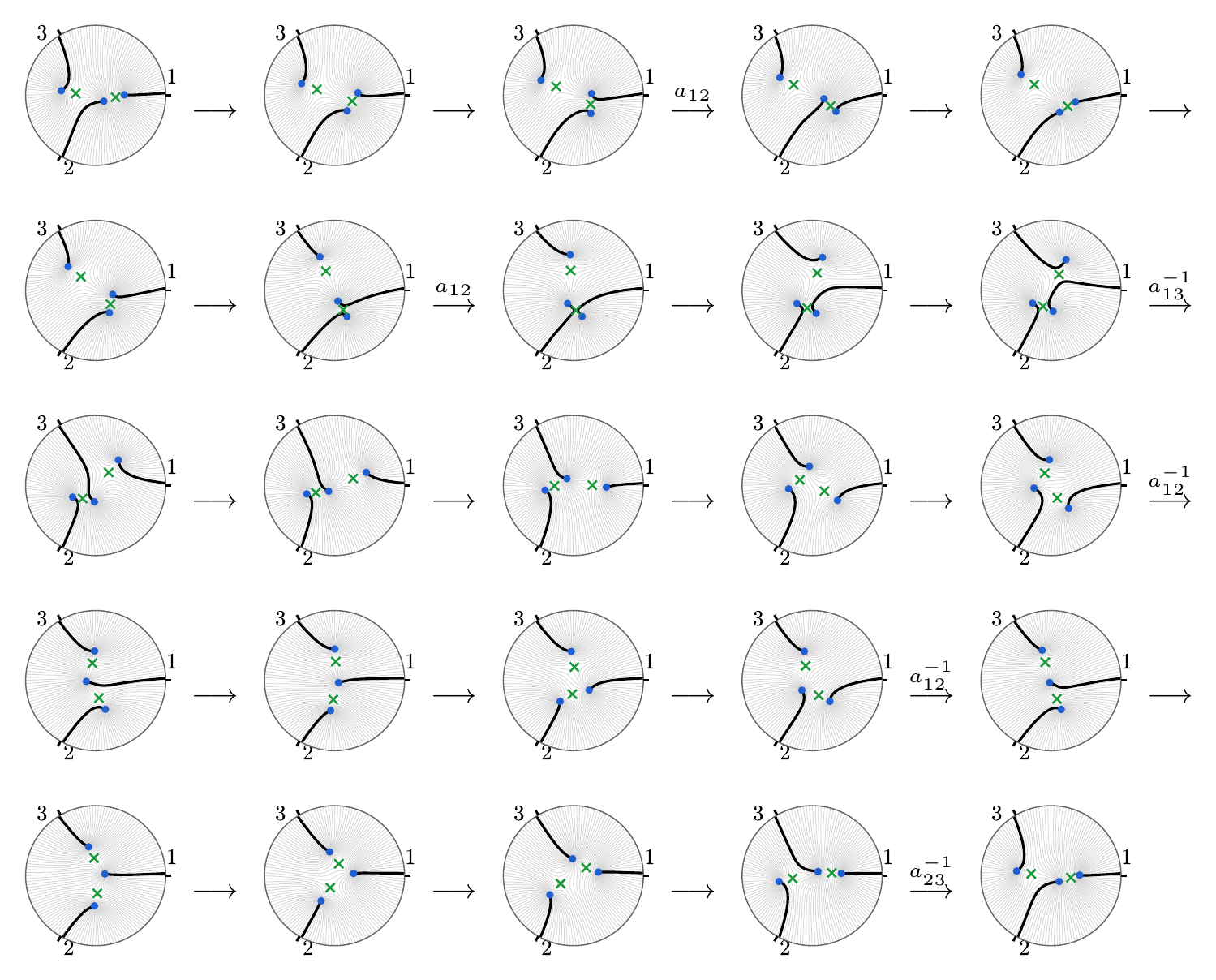}
\caption{The fiber $\pi^{-1}(\varphi)$ at fixed $\varphi$ ($\varphi = +\epsilon$ for some small $\epsilon>0$ in this example) of a P-fibered braid realizing $\mathbf{8}_{20}$, at various $t$-slices; the blue points are the roots of $g_t$, and the green x's are the critical points. 
This fiber passes through critical points $6$ times, giving the band word $a_{12}^2 a_{13}^{-1} a_{12}^{-2} a_{23}^{-1}$}
\label{fig:t_slices_movie}
\end{figure}

Let $\varphi \in S^1$ be a parameter of the base $S^1$ of the fibration, so that $\pi^{-1}(\varphi)$ is a fiber, which is a Seifert surface of $L$. 
Let $A \subset S^3 \setminus L$ denote the braid axis of $L$ presented as a closure of a P-fibered braid $B$. 
Then, $\pi^{-1}(\varphi) \setminus A$ can be decomposed into $t$-constant slices:
\[
\pi^{-1}(\varphi) \setminus A = \bigcup_{t \in S^1} (\arg g_t)^{-1}(\varphi). 
\]
See Figure~\ref{fig:t_slices_movie} for an illustration, in the example of a P-fibered braid realizing the fibered knot $\mathbf{8}_{20}$; this will be our running example. 
For each generic value of $t \in S^1$, the slice $(\arg g_t)^{-1}(\varphi) \subset \mathbb{C}$ is a union of $n$ curves emanating out of the roots of $g_t$ and continuing to infinity of $\mathbb{C}$, asymptotic to the directions
\[
\arg z = \frac{\varphi}{n} + \frac{2\pi}{n}j \mod 2\pi,\quad j = 0, 1, \cdots, n-1.
\]
We label the $n$ asymptotic directions by $1, \cdots, n$ in the clockwise order; they correspond to $n$ disks in the fiber $\pi^{-1}(\varphi)$. 
These disks are connected by bands, which correspond to reconnection of the $n$ curves as they pass through some critical points. 
That is, the bands correspond to the intersection points between the fiber $\pi^{-1}(\varphi)$ and the \emph{saddle point braid} $C$ of the P-fibered braid, i.e., the braid 
\[
C = \bigcup_{t \in S^1} \{(c_j(t), t) \;\vert\; j = 1, \cdots, n-1\}
\]
given by the movie of critical points $\{c_1(t), \cdots, c_{n-1}(t)\} \subset \mathbb{C}$ of $g_t$, $t\in S^1$. 
In this way, for each generic $\varphi \in S^1$, we obtain a band word presentation of the P-fibered link $L$, by reading off the bands as $t$ goes from $0$ to $2\pi$. 

\begin{figure}[htbp]
\centering
\includegraphics[width=0.7\linewidth]{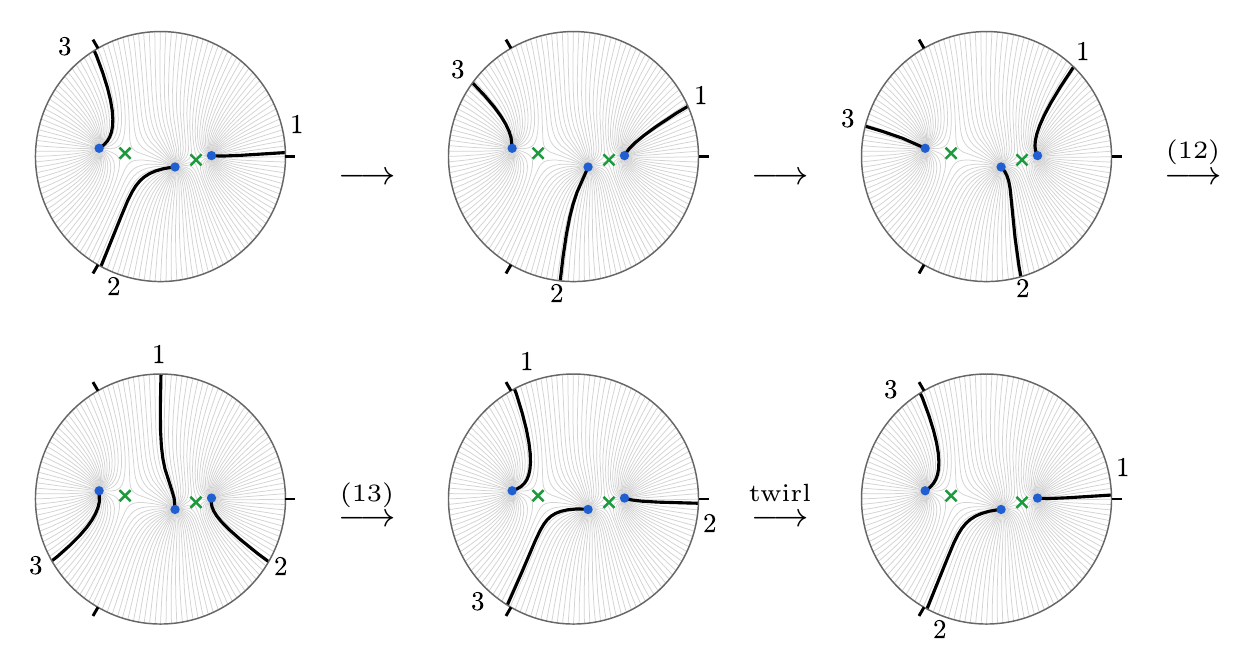}
\caption{Foliation of $\mathbb{C}$ by $(\arg g_t)^{-1}(\varphi)$, $\varphi \in S^1$, on a fixed $t$-slice ($t=0$ in this example); the figure shows the movie of leaves as $\varphi$ goes from $+\epsilon$ to $2\pi - \epsilon$ and then back to $+\epsilon$ by a twirl.}
\label{fig:C-foliation}
\end{figure}

Varying $\varphi$ at a fixed $t$-slice gives a foliation of $\mathbb{C}$; see Figure~\ref{fig:C-foliation}. 
Note that the labels $1, \cdots, n$ of the asymptotic directions can be chosen consistently for $\varphi \in [0, 2\pi]$, but as $\varphi$ goes from $2\pi$ to $0$, the label will have to jump $i \mapsto i-1 \mod n$. 
At each fixed $t$-slice, the critical points of $g_t$ can be labeled by transpositions: a critical point is labeled $(ij) \in S_n$ if it reconnects the $i$-th and $j$-th curves as $\varphi$ varies from $0$ to $2\pi$. 
Since the labels of the asymptotic directions shift by $i \mapsto i+1$ as we go from $\varphi = 0$ to $\varphi = 2\pi$, the product of the transpositions, in the order of $\varphi$, is equal to the cyclic permutation $(1\;2\; \cdots\;n)$. 

\begin{figure}[htbp]
\centering
\includegraphics[width=1.0\linewidth]{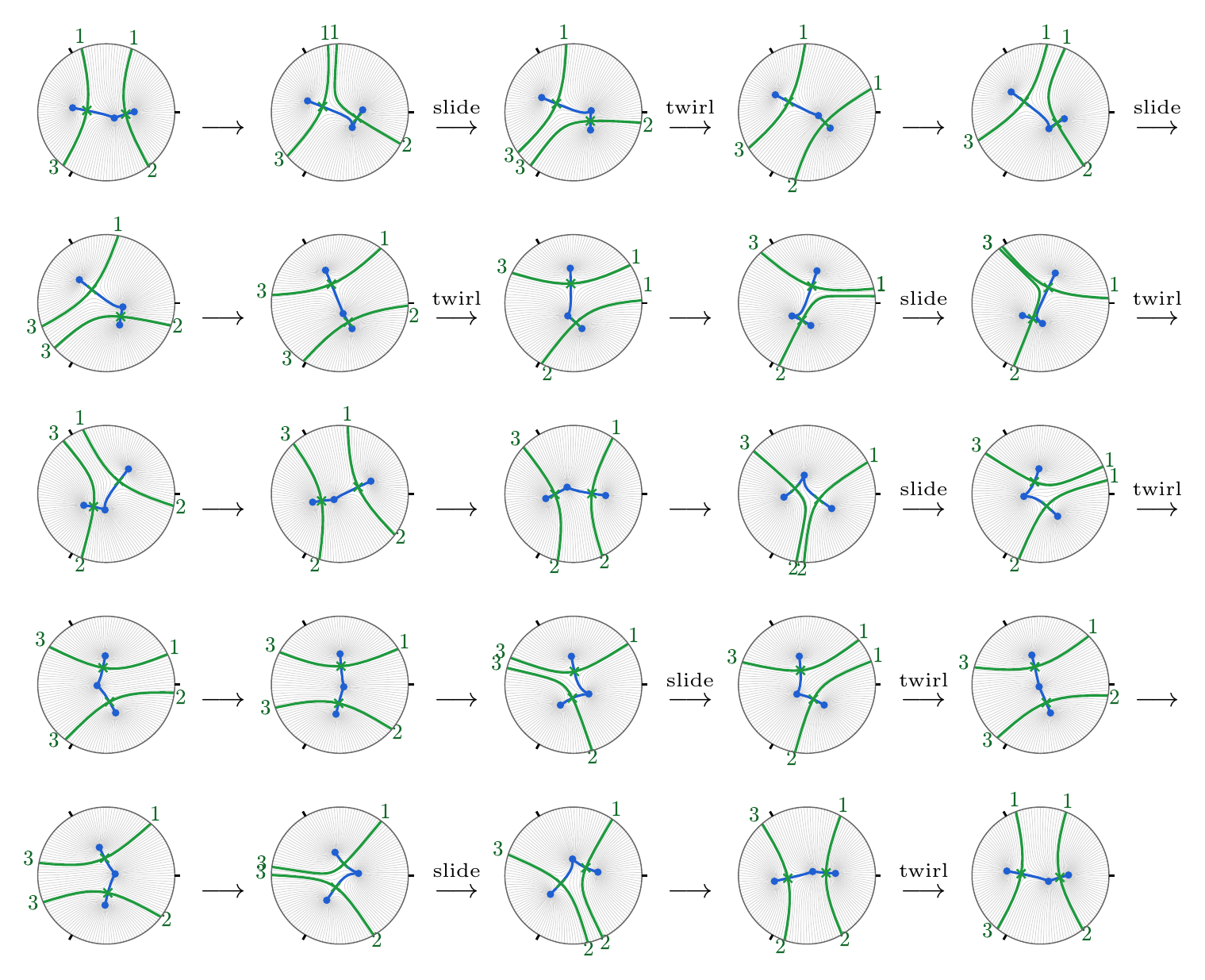}
\caption{The movie of singular leaves at various $t$-slices (same $t$-slices as in Figure~\ref{fig:t_slices_movie})}
\label{fig:singular_leaves_movie}
\end{figure}

At each fixed $t$-slice, the transposition associated with each critical point can also be read off by looking at the singular leaves. 
At each critical point, there are 4 singular leaves emanating out of it: two of them connect to zeros, and the other two stretch off to infinity of $\mathbb{C}$. 
Away from the cuts (i.e., the angles $\frac{2\pi}{n}j \mod 2\pi$, $j = 0, \cdots, n-1$), we label the asymptotic directions from $1$ to $n$ in clockwise order. 
Then, the two singular leaves that stretch off to infinity determine a pair of numbers, hence a transposition. 
Figure~\ref{fig:singular_leaves_movie} shows the movie of the singular leaves, as $t$ goes from $0$ to $2\pi$. 
Note that the movie of singular leaves, together with the relative $\varphi$-coordinates of the critical points, contains the complete information about the fibration; up to isotopy, one can easily reconstruct the fibers $\pi^{-1}(\varphi)$, $\varphi \in S^1$, as in Figure~\ref{fig:t_slices_movie}. 
In the next subsection, we will see how such data can be conveniently encoded combinatorially in a Rampichini diagram.

\subsection{Rampichini diagrams}
\begin{figure}[htbp]
\centering
\[
\vcenter{\hbox{
\begin{tikzpicture}
\draw (0, 0.5) to[out=10, in=-170] (3.5, 1.0);
\draw (0, 2.5) to[out=-10, in=170] (3.5, 2.0);
\draw (2.5, 3.5) to[out=-60, in=170] (3.5, 3.0);
\draw (1.5, 0) to[out=45, in=-170] (3.5, 0.5);

\draw[white, line width=5] (0, 1.0) to[out=10, in=-135] (1.5, 3.5);
\draw (0, 1.0) to[out=10, in=-135] (1.5, 3.5);

\draw[white, line width=5] (0, 2.0) to[out=-10, in=170] (3.5, 1.5);
\draw (0, 2.0) to[out=-10, in=170] (3.5, 1.5);

\draw[white, line width=5] (0, 3.0) to[out=-10, in=170] (3.5, 2.5);
\draw (0, 3.0) to[out=-10, in=170] (3.5, 2.5);

\draw[white, line width=5] (0, 1.5) to[out=-10, in=120] (2.5, 0);
\draw (0, 1.5) to[out=-10, in=120] (2.5, 0);

\draw (0, 0) -- (3.5, 0) -- (3.5, 3.5) -- (0, 3.5) -- cycle;

\node[left] at (0, 0.5){\tiny $(12)$};
\node[left] at (0, 1.0){\tiny $(12)$};
\node[left] at (0, 1.5){\tiny $(13)$};
\node[left] at (0, 2.0){\tiny $(12)$};
\node[left] at (0, 2.5){\tiny $(12)$};
\node[left] at (0, 3.0){\tiny $(23)$};

\node[right] at (3.5, 0.5){\tiny $(23)$};
\node[right] at (3.5, 1.0){\tiny $(23)$};
\node[right] at (3.5, 1.5){\tiny $(12)$};
\node[right] at (3.5, 2.0){\tiny $(23)$};
\node[right] at (3.5, 2.5){\tiny $(23)$};
\node[right] at (3.5, 3.0){\tiny $(13)$};

\node[above] at (1.5, 3.5){\tiny $(12)$};
\node[above] at (2.5, 3.5){\tiny $(13)$};

\node[below] at (1.5, 0){\tiny $(12)$};
\node[below] at (2.5, 0){\tiny $(13)$};

\node at (1.0, 1.55){\tiny $(23)$};
\node at (1.17, 2.07){\tiny $(13)$};
\end{tikzpicture}
}}
\]
\caption{A Rampichini diagram for $\mathbf{8_{20}}$; the horizontal coordinate is $\varphi$ and the vertical coordinate is $t$.}
\label{fig:8_20-Rampichini}
\end{figure}
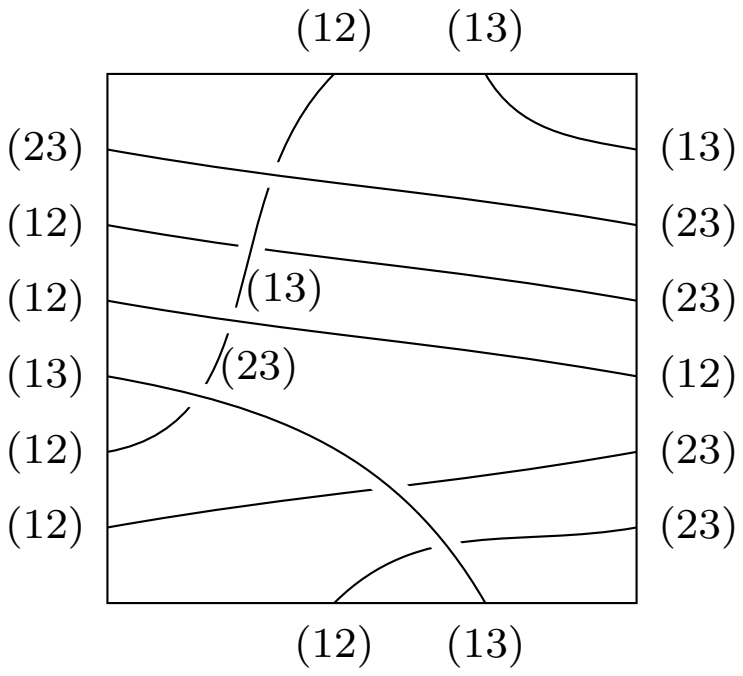

Here we recall that every P-fibered link admits a Rampichini diagram \cite{MortonRampichini, Bode_BraidedOpenBooks}. 
\begin{defn}
The \emph{Rampichini diagram} of a P-fibered link $L$ is the image of the saddle point braid $C$ under the mutual braiding
\[
(\arg g, t) : S^3 \setminus (L \sqcup A) \cong (\mathbb{C} \times S^1_t) \setminus B \rightarrow S^1_{\varphi} \times S^1_{t},
\]
together with labeling of each segment (away from the cut $\varphi = 0$) by the corresponding transposition. 
\end{defn}
We usually draw the diagram in a square $[0, 2\pi]_{\varphi} \times [0, 2\pi]_t$, where the horizontal coordinate is $\varphi$ and the vertical coordinate is $t$. 
See Figure~\ref{fig:8_20-Rampichini} for a Rampichini diagram, for our running example $\mathbf{8}_{20}$. 

Abstractly, a Rampichini diagram can be characterized as follows:
\begin{defn}
A \emph{Rampichini diagram} of degree $n$ is a square $[0, 2\pi]_{\varphi} \times [0, 2\pi]_t$, together with a number of curves on it labeled by transpositions in $S_n$, such that:
\begin{enumerate}
\item The curves are generic projections of smooth curves on the torus $S^1_{\varphi} \times S^1_t$. 
\item Every curve either has positive slope or negative slope, i.e., the slope is never $0$ or $\infty$. 
\item There are exactly $n-1$ intersection points between the curves and any horizontal $t$-slice away from the intersection points. 
Moreover, the product of the transpositions along any horizontal slice is the cyclic permutation $(1\;2\; \cdots\;n)$. 
\item Every segment (i.e., away from the intersections) of the curve, away from the vertical line at $\varphi = 0$ is labeled by a transposition, and they satisfy the following rule:
    \begin{enumerate}
    \item At intersections, the labels change via BKL relations. 
    That is, for each intersection point, the band words we get by reading off the transpositions (a curve labeled $(i\; j)$ reads $a_{i,j}$ if the slope is positive, and $a_{i,j}^{-1}$ if the slope is negative) from bottom to top along the two vertical lines right before and after the intersection give the same element of the braid group.\footnote{By convention, we draw the intersections corresponding to band slides (i.e., conjugations of \eqref{eqn:BKL1}) as crossings, where the over-strand keeps the transposition label across the crossing, and the under-strand is the band that slides over or under the other band. 
    The intersections corresponding to slips \eqref{eqn:BKL2} are drawn as ordinary intersections (i.e., without specifying over/under strands), but should be regarded as virtual crossings.} 
    \item The labels at the vertical line at $\varphi = 0$ are the labels at $\varphi = 2\pi$ minus $1$ modulo $n$. 
    \end{enumerate}
\end{enumerate}
\end{defn}
Moreover, any Rampichini diagram determines a P-fibered braid \cite[Thm.~5.6]{Bode_BraidedOpenBooks}. 
Hence, Rampichini diagrams provide us with a convenient, combinatorial way to think about P-fibered links. 

Each Rampichini diagram determines two movies: the movie of vertical slices, and the movie of horizontal slices. 
\begin{itemize}
\item Every vertical slice of a Rampichini diagram gives a band word, or equivalently a braided surface, and thus a movie of braided surfaces as we vary $\varphi$ from $0$ to $2\pi$. 
This movie, followed by a twirl (i.e., pulling the left-most disk to the very right; see \cite[Fig.~2]{Rudolph_QuasipositivePlumbing}) gives us a visual picture of the fibration. 
For simplicity of diagrams, we will often represent the braided surface given by a band word using the \emph{charged fence diagrams} of Rudolph \cite{Rudolph_QuasipositivePlumbing}, where instead of bands, we draw charged fences, which are horizontal lines connecting the two strands, with a hook on the right; the hook is curved upward if it is a positive band and curved downward if it is a negative band; see the dictionary in Table~\ref{tab:band-charged-fence}. 
\begin{table}[htbp]
\centering
\begin{tabular}{|c|c|}
\hline
Band & Charged fence \\
\hline\hline
$\vcenter{\hbox{
\begin{tikzpicture}
\draw (0.3, 0) -- (0.3, 1);
\draw (1.2, 0) -- (1.2, 1);
\draw[white, line width=5] (1.5, 0) -- (1.5, 0.1) to[out=90, in=-90] (0, 0.9) -- (0, 1);
\draw (1.5, 0) -- (1.5, 0.1) to[out=90, in=-90] (0, 0.9) -- (0, 1);
\draw[white, line width=5] (0, 0) -- (0, 0.1) to[out=90, in=-90] (1.5, 0.9) -- (1.5, 1);
\draw (0, 0) -- (0, 0.1) to[out=90, in=-90] (1.5, 0.9) -- (1.5, 1);
\node at (0.75, 0.7){$\cdots$};
\node at (0.75, 0.3){$\cdots$};
\node at (0, 1.2){$\;$};
\node at (0, -0.2){$\;$};
\end{tikzpicture}
}}$
& 
$\vcenter{\hbox{
\begin{tikzpicture}
\draw (0, 0.5) -- (1.5, 0.5) to[out=0, in=-90] (1.6, 0.6) to[out=90, in=0] (1.5, 0.7);
\draw (0, 0) -- (0, 1);
\draw (0.3, 0) -- (0.3, 1);
\draw (1.2, 0) -- (1.2, 1);
\draw (1.5, 0) -- (1.5, 1);
\node at (0.75, 0.7){$\cdots$};
\node at (0.75, 0.3){$\cdots$};
\node at (0, 1.2){$\;$};
\node at (0, -0.2){$\;$};
\end{tikzpicture}
}}$
\\
\hline
$\vcenter{\hbox{
\begin{tikzpicture}
\draw (0.3, 0) -- (0.3, 1);
\draw (1.2, 0) -- (1.2, 1);
\draw[white, line width=5] (0, 0) -- (0, 0.1) to[out=90, in=-90] (1.5, 0.9) -- (1.5, 1);
\draw (0, 0) -- (0, 0.1) to[out=90, in=-90] (1.5, 0.9) -- (1.5, 1);
\draw[white, line width=5] (1.5, 0) -- (1.5, 0.1) to[out=90, in=-90] (0, 0.9) -- (0, 1);
\draw (1.5, 0) -- (1.5, 0.1) to[out=90, in=-90] (0, 0.9) -- (0, 1);
\node at (0.75, 0.7){$\cdots$};
\node at (0.75, 0.3){$\cdots$};
\node at (0, 1.2){$\;$};
\node at (0, -0.2){$\;$};
\end{tikzpicture}
}}$
& 
$\vcenter{\hbox{
\begin{tikzpicture}
\draw (0, 0.5) -- (1.5, 0.5) to[out=0, in=90] (1.6, 0.4) to[out=-90, in=0] (1.5, 0.3);
\draw (0, 0) -- (0, 1);
\draw (0.3, 0) -- (0.3, 1);
\draw (1.2, 0) -- (1.2, 1);
\draw (1.5, 0) -- (1.5, 1);
\node at (0.75, 0.7){$\cdots$};
\node at (0.75, 0.3){$\cdots$};
\node at (0, 1.2){$\;$};
\node at (0, -0.2){$\;$};
\end{tikzpicture}
}}$
\\
\hline
\end{tabular}
\caption{Band words vs charged fence diagrams}
\label{tab:band-charged-fence}
\end{table}
\item Every horizontal slice of a Rampichini diagram gives us $n-1$ transpositions, which we can think of as $n-1$ arcs in a disk with $n$ cuts on the boundary, like the green arcs in each $t$-slice of Figure~\ref{fig:singular_leaves_movie}. 
As we vary $t$ from $0$ to $2\pi$, we obtain the full movie of singular leaves, as in Figure~\ref{fig:singular_leaves_movie}. 
\end{itemize}

Both movies are very important for our purposes, and the interplay between the two is one of the key insights in the proof of the main theorem (Theorem~\ref{mainthm:flow-loop-Pfibered}). 
In the next section, we will construct a knot holder for the fibration $S^3 \setminus L \rightarrow S^1_{\varphi}$ using the movie of vertical slices of a Rampichini diagram.

\section{Canonical knot holders for Rampichini diagrams}\label{sec:Rampichini-knot-holders}

\subsection{Main construction}

Given a Rampichini diagram $R$ of a P-fibered link $L$, we describe an algorithm for constructing a knot holder $\mathcal{H}_R \subset S^3 \setminus L$ which supports all hyperbolic flow loops and there is a single elliptic flow loop along the braid axis $A$. 

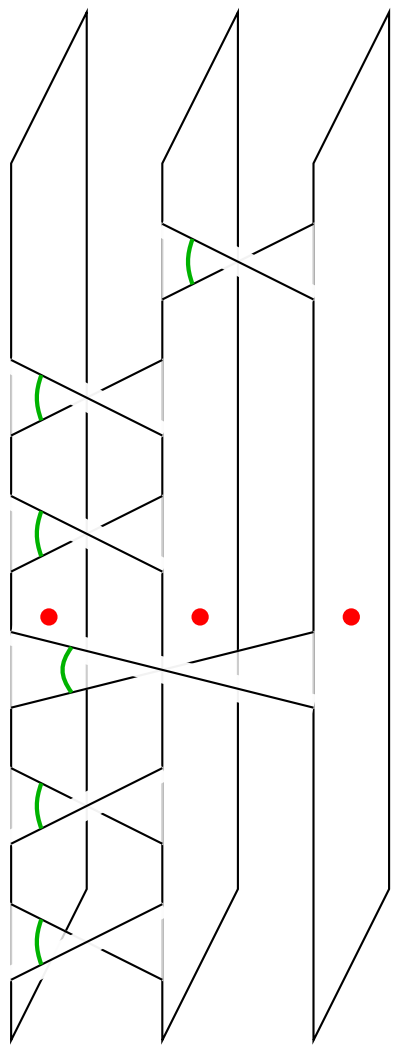
\begin{figure}[htbp]
\centering
\[
\vcenter{\hbox{
\begin{tikzpicture}
\draw (0, 0) -- (0, 5.8) -- (0.5, 6.8) -- (0.5, 1) -- cycle;
\draw (1, 0) -- (1, 5.8) -- (1.5, 6.8) -- (1.5, 1) -- cycle;
\draw (2, 0) -- (2, 5.8) -- (2.5, 6.8) -- (2.5, 1) -- cycle;

\filldraw[red] (0.25, 2.8) circle (0.05);
\filldraw[red] (1.25, 2.8) circle (0.05);
\filldraw[red] (2.25, 2.8) circle (0.05);

\filldraw[white, opacity=0.8] (0, 0.4) -- (1, 0.9) -- (1, 0.4) -- (0, 0.9) -- cycle;
\draw (1, 0.4) -- (0, 0.9);
\draw[white, opacity=0.95, line width=5] (0, 0.4) -- (1, 0.9);
\draw (0, 0.4) -- (1, 0.9);
\draw[darkgreen, thick] (0.2, 0.5) to[out=110, in=-110] (0.2, 0.8);

\begin{scope}[shift={(0, 0.9)}]
    \filldraw[white, opacity=0.8] (0, 0.4) -- (1, 0.9) -- (1, 0.4) -- (0, 0.9) -- cycle;
    \draw (1, 0.4) -- (0, 0.9);
    \draw[white, opacity=0.95, line width=5] (0, 0.4) -- (1, 0.9);
    \draw (0, 0.4) -- (1, 0.9);
    \draw[darkgreen, thick] (0.2, 0.5) to[out=110, in=-110] (0.2, 0.8);
\end{scope}

\begin{scope}[shift={(0, 3.1)}, yscale=-1, xscale=2]
    \filldraw[white, opacity=0.8] (0, 0.4) -- (1, 0.9) -- (1, 0.4) -- (0, 0.9) -- cycle;
    \draw (1, 0.4) -- (0, 0.9);
    \draw[white, opacity=0.95, line width=5] (0, 0.4) -- (1, 0.9);
    \draw (0, 0.4) -- (1, 0.9);
    \draw[darkgreen, thick] (0.2, 0.5) to[out=110, in=-110] (0.2, 0.8);
\end{scope}

\begin{scope}[shift={(0, 4.0)}, yscale=-1]
    \filldraw[white, opacity=0.8] (0, 0.4) -- (1, 0.9) -- (1, 0.4) -- (0, 0.9) -- cycle;
    \draw (1, 0.4) -- (0, 0.9);
    \draw[white, opacity=0.95, line width=5] (0, 0.4) -- (1, 0.9);
    \draw (0, 0.4) -- (1, 0.9);
    \draw[darkgreen, thick] (0.2, 0.5) to[out=110, in=-110] (0.2, 0.8);
\end{scope}

\begin{scope}[shift={(0, 4.9)}, yscale=-1]
    \filldraw[white, opacity=0.8] (0, 0.4) -- (1, 0.9) -- (1, 0.4) -- (0, 0.9) -- cycle;
    \draw (1, 0.4) -- (0, 0.9);
    \draw[white, opacity=0.95, line width=5] (0, 0.4) -- (1, 0.9);
    \draw (0, 0.4) -- (1, 0.9);
    \draw[darkgreen, thick] (0.2, 0.5) to[out=110, in=-110] (0.2, 0.8);
\end{scope}

\begin{scope}[shift={(1, 5.8)}, yscale=-1]
    \filldraw[white, opacity=0.8] (0, 0.4) -- (1, 0.9) -- (1, 0.4) -- (0, 0.9) -- cycle;
    \draw (1, 0.4) -- (0, 0.9);
    \draw[white, opacity=0.95, line width=5] (0, 0.4) -- (1, 0.9);
    \draw (0, 0.4) -- (1, 0.9);
    \draw[darkgreen, thick] (0.2, 0.5) to[out=110, in=-110] (0.2, 0.8);
\end{scope}

\end{tikzpicture}
}}
\]
\caption{A natural choice of marking on a braided Seifert surface; the red base points are the intersection of the braid axis with the braided Seifert surface, and the green arcs are the cocores of the bands.}
\label{fig:braided-Seifert-surface}
\end{figure}

By reading off the vertical slices of the Rampichini diagram $R$, we obtain a movie of band words, or equivalently, a movie of associated braided surfaces. 
We start from the braided surface associated with the left-most vertical slice of the Rampichini diagram, i.e., at $\varphi = \epsilon$ for some small enough $\epsilon > 0$. 
We draw the canonical marking on the braided surface: we put one green arc at the cocore of each band, and a red base point at the center of each disk, one for each strand of the braid; see Figure~\ref{fig:braided-Seifert-surface}. 

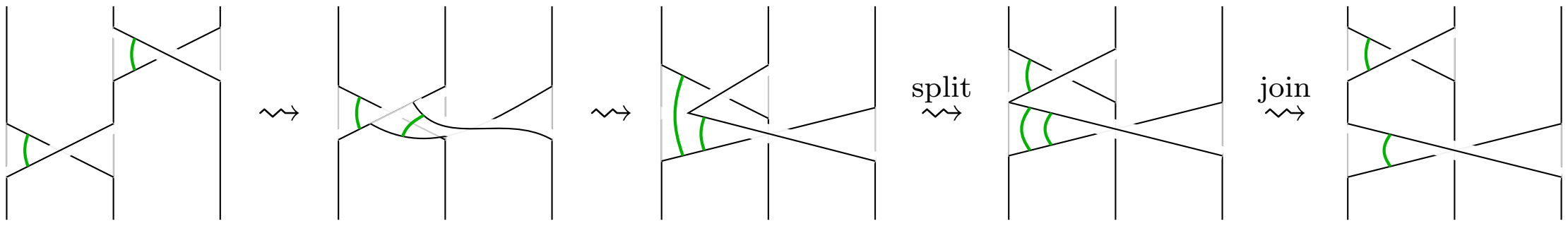
\begin{figure}[htbp]
\centering
\[
\vcenter{\hbox{
\begin{tikzpicture}
\draw (0, 0) -- (0, 2); 
\draw (1, 0) -- (1, 2); 
\draw (2, 0) -- (2, 2); 

\filldraw[white, opacity=0.8] (0, 0.4) -- (1, 0.9) -- (1, 0.4) -- (0, 0.9) -- cycle; 
\draw (1, 0.4) -- (0, 0.9); 
\draw[white, opacity=0.95, line width=5] (0, 0.4) -- (1, 0.9);
\draw (0, 0.4) -- (1, 0.9);
\draw[darkgreen, thick] (0.2, 0.5) to[out=110, in=-110] (0.2, 0.8);

\begin{scope}[shift={(1, 2.2)}, yscale=-1]
    \filldraw[white, opacity=0.8] (0, 0.4) -- (1, 0.9) -- (1, 0.4) -- (0, 0.9) -- cycle;
    \draw (1, 0.4) -- (0, 0.9);
    \draw[white, opacity=0.95, line width=5] (0, 0.4) -- (1, 0.9);
    \draw (0, 0.4) -- (1, 0.9);
    \draw[darkgreen, thick] (0.2, 0.5) to[out=110, in=-110] (0.2, 0.8);
\end{scope}
\end{tikzpicture}
}}
\rightsquigarrow
\vcenter{\hbox{
\begin{tikzpicture}
\draw (0, 0) -- (0, 2); 
\draw (1, 0) -- (1, 2); 
\draw (2, 0) -- (2, 2); 

\begin{scope}[shift={(0, 0.35)}]
    \filldraw[white, opacity=0.8] (0, 0.4) -- (1, 0.9) -- (1, 0.4) -- (0, 0.9) -- cycle; 
    \draw (1, 0.4) -- (0, 0.9); 
    \draw[white, opacity=0.95, line width=5] (0, 0.4) -- (1, 0.9);
    \draw (0, 0.4) -- (1, 0.9);
    \draw[darkgreen, thick] (0.2, 0.5) to[out=110, in=-110] (0.2, 0.8);
\end{scope}


\filldraw[white, opacity=0.8] (0.3, 0.9) to[out=-30, in=-150] (2, 1.25) -- (2, 0.75) to[out=150, in=-60] (0.7, 1.1) -- cycle; 
\draw (0.3, 0.9) to[out=-30, in=-150] (2, 1.25);
\draw[white, opacity=0.95, line width=5] (0.7, 1.1) to[out=-60, in=150] (2, 0.75);
\draw (0.7, 1.1) to[out=-60, in=150] (2, 0.75);
\draw[darkgreen, thick] (0.8, 0.98) to[out=-150, in=70] (0.6, 0.78);

\end{tikzpicture}
}}
\rightsquigarrow
\vcenter{\hbox{
\begin{tikzpicture}
\draw (0, 0) -- (0, 2); 
\draw (1, 0) -- (1, 2); 
\draw (2, 0) -- (2, 2); 

\begin{scope}[shift={(0, 0.55)}]
    \filldraw[white, opacity=0.8] (0, 0.4) -- (1, 0.9) -- (1, 0.4) -- (0, 0.9) -- cycle; 
    \draw (1, 0.4) -- (0, 0.9); 
\end{scope}

\begin{scope}[shift={(0, 1.45)}, yscale=-1, xscale=2]
    \filldraw[white, opacity=0.8] (0, 0.4) -- (1, 0.9) -- (1, 0.4) -- (0, 0.9) -- cycle;
    \draw (1, 0.4) -- (0, 0.9);
\end{scope}

\draw[white, opacity=0.95, line width=5] (2, 0.55) -- (0.25, 1.00) -- (1, 1.45);
\draw (2, 0.55) -- (0.25, 1.00) -- (1, 1.45);

\draw[darkgreen, thick] (0.2, 0.60) to[out=110, in=-110] (0.2, 1.35);
\draw[darkgreen, thick] (0.4, 0.96) to[out=-110, in=110] (0.4, 0.65);
\end{tikzpicture}
}}
\overset{\text{split}}{\rightsquigarrow}
\vcenter{\hbox{
\begin{tikzpicture}
\draw (0, 0) -- (0, 2); 
\draw (1, 0) -- (1, 2); 
\draw (2, 0) -- (2, 2); 

\begin{scope}[shift={(0, 0.7)}]
    \filldraw[white, opacity=0.8] (0, 0.4) -- (1, 0.9) -- (1, 0.4) -- (0, 0.9) -- cycle; 
    \draw (1, 0.4) -- (0, 0.9); 
    \draw[white, opacity=0.95, line width=5] (0, 0.4) -- (1, 0.9);
    \draw (0, 0.4) -- (1, 0.9);
    \draw[darkgreen, thick] (0.2, 0.5) to[out=110, in=-110] (0.2, 0.8);
\end{scope}

\begin{scope}[shift={(0, 1.5)}, yscale=-1, xscale=2]
    \filldraw[white, opacity=0.8] (0, 0.4) -- (1, 0.9) -- (1, 0.4) -- (0, 0.9) -- cycle;
    \draw (1, 0.4) -- (0, 0.9);
    \draw[white, opacity=0.95, line width=5] (0.25, 0.525) -- (1, 0.9);
    \draw (0, 0.4) -- (1, 0.9);
    \draw[darkgreen, thick] (0.2, 0.5) to[out=110, in=-110] (0.2, 0.8);
    \draw[darkgreen, thick] (0.1, 0.45) to[out=110, in=-110] (0.1, 0.85);
\end{scope}
\end{tikzpicture}
}}
\overset{\text{join}}{\rightsquigarrow}
\vcenter{\hbox{
\begin{tikzpicture}
\draw (0, 0) -- (0, 2); 
\draw (1, 0) -- (1, 2); 
\draw (2, 0) -- (2, 2); 

\begin{scope}[shift={(0, 0.9)}]
    \filldraw[white, opacity=0.8] (0, 0.4) -- (1, 0.9) -- (1, 0.4) -- (0, 0.9) -- cycle; 
    \draw (1, 0.4) -- (0, 0.9); 
    \draw[white, opacity=0.95, line width=5] (0, 0.4) -- (1, 0.9);
    \draw (0, 0.4) -- (1, 0.9);
    \draw[darkgreen, thick] (0.2, 0.5) to[out=110, in=-110] (0.2, 0.8);
\end{scope}

\begin{scope}[shift={(0, 1.3)}, yscale=-1, xscale=2]
    \filldraw[white, opacity=0.8] (0, 0.4) -- (1, 0.9) -- (1, 0.4) -- (0, 0.9) -- cycle;
    \draw (1, 0.4) -- (0, 0.9);
    \draw[white, opacity=0.95, line width=5] (0, 0.4) -- (1, 0.9);
    \draw (0, 0.4) -- (1, 0.9);
    \draw[darkgreen, thick] (0.2, 0.5) to[out=110, in=-110] (0.2, 0.8);
\end{scope}
\end{tikzpicture}
}}
\]
\caption{Movie of splitting and joining of arcs, associated with the band slide of $a_{23}^{-1}$ over $a_{12}$; the resulting piece of knot holder is drawn on the first row of Table~\ref{tab:knot-holder-dictionary-1}.}
\label{fig:band-slide-movie}
\end{figure}

The movie of vertical slices of a Rampichini diagram determines a sequence of band slides, under which the green arcs split and join, and by tracing out the locus of these green arcs, we can determine the corresponding local piece of the knot holder.  
For example, under the band slide $a_{ij} a_{jk}^{-1} \mapsto a_{ik}^{-1} a_{ij}$ with $i < j < k$, illustrated in Figure~\ref{fig:band-slide-movie}, the green arc for the band $a_{ij}$ splits, and part of it joins the green arc for the band $a_{ik}^{-1}$. 
By tracing out the locus of these green arcs, we obtain the piece of a knot holder shown in the first row of Table~\ref{tab:knot-holder-dictionary-1}. 
Other types of band slides can be analyzed in the same way, and the resulting dictionary between elementary moves for charged fence diagrams and knot holders is summarized in Tables~\ref{tab:knot-holder-dictionary-1} and \ref{tab:knot-holder-dictionary-2}. 
\begin{table}[htbp]
\centering
\begin{tabular}{|c|c|}
\hline
Elementary Rampichini movies & Knot holders \\
\hline\hline
$
\vcenter{\hbox{
\begin{tikzpicture}[scale=1.5]
\draw (0, 0) -- (0, 1.5);
\draw (1, 0) -- (1, 1.5);
\draw (2, 0) -- (2, 1.5);
\draw (0, 0.5) -- (1, 0.5) to[out=0, in=-90] (1.1, 0.6) to[out=90, in=0] (1, 0.7);
\draw (1, 1) -- (2, 1) to[out=0, in=90] (2.1, 0.9) to[out=-90, in=0] (2, 0.8);
\node at (0, 1.7){$\;$};
\node at (0, -0.2){$\;$};
\end{tikzpicture}
}}
\longrightarrow
\vcenter{\hbox{
\begin{tikzpicture}[scale=1.5]
\draw (0, 0) -- (0, 1.5);
\draw (1, 0) -- (1, 1.5);
\draw (2, 0) -- (2, 1.5);
\draw (0, 0.5) -- (2, 0.5) to[out=0, in=90] (2.1, 0.4) to[out=-90, in=0] (2, 0.3);
\draw (0, 1) -- (1, 1) to[out=0, in=-90] (1.1, 1.1) to[out=90, in=0] (1, 1.2);
\node at (0, 1.7){$\;$};
\node at (0, -0.2){$\;$};
\end{tikzpicture}
}}
$ & 
$
\vcenter{\hbox{
\begin{tikzpicture}[scale=1.5]
\draw[gray, dotted] (0, 0) -- (0, 1.5);
\draw[gray, dotted] (1, 0) -- (1, 1.5);
\draw[gray, dotted] (2, 0) -- (2, 1.5);
\draw (0.35, 0) -- (0.35, 1.5);
\draw (1.15, 0) to[out=90, in=-90] (1.65, 1.5);
\draw (0.85, 0) to[out=90, in=-90] (1.35, 1.5);
\draw[green] (1.5, 1.5) to[out=-90, in=90] (1, 0);
\filldraw[white, opacity=0.8] (0.65, 0) to[out=90, in=180] (0.75, 0.2) to[out=0, in=90] (0.85, 0) -- (1.15, 0) to[out=90, in=30] (0.65, 0.5) -- cycle;
\draw (0.65, 0) to[out=90, in=180] (0.75, 0.2) to[out=0, in=90] (0.85, 0);
\draw (0.65, 1.5) -- (0.65, 0.5) to[out=30, in=90] (1.15, 0);
\draw[green] (0.5, 1.5) -- (0.5, 0);
\draw[darkgreen, very thick] (0.35, 0) -- (0.65, 0);
\draw[darkgreen, ->] (0.5, -0.1) -- (0.5, 0.1);
\draw[darkgreen, very thick] (0.35, 1.5) -- (0.65, 1.5);
\draw[darkgreen, ->] (0.5, 1.4) -- (0.5, 1.6);
\draw[darkgreen, very thick] (0.85, 0) -- (1.15, 0);
\draw[darkgreen, <-] (1, -0.1) -- (1, 0.1);
\draw[darkgreen, very thick] (1.35, 1.5) -- (1.65, 1.5);
\draw[darkgreen, <-] (1.5, 1.4) -- (1.5, 1.6);
\end{tikzpicture}
}}
$
\\
\hline 
$
\vcenter{\hbox{
\begin{tikzpicture}[yscale=-1, scale=1.5]
\draw (0, 0) -- (0, 1.5);
\draw (1, 0) -- (1, 1.5);
\draw (2, 0) -- (2, 1.5);
\draw (0, 0.5) -- (1, 0.5) to[out=0, in=-90] (1.1, 0.6) to[out=90, in=0] (1, 0.7);
\draw (1, 1) -- (2, 1) to[out=0, in=90] (2.1, 0.9) to[out=-90, in=0] (2, 0.8);
\node at (0, 1.7){$\;$};
\node at (0, -0.2){$\;$};
\end{tikzpicture}
}}
\longrightarrow
\vcenter{\hbox{
\begin{tikzpicture}[yscale=-1, scale=1.5]
\draw (0, 0) -- (0, 1.5);
\draw (1, 0) -- (1, 1.5);
\draw (2, 0) -- (2, 1.5);
\draw (0, 0.5) -- (2, 0.5) to[out=0, in=90] (2.1, 0.4) to[out=-90, in=0] (2, 0.3);
\draw (0, 1) -- (1, 1) to[out=0, in=-90] (1.1, 1.1) to[out=90, in=0] (1, 1.2);
\node at (0, 1.7){$\;$};
\node at (0, -0.2){$\;$};
\end{tikzpicture}
}}
$
&
$
\vcenter{\hbox{
\begin{tikzpicture}[yscale=-1, scale=1.5]
\draw[gray, dotted] (0, 0) -- (0, 1.5);
\draw[gray, dotted] (1, 0) -- (1, 1.5);
\draw[gray, dotted] (2, 0) -- (2, 1.5);
\draw (0.35, 0) -- (0.35, 1.5);
\draw (1.15, 0) to[out=90, in=-90] (1.65, 1.5);
\draw (0.85, 0) to[out=90, in=-90] (1.35, 1.5);
\draw[green] (1.5, 1.5) to[out=-90, in=90] (1, 0);
\filldraw[white, opacity=0.8] (0.65, 0) to[out=90, in=180] (0.75, 0.2) to[out=0, in=90] (0.85, 0) -- (1.15, 0) to[out=90, in=30] (0.65, 0.5) -- cycle;
\draw (0.65, 0) to[out=90, in=180] (0.75, 0.2) to[out=0, in=90] (0.85, 0);
\draw (0.65, 1.5) -- (0.65, 0.5) to[out=30, in=90] (1.15, 0);
\draw[green] (0.5, 1.5) -- (0.5, 0);
\draw[darkgreen, very thick] (0.35, 0) -- (0.65, 0);
\draw[darkgreen, ->] (0.5, -0.1) -- (0.5, 0.1);
\draw[darkgreen, very thick] (0.35, 1.5) -- (0.65, 1.5);
\draw[darkgreen, ->] (0.5, 1.4) -- (0.5, 1.6);
\draw[darkgreen, very thick] (0.85, 0) -- (1.15, 0);
\draw[darkgreen, <-] (1, -0.1) -- (1, 0.1);
\draw[darkgreen, very thick] (1.35, 1.5) -- (1.65, 1.5);
\draw[darkgreen, <-] (1.5, 1.4) -- (1.5, 1.6);
\end{tikzpicture}
}}
$
\\
\hline\hline
$
\vcenter{\hbox{
\begin{tikzpicture}[scale=1.5]
\draw (0, 0) -- (0, 1.5);
\draw (1, 0) -- (1, 1.5);
\draw (2, 0) -- (2, 1.5);
\draw (1, 0.5) -- (2, 0.5) to[out=0, in=-90] (2.1, 0.6) to[out=90, in=0] (2, 0.7);
\draw (0, 1) -- (2, 1) to[out=0, in=90] (2.1, 0.9) to[out=-90, in=0] (2, 0.8);
\node at (0, 1.7){$\;$};
\node at (0, -0.2){$\;$};
\end{tikzpicture}
}}
\longrightarrow
\vcenter{\hbox{
\begin{tikzpicture}[scale=1.5]
\draw (0, 0) -- (0, 1.5);
\draw (1, 0) -- (1, 1.5);
\draw (2, 0) -- (2, 1.5);
\draw (0, 0.5) -- (1, 0.5) to[out=0, in=90] (1.1, 0.4) to[out=-90, in=0] (1, 0.3);
\draw (1, 1) -- (2, 1) to[out=0, in=-90] (2.1, 1.1) to[out=90, in=0] (2, 1.2);
\node at (0, 1.7){$\;$};
\node at (0, -0.2){$\;$};
\end{tikzpicture}
}}
$
& 
$
\vcenter{\hbox{
\begin{tikzpicture}[scale=1.5]
\draw[gray, dotted] (0, 0) -- (0, 1.5);
\draw[gray, dotted] (1, 0) -- (1, 1.5);
\draw[gray, dotted] (2, 0) -- (2, 1.5);
\draw (1.35, 0) to[out=90, in=-90] (1.65, 0.4);
\draw (1.65, 1.1) to[out=90, in=-90] (1.35, 1.5);
\draw (1.65, 0.4) -- (1.65, 1.1);
\draw (1.35, 0.4) -- (1.35, 0.6) to[out=90, in=50] (0.9, 0.75);
\draw (1.35, 1.1) -- (1.35, 0.9) to[out=120, in=50] (0.6, 0.75);
\filldraw[white, opacity=0.8] (0.85, 1.5) to[out=-90, in=90] (0.35, 0) -- (0.65, 0) to[out=90, in=-90] (1.15, 1.5) -- cycle;
\draw[green] (1.5, 0) -- (1.5, 1.5);
\draw[white, line width=5, opacity=0.9] (1.65, 0) to[out=90, in=-90] (1.35, 0.4);
\draw (1.65, 0) to[out=90, in=-90] (1.35, 0.4);
\draw[white, line width=5, opacity=0.9] (1.35, 1.1) to[out=90, in=-90] (1.65, 1.5);
\draw (1.35, 1.1) to[out=90, in=-90] (1.65, 1.5);
\draw (0.85, 1.5) to[out=-90, in=90] (0.35, 0);
\draw (1.15, 1.5) to[out=-90, in=90] (0.65, 0);
\draw[very thick] (0.6, 0.75) -- (0.9, 0.75);
\draw[green] (1, 1.5) to[out=-90, in=90] (0.5, 0);
\draw[darkgreen, very thick] (1.35, 0) -- (1.65, 0);
\draw[darkgreen, ->] (1.5, -0.1) -- (1.5, 0.1);
\draw[darkgreen, very thick] (1.35, 1.5) -- (1.65, 1.5);
\draw[darkgreen, ->] (1.5, 1.4) -- (1.5, 1.6);
\draw[darkgreen, very thick] (0.85, 1.5) -- (1.15, 1.5);
\draw[darkgreen, <-] (1, 1.4) -- (1, 1.6);
\draw[darkgreen, very thick] (0.35, 0) -- (0.65, 0);
\draw[darkgreen, <-] (0.5, -0.1) -- (0.5, 0.1);
\end{tikzpicture}
}}
$
\\
\hline
$
\vcenter{\hbox{
\begin{tikzpicture}[yscale=-1, scale=1.5]
\draw (0, 0) -- (0, 1.5);
\draw (1, 0) -- (1, 1.5);
\draw (2, 0) -- (2, 1.5);
\draw (1, 0.5) -- (2, 0.5) to[out=0, in=-90] (2.1, 0.6) to[out=90, in=0] (2, 0.7);
\draw (0, 1) -- (2, 1) to[out=0, in=90] (2.1, 0.9) to[out=-90, in=0] (2, 0.8);
\node at (0, 1.7){$\;$};
\node at (0, -0.2){$\;$};
\end{tikzpicture}
}}
\longrightarrow
\vcenter{\hbox{
\begin{tikzpicture}[yscale=-1, scale=1.5]
\draw (0, 0) -- (0, 1.5);
\draw (1, 0) -- (1, 1.5);
\draw (2, 0) -- (2, 1.5);
\draw (0, 0.5) -- (1, 0.5) to[out=0, in=90] (1.1, 0.4) to[out=-90, in=0] (1, 0.3);
\draw (1, 1) -- (2, 1) to[out=0, in=-90] (2.1, 1.1) to[out=90, in=0] (2, 1.2);
\node at (0, 1.7){$\;$};
\node at (0, -0.2){$\;$};
\end{tikzpicture}
}}
$
&
$
\vcenter{\hbox{
\begin{tikzpicture}[yscale=-1, scale=1.5]
\draw[gray, dotted] (0, 0) -- (0, 1.5);
\draw[gray, dotted] (1, 0) -- (1, 1.5);
\draw[gray, dotted] (2, 0) -- (2, 1.5);
\draw (1.35, 0) to[out=90, in=-90] (1.65, 0.4);
\draw (1.65, 1.1) to[out=90, in=-90] (1.35, 1.5);
\draw (1.65, 0.4) -- (1.65, 1.1);
\draw (1.35, 0.4) -- (1.35, 0.6) to[out=90, in=50] (0.9, 0.75);
\draw (1.35, 1.1) -- (1.35, 0.9) to[out=120, in=50] (0.6, 0.75);
\filldraw[white, opacity=0.8] (0.85, 1.5) to[out=-90, in=90] (0.35, 0) -- (0.65, 0) to[out=90, in=-90] (1.15, 1.5) -- cycle;
\draw[green] (1.5, 0) -- (1.5, 1.5);
\draw[white, line width=5, opacity=0.9] (1.65, 0) to[out=90, in=-90] (1.35, 0.4);
\draw (1.65, 0) to[out=90, in=-90] (1.35, 0.4);
\draw[white, line width=5, opacity=0.9] (1.35, 1.1) to[out=90, in=-90] (1.65, 1.5);
\draw (1.35, 1.1) to[out=90, in=-90] (1.65, 1.5);
\draw (0.85, 1.5) to[out=-90, in=90] (0.35, 0);
\draw (1.15, 1.5) to[out=-90, in=90] (0.65, 0);
\draw[very thick] (0.6, 0.75) -- (0.9, 0.75);
\draw[green] (1, 1.5) to[out=-90, in=90] (0.5, 0);
\draw[darkgreen, very thick] (1.35, 0) -- (1.65, 0);
\draw[darkgreen, ->] (1.5, -0.1) -- (1.5, 0.1);
\draw[darkgreen, very thick] (1.35, 1.5) -- (1.65, 1.5);
\draw[darkgreen, ->] (1.5, 1.4) -- (1.5, 1.6);
\draw[darkgreen, very thick] (0.85, 1.5) -- (1.15, 1.5);
\draw[darkgreen, <-] (1, 1.4) -- (1, 1.6);
\draw[darkgreen, very thick] (0.35, 0) -- (0.65, 0);
\draw[darkgreen, <-] (0.5, -0.1) -- (0.5, 0.1);
\end{tikzpicture}
}}
$
\\
\hline\hline
$
\vcenter{\hbox{
\begin{tikzpicture}[scale=1.5]
\draw (0, 0) -- (0, 1.5);
\draw (1, 0) -- (1, 1.5);
\draw (2, 0) -- (2, 1.5);
\draw (0, 0.5) -- (2, 0.5) to[out=0, in=-90] (2.1, 0.6) to[out=90, in=0] (2, 0.7);
\draw (0, 1) -- (1, 1) to[out=0, in=90] (1.1, 0.9) to[out=-90, in=0] (1, 0.8);
\node at (0, 1.7){$\;$};
\node at (0, -0.2){$\;$};
\end{tikzpicture}
}}
\longrightarrow
\vcenter{\hbox{
\begin{tikzpicture}[scale=1.5]
\draw (0, 0) -- (0, 1.5);
\draw (1, 0) -- (1, 1.5);
\draw (2, 0) -- (2, 1.5);
\draw (1, 0.5) -- (2, 0.5) to[out=0, in=90] (2.1, 0.4) to[out=-90, in=0] (2, 0.3);
\draw (0, 1) -- (2, 1) to[out=0, in=-90] (2.1, 1.1) to[out=90, in=0] (2, 1.2);
\node at (0, 1.7){$\;$};
\node at (0, -0.2){$\;$};
\end{tikzpicture}
}}
$
& 
$
\vcenter{\hbox{
\begin{tikzpicture}[scale=1.5]
\draw[gray, dotted] (0, 0) -- (0, 1.5);
\draw[gray, dotted] (1, 0) -- (1, 1.5);
\draw[gray, dotted] (2, 0) -- (2, 1.5);
\draw[green] (0.5, 0.75) to[out=-90, in=90] (1.5, 0);
\draw (0.65, 0.75) to[out=-90, in=90] (1.65, 0.05) -- (1.65, 0);
\draw (0.35, 0.75) -- (0.35, 0.7) to[out=-90, in=90] (1.35, 0);
\filldraw[white, opacity=0.9] (0.85, 0) -- (1.15, 0) -- (1.15, 1.5) -- (0.85, 1.5) -- cycle;
\draw (0.85, 1.5) -- (0.85, 1.15) to[out=150, in=90] (0.35, 0.75);
\filldraw[white, opacity=0.8] (0.65, 0.75) to[out=90, in=-90] (0.35, 1.5) -- (0.35, 0.75) -- cycle;
\draw[green] (0.5, 1.5) -- (0.5, 0.75);
\draw (0.65, 1.5) to[out=-90, in=90] (0.35, 0.75);
\draw[white, line width=4, opacity=0.9] (0.65, 0.75) to[out=90, in=-90] (0.35, 1.5);
\draw (0.65, 0.75) to[out=90, in=-90] (0.35, 1.5);
\draw (0.85, 0) -- (0.85, 0.75) to[out=90, in=0] (0.75, 0.95) to[out=180, in=90] (0.65, 0.75);
\draw (1.15, 0) -- (1.15, 1.5);
\draw[green] (1.0, 1.5) -- (1.0, 0);
\draw[very thick] (0.35, 0.75) -- (0.65, 0.75);
\draw[darkgreen, very thick] (0.85, 0) -- (1.15, 0);
\draw[darkgreen, ->] (1.0, -0.1) -- (1.0, 0.1);
\draw[darkgreen, very thick] (0.85, 1.5) -- (1.15, 1.5);
\draw[darkgreen, ->] (1.0, 1.4) -- (1.0, 1.6);
\draw[darkgreen, very thick] (1.35, 0) -- (1.65, 0);
\draw[darkgreen, <-] (1.5, -0.1) -- (1.5, 0.1);
\draw[darkgreen, very thick] (0.35, 1.5) -- (0.65, 1.5);
\draw[darkgreen, <-] (0.5, 1.4) -- (0.5, 1.6);
\end{tikzpicture}
}}
$
\\
\hline
$
\vcenter{\hbox{
\begin{tikzpicture}[yscale=-1, scale=1.5]
\draw (0, 0) -- (0, 1.5);
\draw (1, 0) -- (1, 1.5);
\draw (2, 0) -- (2, 1.5);
\draw (0, 0.5) -- (2, 0.5) to[out=0, in=-90] (2.1, 0.6) to[out=90, in=0] (2, 0.7);
\draw (0, 1) -- (1, 1) to[out=0, in=90] (1.1, 0.9) to[out=-90, in=0] (1, 0.8);
\node at (0, 1.7){$\;$};
\node at (0, -0.2){$\;$};
\end{tikzpicture}
}}
\longrightarrow
\vcenter{\hbox{
\begin{tikzpicture}[yscale=-1, scale=1.5]
\draw (0, 0) -- (0, 1.5);
\draw (1, 0) -- (1, 1.5);
\draw (2, 0) -- (2, 1.5);
\draw (1, 0.5) -- (2, 0.5) to[out=0, in=90] (2.1, 0.4) to[out=-90, in=0] (2, 0.3);
\draw (0, 1) -- (2, 1) to[out=0, in=-90] (2.1, 1.1) to[out=90, in=0] (2, 1.2);
\node at (0, 1.7){$\;$};
\node at (0, -0.2){$\;$};
\end{tikzpicture}
}}
$
& 
$
\vcenter{\hbox{
\begin{tikzpicture}[yscale=-1, scale=1.5]
\draw[gray, dotted] (0, 0) -- (0, 1.5);
\draw[gray, dotted] (1, 0) -- (1, 1.5);
\draw[gray, dotted] (2, 0) -- (2, 1.5);
\draw[green] (0.5, 0.75) to[out=-90, in=90] (1.5, 0);
\draw (0.65, 0.75) to[out=-90, in=90] (1.65, 0.05) -- (1.65, 0);
\draw (0.35, 0.75) -- (0.35, 0.7) to[out=-90, in=90] (1.35, 0);
\filldraw[white, opacity=0.9] (0.85, 0) -- (1.15, 0) -- (1.15, 1.5) -- (0.85, 1.5) -- cycle;
\draw (0.85, 1.5) -- (0.85, 1.15) to[out=150, in=90] (0.35, 0.75);
\filldraw[white, opacity=0.8] (0.65, 0.75) to[out=90, in=-90] (0.35, 1.5) -- (0.35, 0.75) -- cycle;
\draw[green] (0.5, 1.5) -- (0.5, 0.75);
\draw (0.65, 1.5) to[out=-90, in=90] (0.35, 0.75);
\draw[white, line width=4, opacity=0.9] (0.65, 0.75) to[out=90, in=-90] (0.35, 1.5);
\draw (0.65, 0.75) to[out=90, in=-90] (0.35, 1.5);
\draw (0.85, 0) -- (0.85, 0.75) to[out=90, in=0] (0.75, 0.95) to[out=180, in=90] (0.65, 0.75);
\draw (1.15, 0) -- (1.15, 1.5);
\draw[green] (1.0, 1.5) -- (1.0, 0);
\draw[very thick] (0.35, 0.75) -- (0.65, 0.75);
\draw[darkgreen, very thick] (0.85, 0) -- (1.15, 0);
\draw[darkgreen, ->] (1.0, -0.1) -- (1.0, 0.1);
\draw[darkgreen, very thick] (0.85, 1.5) -- (1.15, 1.5);
\draw[darkgreen, ->] (1.0, 1.4) -- (1.0, 1.6);
\draw[darkgreen, very thick] (1.35, 0) -- (1.65, 0);
\draw[darkgreen, <-] (1.5, -0.1) -- (1.5, 0.1);
\draw[darkgreen, very thick] (0.35, 1.5) -- (0.65, 1.5);
\draw[darkgreen, <-] (0.5, 1.4) -- (0.5, 1.6);
\end{tikzpicture}
}}
$
\\
\hline
\end{tabular}
\caption{Dictionary translating Rampichini movies between bands of opposite signs to knot holders}
\label{tab:knot-holder-dictionary-1}
\end{table}

\begin{table}[htbp]
\centering
\begin{tabular}{|c|c|}
\hline
Elementary Rampichini movies & Knot holders \\
\hline\hline
$
\vcenter{\hbox{
\begin{tikzpicture}[scale=1.5]
\draw (0, 0) -- (0, 1.5);
\draw (1, 0) -- (1, 1.5);
\draw (2, 0) -- (2, 1.5);
\draw (0, 0.5) -- (1, 0.5) to[out=0, in=-90] (1.1, 0.6) to[out=90, in=0] (1, 0.7);
\draw (1, 1) -- (2, 1) to[out=0, in=-90] (2.1, 1.1) to[out=90, in=0] (2, 1.2);
\node at (0, 1.7){$\;$};
\node at (0, -0.2){$\;$};
\end{tikzpicture}
}}
\longrightarrow
\vcenter{\hbox{
\begin{tikzpicture}[scale=1.5]
\draw (0, 0) -- (0, 1.5);
\draw (1, 0) -- (1, 1.5);
\draw (2, 0) -- (2, 1.5);
\draw (0, 0.5) -- (2, 0.5) to[out=0, in=-90] (2.1, 0.6) to[out=90, in=0] (2, 0.7);
\draw (0, 1) -- (1, 1) to[out=0, in=-90] (1.1, 1.1) to[out=90, in=0] (1, 1.2);
\node at (0, 1.7){$\;$};
\node at (0, -0.2){$\;$};
\end{tikzpicture}
}}
$ &  
$
\vcenter{\hbox{
\begin{tikzpicture}[scale=1.5]
\draw[gray, dotted] (0, 0) -- (0, 1.5);
\draw[gray, dotted] (1, 0) -- (1, 1.5);
\draw[gray, dotted] (2, 0) -- (2, 1.5);
\draw (0.35, 0) -- (0.35, 1.5);
\draw (1.35, 0.3) to[out=90, in=-90] (0.85, 1.2);
\draw (1.65, 0.3) to[out=90, in=-90] (1.15, 1.2);
\draw[green] (1.5, 0.3) to[out=90, in=-90] (1, 1.2);
\draw[red] (0.65, 0.75) to[out=70, in=-90] (1, 1.2);
\draw[green] (0.65, 0.75) to[out=50, in=-110] (1, 1.2);
\filldraw[white, opacity=0.8] (0.65, 0.75) to[out=70, in=-90] (0.85, 1.2) -- (1.15, 1.2) to[out=-90, in=90] (0.65, 0) -- cycle;
\draw (0.65, 0) to[out=90, in=-90] (1.15, 1.2);
\draw (0.65, 1.5) -- (0.65, 0.75) to[out=70, in=-90] (0.85, 1.2);
\draw[green] (0.5, 1.5) -- (0.5, 0);
\draw[darkgreen, very thick] (0.35, 0) -- (0.65, 0);
\draw[darkgreen, ->] (0.5, -0.1) -- (0.5, 0.1);
\draw[darkgreen, very thick] (0.35, 1.5) -- (0.65, 1.5);
\draw[darkgreen, ->] (0.5, 1.4) -- (0.5, 1.6);
\draw[darkgreen, very thick] (1.35, 0.3) -- (1.65, 0.3);
\draw[darkgreen, ->] (1.5, 0.2) -- (1.5, 0.4);
\draw[darkgreen, very thick] (0.85, 1.2) -- (1.15, 1.2);
\draw[darkgreen, ->] (1, 1.1) -- (1, 1.3);
\end{tikzpicture}
}}
$
\\
\hline
$
\vcenter{\hbox{
\begin{tikzpicture}[scale=1.5]
\draw (0, 0) -- (0, 1.5);
\draw (1, 0) -- (1, 1.5);
\draw (2, 0) -- (2, 1.5);
\draw (0, 0.5) -- (2, 0.5) to[out=0, in=-90] (2.1, 0.6) to[out=90, in=0] (2, 0.7);
\draw (0, 1) -- (1, 1) to[out=0, in=-90] (1.1, 1.1) to[out=90, in=0] (1, 1.2);
\node at (0, 1.7){$\;$};
\node at (0, -0.2){$\;$};
\end{tikzpicture}
}}
\longrightarrow
\vcenter{\hbox{
\begin{tikzpicture}[scale=1.5]
\draw (0, 0) -- (0, 1.5);
\draw (1, 0) -- (1, 1.5);
\draw (2, 0) -- (2, 1.5);
\draw (0, 0.5) -- (1, 0.5) to[out=0, in=-90] (1.1, 0.6) to[out=90, in=0] (1, 0.7);
\draw (1, 1) -- (2, 1) to[out=0, in=-90] (2.1, 1.1) to[out=90, in=0] (2, 1.2);
\node at (0, 1.7){$\;$};
\node at (0, -0.2){$\;$};
\end{tikzpicture}
}}
$ &  
$
\vcenter{\hbox{
\begin{tikzpicture}[scale=1.5]
\draw[gray, dotted] (0, 0) -- (0, 1.5);
\draw[gray, dotted] (1, 0) -- (1, 1.5);
\draw[gray, dotted] (2, 0) -- (2, 1.5);
\draw (0.35, 0.3) -- (0.35, 1.2);
\draw (0.85, 0.0) to[out=90, in=-90] (1.35, 1.5);
\draw[green] (1.0, 0.0) to[out=90, in=-90] (1.5, 1.5);
\filldraw[white, opacity=0.8] (0.65, 0.80) to[out=60, in=-90] (1.65, 1.5) -- (1.35, 1.5) to[out=-90, in=90] (0.65, 0.3) -- cycle;
\draw (0.65, 0.3) to[out=90, in=-90] (1.35, 1.5);
\draw[white, line width=5, opacity=0.9] (0.65, 0.80) to[out=60, in=-90] (1.65, 1.5);
\draw (1.15, 0.0) to[out=90, in=-90] (1.65, 1.5);
\draw (0.65, 1.2) -- (0.65, 0.80) to[out=60, in=-90] (1.65, 1.5);
\draw[green] (0.5, 0.3) -- (0.5, 1.2);
\draw[darkgreen, very thick] (0.35, 0.3) -- (0.65, 0.3);
\draw[darkgreen, ->] (0.5, 0.2) -- (0.5, 0.4);
\draw[darkgreen, very thick] (0.35, 1.2) -- (0.65, 1.2);
\draw[darkgreen, ->] (0.5, 1.1) -- (0.5, 1.3);
\draw[darkgreen, very thick] (0.85, 0.0) -- (1.15, 0.0);
\draw[darkgreen, ->] (1.0, -0.1) -- (1.0, 0.1);
\draw[darkgreen, very thick] (1.35, 1.5) -- (1.65, 1.5);
\draw[darkgreen, ->] (1.5, 1.4) -- (1.5, 1.6);
\end{tikzpicture}
}}
$
\\
\hline\hline
$
\vcenter{\hbox{
\begin{tikzpicture}[scale=1.5]
\draw (0, 0) -- (0, 1.5);
\draw (1, 0) -- (1, 1.5);
\draw (2, 0) -- (2, 1.5);
\draw (0, 0.5) -- (2, 0.5) to[out=0, in=-90] (2.1, 0.6) to[out=90, in=0] (2, 0.7);
\draw (0, 1) -- (1, 1) to[out=0, in=-90] (1.1, 1.1) to[out=90, in=0] (1, 1.2);
\node at (0, 1.7){$\;$};
\node at (0, -0.2){$\;$};
\end{tikzpicture}
}}
\longrightarrow
\vcenter{\hbox{
\begin{tikzpicture}[scale=1.5]
\draw (0, 0) -- (0, 1.5);
\draw (1, 0) -- (1, 1.5);
\draw (2, 0) -- (2, 1.5);
\draw (1, 0.5) -- (2, 0.5) to[out=0, in=-90] (2.1, 0.6) to[out=90, in=0] (2, 0.7);
\draw (0, 1) -- (2, 1) to[out=0, in=-90] (2.1, 1.1) to[out=90, in=0] (2, 1.2);
\node at (0, 1.7){$\;$};
\node at (0, -0.2){$\;$};
\end{tikzpicture}
}}
$ &  
$
\vcenter{\hbox{
\begin{tikzpicture}[scale=1.5]
\draw[gray, dotted] (0, 0) -- (0, 1.5);
\draw[gray, dotted] (1, 0) -- (1, 1.5);
\draw[gray, dotted] (2, 0) -- (2, 1.5);
\draw (0.85, 0.0) -- (0.85, 0.3) to[out=90, in=-90] (0.35, 0.75);
\draw[red] (0.85, 0.6) to[out=130, in=-90] (0.5, 0.75);
\draw[green] (0.85, 0.6) to[out=160, in=-60] (0.5, 0.75);
\filldraw[white, opacity=0.8] (0.35, 0.3) to[out=90, in=-90] (0.65, 0.75) -- (0.35, 0.75) to[out=-90, in=90] (0.65, 0.3) -- cycle;
\draw (0.65, 0.3) to[out=90, in=-90] (0.35, 0.75);
\draw[green] (0.5, 0.3) -- (0.5, 0.75) to[out=90, in=-90] (1.5, 1.2);
\draw[white, line width=4, opacity=0.9] (0.35, 0.3) to[out=90, in=-90] (0.65, 0.75);
\draw (0.35, 0.3) to[out=90, in=-90] (0.65, 0.75);
\draw (0.35, 0.75) -- (0.35, 0.85) to[out=90, in=-90] (1.35, 1.2);
\draw (0.65, 0.75) to[out=90, in=-90] (1.65, 1.10) -- (1.65, 1.2);
\filldraw[white, opacity=0.8] (0.85, 0.75) -- (0.85, 1.5) -- (1.15, 1.5) -- (1.15, 0.75) -- cycle;
\draw (1.15, 0.0) -- (1.15, 1.5);
\draw (0.85, 1.5) -- (0.85, 0.6) to[out=120, in=-90] (0.65, 0.75);
\draw[green] (1.0, 0.0) -- (1.0, 1.5);
\draw[very thick] (0.35, 0.75) -- (0.65, 0.75);
\draw[darkgreen, very thick] (0.35, 0.3) -- (0.65, 0.3);
\draw[darkgreen, ->] (0.5, 0.2) -- (0.5, 0.4);
\draw[darkgreen, very thick] (1.35, 1.2) -- (1.65, 1.2);
\draw[darkgreen, ->] (1.5, 1.1) -- (1.5, 1.3);
\draw[darkgreen, very thick] (0.85, 0.0) -- (1.15, 0.0);
\draw[darkgreen, ->] (1.0, -0.1) -- (1.0, 0.1);
\draw[darkgreen, very thick] (0.85, 1.5) -- (1.15, 1.5);
\draw[darkgreen, ->] (1.0, 1.4) -- (1.0, 1.6);
\end{tikzpicture}
}}
$
\\
\hline
$
\vcenter{\hbox{
\begin{tikzpicture}[scale=1.5]
\draw (0, 0) -- (0, 1.5);
\draw (1, 0) -- (1, 1.5);
\draw (2, 0) -- (2, 1.5);
\draw (1, 0.5) -- (2, 0.5) to[out=0, in=-90] (2.1, 0.6) to[out=90, in=0] (2, 0.7);
\draw (0, 1) -- (2, 1) to[out=0, in=-90] (2.1, 1.1) to[out=90, in=0] (2, 1.2);
\node at (0, 1.7){$\;$};
\node at (0, -0.2){$\;$};
\end{tikzpicture}
}}
\longrightarrow
\vcenter{\hbox{
\begin{tikzpicture}[scale=1.5]
\draw (0, 0) -- (0, 1.5);
\draw (1, 0) -- (1, 1.5);
\draw (2, 0) -- (2, 1.5);
\draw (0, 0.5) -- (2, 0.5) to[out=0, in=-90] (2.1, 0.6) to[out=90, in=0] (2, 0.7);
\draw (0, 1) -- (1, 1) to[out=0, in=-90] (1.1, 1.1) to[out=90, in=0] (1, 1.2);
\node at (0, 1.7){$\;$};
\node at (0, -0.2){$\;$};
\end{tikzpicture}
}}
$ &  
$
\vcenter{\hbox{
\begin{tikzpicture}[scale=1.5]
\draw[gray, dotted] (0, 0) -- (0, 1.5);
\draw[gray, dotted] (1, 0) -- (1, 1.5);
\draw[gray, dotted] (2, 0) -- (2, 1.5);
\draw (1.35, 0) to[out=90, in=-90] (1.65, 0.45);
\draw[green] (1.5, 0) -- (1.5, 0.45);
\draw[white, line width=4, opacity=0.9] (1.65, 0) to[out=90, in=-90] (1.35, 0.45);
\draw (1.65, 0) to[out=90, in=-90] (1.35, 0.45);
\draw (1.35, 0.45) to[out=90, in=-90] (0.35, 1.45) --  (0.35, 1.5);
\draw (1.65, 0.45) -- (1.65, 0.55) to[out=90, in=-90] (0.65, 1.5);
\draw[green] (1.5, 0.45) to[out=90, in=-90] (0.5, 1.5);
\filldraw[white, opacity=0.8] (0.85, 0.75) -- (0.85, 1.5) -- (1.15, 1.5) -- (1.15, 0.75) -- cycle;
\filldraw[white, opacity=0.8] (0.85, 0.3) to[out=90, in=-90] (0.35, 1.4) -- (0.35, 1.5) -- (0.65, 1.5) to[out=-90, in=120] (0.85, 0.75) -- cycle;
\draw (1.15, 0.3) -- (1.15, 1.2);
\draw (0.85, 1.2) -- (0.85, 0.75) to[out=120, in=-90] (0.65, 1.5);
\draw (0.85, 0.3) to[out=90, in=-90] (0.35, 1.4) -- (0.35, 1.5);
\draw[green] (1.0, 0.3) -- (1.0, 1.2);
\draw[darkgreen, very thick] (1.35, 0) -- (1.65, 0);
\draw[darkgreen, ->] (1.5, -0.1) -- (1.5, 0.1);
\draw[darkgreen, very thick] (0.35, 1.5) -- (0.65, 1.5);
\draw[darkgreen, ->] (0.5, 1.4) -- (0.5, 1.6);
\draw[darkgreen, very thick] (0.85, 0.3) -- (1.15, 0.3);
\draw[darkgreen, ->] (1.0, 0.2) -- (1.0, 0.4);
\draw[darkgreen, very thick] (0.85, 1.2) -- (1.15, 1.2);
\draw[darkgreen, ->] (1.0, 1.1) -- (1.0, 1.3);
\end{tikzpicture}
}}
$
\\
\hline\hline
$
\vcenter{\hbox{
\begin{tikzpicture}[scale=1.5]
\draw (0, 0) -- (0, 1.5);
\draw (1, 0) -- (1, 1.5);
\draw (2, 0) -- (2, 1.5);
\draw (1, 0.5) -- (2, 0.5) to[out=0, in=-90] (2.1, 0.6) to[out=90, in=0] (2, 0.7);
\draw (0, 1) -- (2, 1) to[out=0, in=-90] (2.1, 1.1) to[out=90, in=0] (2, 1.2);
\node at (0, 1.7){$\;$};
\node at (0, -0.2){$\;$};
\end{tikzpicture}
}}
\longrightarrow
\vcenter{\hbox{
\begin{tikzpicture}[scale=1.5]
\draw (0, 0) -- (0, 1.5);
\draw (1, 0) -- (1, 1.5);
\draw (2, 0) -- (2, 1.5);
\draw (0, 0.5) -- (1, 0.5) to[out=0, in=-90] (1.1, 0.6) to[out=90, in=0] (1, 0.7);
\draw (1, 1) -- (2, 1) to[out=0, in=-90] (2.1, 1.1) to[out=90, in=0] (2, 1.2);
\node at (0, 1.7){$\;$};
\node at (0, -0.2){$\;$};
\end{tikzpicture}
}}
$ & 
$
\vcenter{\hbox{
\begin{tikzpicture}[scale=1.5]
\draw[gray, dotted] (0, 0) -- (0, 1.5);
\draw[gray, dotted] (1, 0) -- (1, 1.5);
\draw[gray, dotted] (2, 0) -- (2, 1.5);
\draw (1.35, 0) to[out=90, in=-90] (1.65, 0.4);
\draw (1.65, 1.1) to[out=90, in=-90] (1.35, 1.5);
\draw (1.65, 0.4) -- (1.65, 1.1);
\draw (1.35, 0.4) to[out=90, in=-90] (0.35, 1.2);
\draw (1.35, 1.1) -- (1.35, 0.8) to[out=140, in=-90] (0.65, 1.2);
\draw[green] (1.35, 0.8) to[out=160, in=-70] (0.5, 1.2);
\draw[red] (1.35, 0.8) to[out=150, in=-80] (0.5, 1.2);
\filldraw[white, opacity=0.8] (0.85, 0.3) to[out=90, in=-90] (0.35, 1.2) -- (0.65, 1.2) to[out=-90, in=10] (1.15, 0.3) -- cycle;
\draw[green] (1.5, 0) -- (1.5, 1.5);
\draw[white, line width=5, opacity=0.9] (1.65, 0) to[out=90, in=-90] (1.35, 0.4);
\draw (1.65, 0) to[out=90, in=-90] (1.35, 0.4);
\draw[white, line width=5, opacity=0.9] (1.35, 1.1) to[out=90, in=-90] (1.65, 1.5);
\draw (1.35, 1.1) to[out=90, in=-90] (1.65, 1.5);
\draw (0.85, 0.3) to[out=90, in=-90] (0.35, 1.2);
\draw (1.15, 0.3) to[out=90, in=-90] (0.65, 1.2);
\draw[green] (1, 0.3) to[out=90, in=-90] (0.5, 1.2);
\draw[darkgreen, very thick] (1.35, 0) -- (1.65, 0);
\draw[darkgreen, ->] (1.5, -0.1) -- (1.5, 0.1);
\draw[darkgreen, very thick] (1.35, 1.5) -- (1.65, 1.5);
\draw[darkgreen, ->] (1.5, 1.4) -- (1.5, 1.6);
\draw[darkgreen, very thick] (0.35, 1.2) -- (0.65, 1.2);
\draw[darkgreen, ->] (0.5, 1.1) -- (0.5, 1.3);
\draw[darkgreen, very thick] (0.85, 0.3) -- (1.15, 0.3);
\draw[darkgreen, ->] (1.0, 0.2) -- (1.0, 0.4);
\end{tikzpicture}
}}
$
\\
\hline
$
\vcenter{\hbox{
\begin{tikzpicture}[scale=1.5]
\draw (0, 0) -- (0, 1.5);
\draw (1, 0) -- (1, 1.5);
\draw (2, 0) -- (2, 1.5);
\draw (0, 0.5) -- (1, 0.5) to[out=0, in=-90] (1.1, 0.6) to[out=90, in=0] (1, 0.7);
\draw (1, 1) -- (2, 1) to[out=0, in=-90] (2.1, 1.1) to[out=90, in=0] (2, 1.2);
\node at (0, 1.7){$\;$};
\node at (0, -0.2){$\;$};
\end{tikzpicture}
}}
\longrightarrow
\vcenter{\hbox{
\begin{tikzpicture}[scale=1.5]
\draw (0, 0) -- (0, 1.5);
\draw (1, 0) -- (1, 1.5);
\draw (2, 0) -- (2, 1.5);
\draw (1, 0.5) -- (2, 0.5) to[out=0, in=-90] (2.1, 0.6) to[out=90, in=0] (2, 0.7);
\draw (0, 1) -- (2, 1) to[out=0, in=-90] (2.1, 1.1) to[out=90, in=0] (2, 1.2);
\node at (0, 1.7){$\;$};
\node at (0, -0.2){$\;$};
\end{tikzpicture}
}}
$ & 
$
\vcenter{\hbox{
\begin{tikzpicture}[scale=1.5]
\draw[gray, dotted] (0, 0) -- (0, 1.5);
\draw[gray, dotted] (1, 0) -- (1, 1.5);
\draw[gray, dotted] (2, 0) -- (2, 1.5);
\draw (1.35, 0.3) -- (1.35, 1.2);
\draw (1.65, 1.2) -- (1.65, 0.6);
\draw[green] (1.5, 0.3) to[out=90, in=-90] (1.5, 1.2);
\filldraw[white, opacity=0.8] (1.65, 0.6) to[out=40, in=-90] (1.85, 0.7) to[out=90, in=-90] (0.85, 1.3) -- (0.85, 1.5) -- (1.15, 1.5) -- (1.15, 1.4) to[out=-90, in=90] (2.15, 0.7) to[out=-90, in=90] (1.65, 0.3) -- cycle;
\draw (1.65, 0.6) to[out=40, in=-90] (1.85, 0.7);
\draw (1.65, 0.3) to[out=90, in=-90] (2.15, 0.7);
\draw (1.85, 0.7) to[out=90, in=-90] (0.85, 1.3) -- (0.85, 1.5);
\draw (2.15, 0.7) to[out=90, in=-90] (1.15, 1.4) -- (1.15, 1.5);
\filldraw[white, opacity=0.8] (0.35, 0) to[out=90, in=-90] (0.85, 1.5) -- (1.15, 1.5) to[out=-90, in=90] (0.65, 0) -- cycle;
\draw (0.35, 0) to[out=90, in=-90] (0.85, 1.5);
\draw (0.65, 0) to[out=90, in=-90] (1.15, 1.5);
\draw[green] (0.5, 0) to[out=90, in=-90] (1, 1.5);
\draw[darkgreen, very thick] (0.35, 0) -- (0.65, 0);
\draw[darkgreen, ->] (0.5, -0.1) -- (0.5, 0.1);
\draw[darkgreen, very thick] (0.85, 1.5) -- (1.15, 1.5);
\draw[darkgreen, ->] (1.0, 1.4) -- (1.0, 1.6);
\draw[darkgreen, very thick] (1.35, 0.3) -- (1.65, 0.3);
\draw[darkgreen, ->] (1.5, 0.2) -- (1.5, 0.4);
\draw[darkgreen, very thick] (1.35, 1.2) -- (1.65, 1.2);
\draw[darkgreen, ->] (1.5, 1.1) -- (1.5, 1.3);
\end{tikzpicture}
}}
$
\\
\hline
\end{tabular}
\caption{Dictionary translating Rampichini movies between bands of the same sign to knot holders (drawn for positive bands; for negative bands, take appropriate mirror images)}
\label{tab:knot-holder-dictionary-2}
\end{table}

In this way, by composing the local knot holders according to the sequence of band slides obtained by the movie of vertical slices of a Rampichini diagram from $\varphi = +\epsilon$ to $\varphi = 2\pi - \epsilon$, we obtain most part of the knot holder, which we simply need to close up according to a twirl. 
In this way, we obtain a canonical knot holder $\mathcal{H}_R \subset S^3 \setminus L$ for any Rampichini diagram $R$ of a P-fibered link $L$; there is an elliptic flow loop along the axis of the P-fibered braid, and all the hyperbolic flow loops are supported on this branched surface $\mathcal{H}_R$.

\begin{rmk}
While we mainly focus on braided open books of $S^3$ in this paper, the above construction works for general braided open books. 
That is, if $M$ is a closed oriented $3$-manifold and $(B_1, \pi_1)$ and $(B_2, \pi_2)$ are mutually braided open book decompositions of $M$, then for each $i = 1, 2$, there is a canonical knot holder $\mathcal{H}_i \subset M \setminus(B_1 \sqcup B_2)$ which supports all hyperbolic flow loops of some flow on $M \setminus B_i$ induced by the fibration $\pi_i : M \setminus B_i \rightarrow S^1$, for which the elliptic flow loops are precisely the components of $B_j$ ($j\neq i$). 
\end{rmk}

\subsection{Examples}\label{subsec:examples}
Here, we illustrate the construction of the knot holder $\mathcal{H}_R$ through various examples. 

\begin{eg}[The $\mathbf{3}_1^r$ knot]
The simplest Rampichini diagram for the $\mathbf{3}_1^r$ knot and the corresponding movie of band words are shown in Figure~\ref{fig:3_1-Rampichini}.\footnote{Although it is not explicitly shown in the movie of charged fence diagrams, the twirl pulls the left strand to the right, i.e., the two vertical strands are swapped.} 
\begin{figure}[htbp]
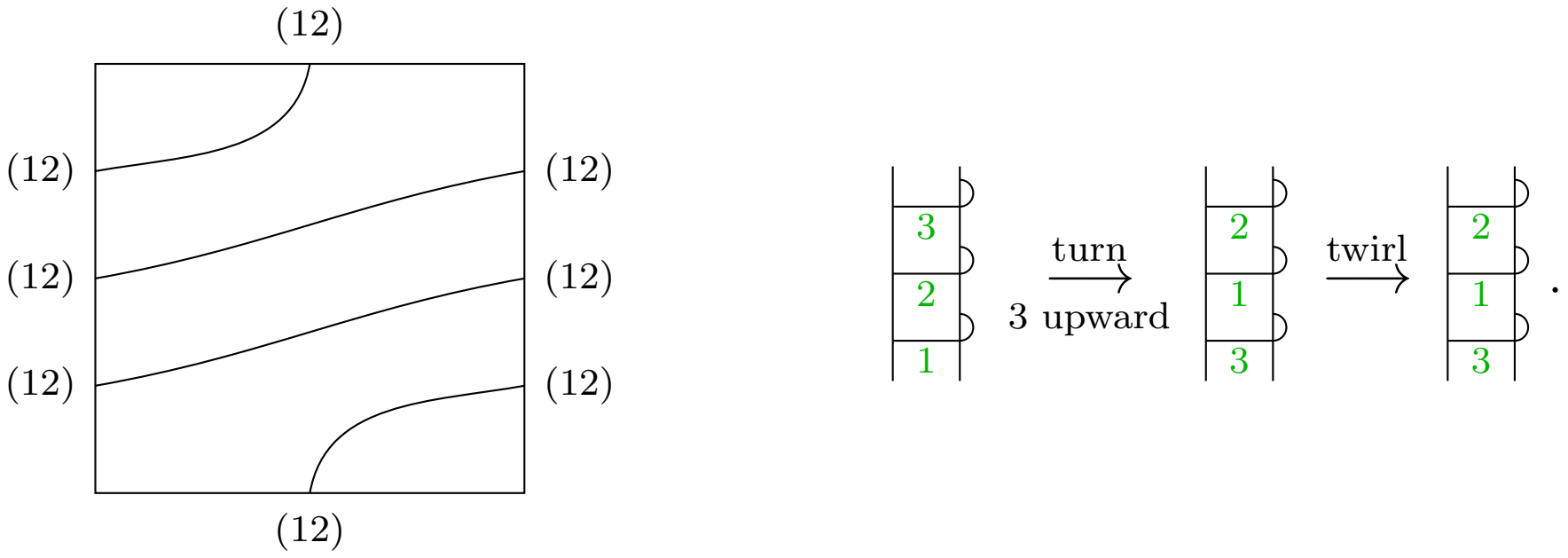

\centering
\[
\vcenter{\hbox{

}}.
\]
\caption{Left: a Rampichini diagram for $\mathbf{3}_1^r$. Right: the corresponding movie of band words.}
\label{fig:3_1-Rampichini}
\end{figure}
The resulting knot holder is shown in Figure~\ref{fig:3_1-knot-holder}, with the twists coming from the twirl.  
\begin{figure}[htbp]
\centering
\[
\vcenter{\hbox{
%
}}
\]
\caption{The knot holder for $\mathbf{3}_1^r$ associated with the Rampichini diagram in Figure~\ref{fig:3_1-Rampichini}}
\label{fig:3_1-knot-holder}
\end{figure}
Another, slightly more complicated Rampichini diagram for the $\mathbf{3}_1^r$ knot is shown in Figure~\ref{fig:3_1-Rampichini-another}, with the corresponding movie of band words in Figure~\ref{fig:3_1-Rampichini-movie-after-Markov}. 
\begin{figure}[htbp]
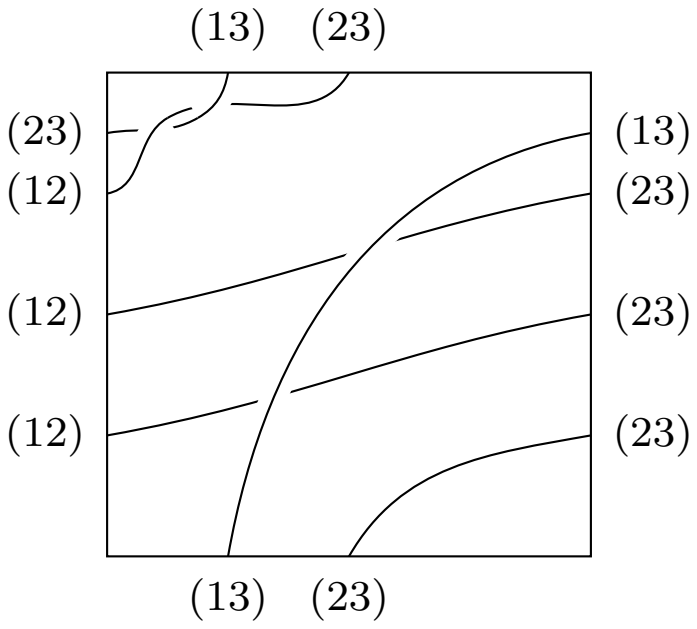

\centering
\[
\vcenter{\hbox{
%
}}
\]
\caption{Another Rampichini diagram for $\mathbf{3}_1^r$}
\label{fig:3_1-Rampichini-another}
\end{figure}
\begin{figure}[htbp]
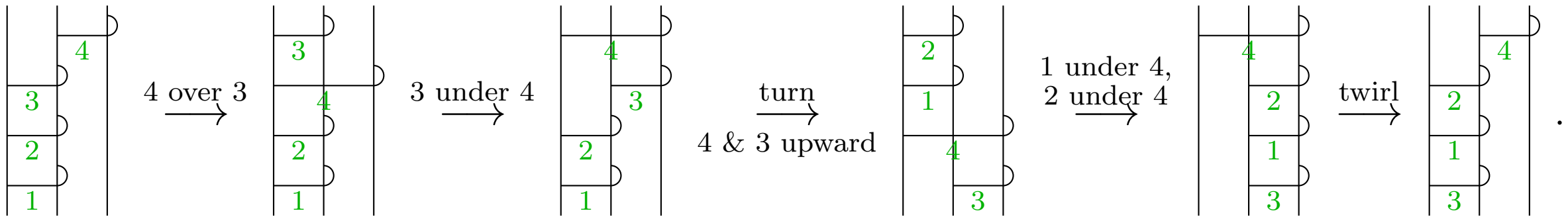

\centering
\[
\vcenter{\hbox{
%
}}.
\]
\caption{The movie of band words for $\mathbf{3}_1^r$ corresponding to the Rampichini diagram in Figure~\ref{fig:3_1-Rampichini-another}}
\label{fig:3_1-Rampichini-movie-after-Markov}
\end{figure}
Applying the dictionary (Table~\ref{tab:knot-holder-dictionary-2}) and closing  up with a twirl in the end, we obtain the knot holder shown in Figure~\ref{fig:3_1-knot-holder-another}. 
\begin{figure}[htbp]
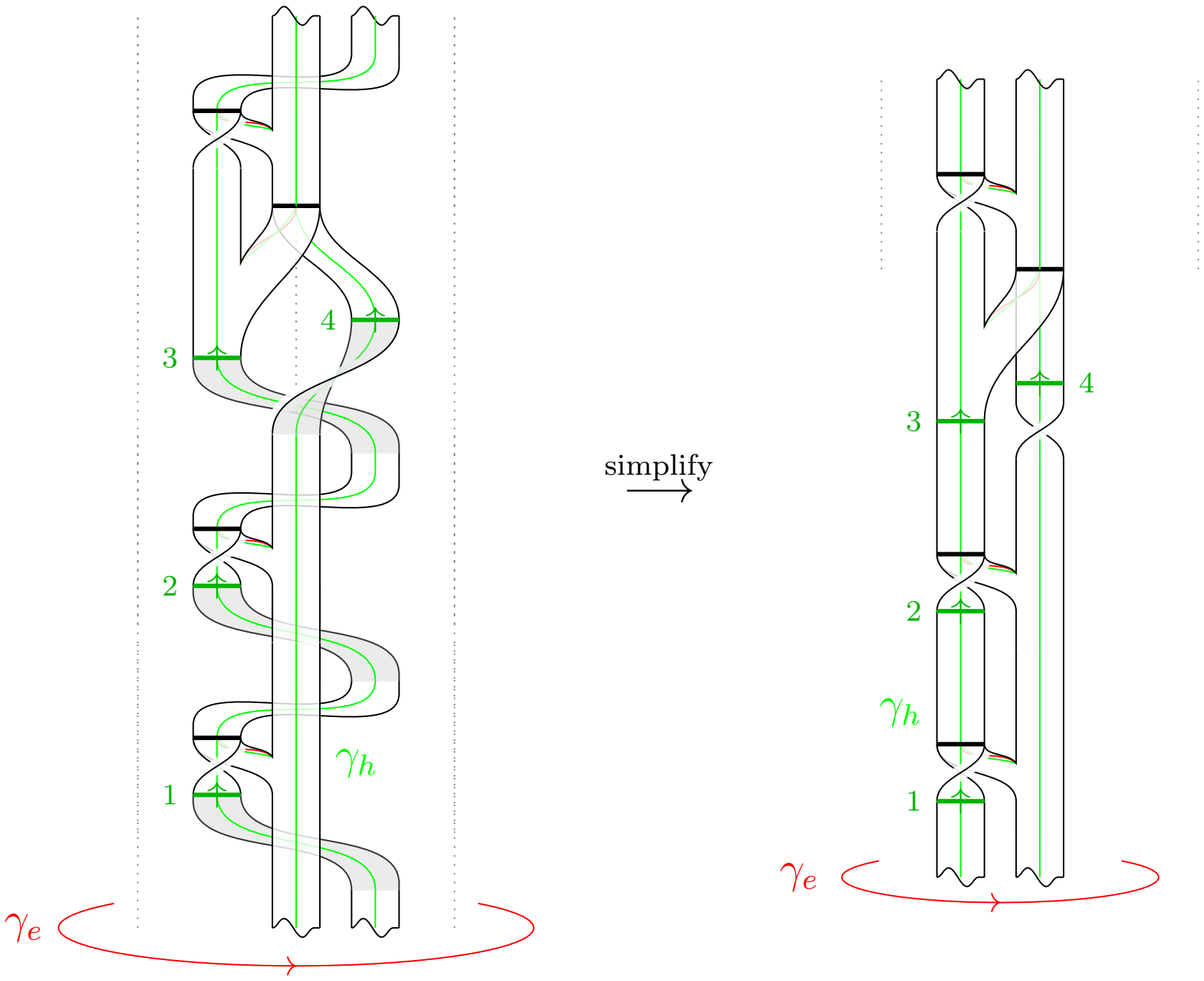

\centering
\[
\vcenter{\hbox{
%
}}
\]
\caption{The knot holder for $\mathbf{3}_1^r$ associated with the Rampichini diagram in Figure~\ref{fig:3_1-Rampichini-another} }
\label{fig:3_1-knot-holder-another}
\end{figure}

In the figures for the knot holders, the top and the bottom are identified, and there is an elliptic flow loop/elliptic framing line $\gamma_e$ along the braid axis. 
The hyperbolic framing line $\gamma_h$ is also highlighted in green. 
The gray-shaded part corresponds to closing up the movie with the twirl. 
Note that, in both cases, these are the same knot holders for braid-homogeneous knots as the one studied in \cite[Example~3.8]{Park_flow-loop}. 
\end{eg}

\begin{eg}[The $\mathbf{4}_1$ knot]
A Rampichini diagram for the $\mathbf{4}_1$ knot is given in Figure~\ref{fig:4_1-Rampichini}. 
\begin{figure}[htbp]
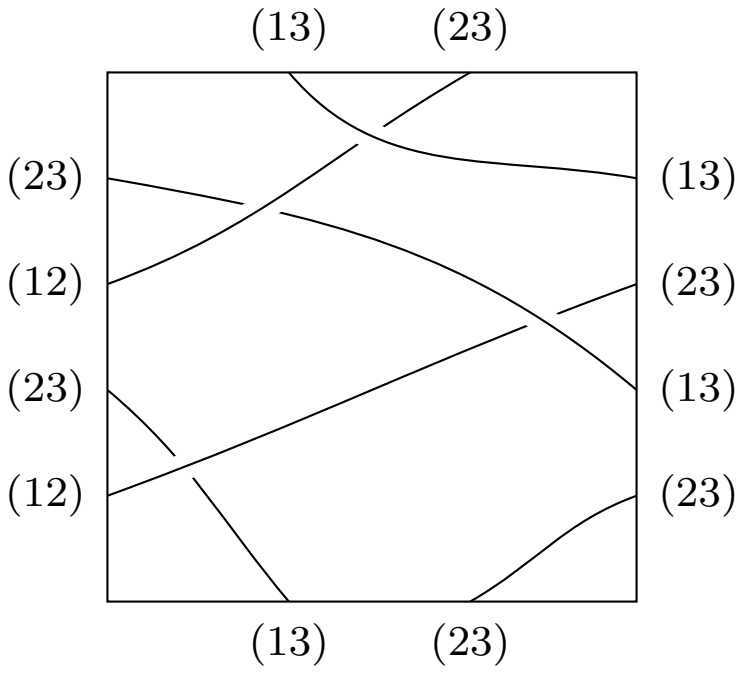

\centering
\[
\vcenter{\hbox{

}}
\]
\caption{A Rampichini diagram for $\mathbf{4_{1}}$}
\label{fig:4_1-Rampichini}
\end{figure}
The corresponding Rampichini movie of band words is given in Figure~\ref{fig:4_1-Rampichini-movie}. 
\begin{figure}[htbp]
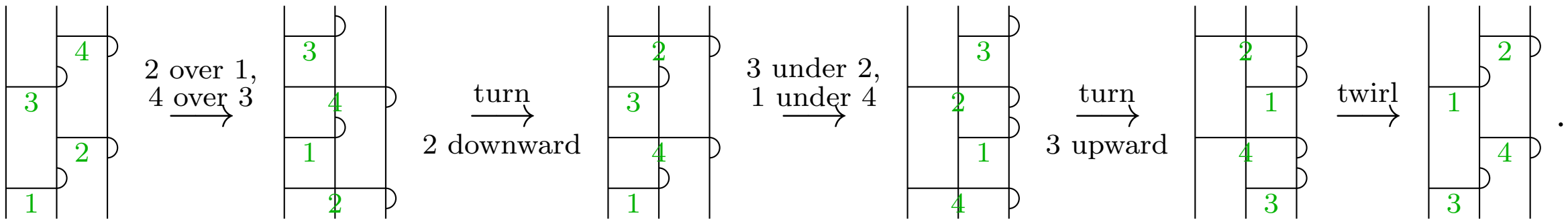

\centering
\[
\vcenter{\hbox{
%
}}
.
\]
\caption{The movie of band words for $\mathbf{4}_1$ corresponding to the Rampichini diagram in Figure~\ref{fig:4_1-Rampichini}}
\label{fig:4_1-Rampichini-movie}
\end{figure}
Applying the dictionary (Table~\ref{tab:knot-holder-dictionary-1}) to this Rampichini movie (and closing it up using the twirl in the end), we obtain the knot holder shown in Figure~\ref{fig:4_1-knot-holder}. 
\begin{figure}[htbp]
\centering
\[
\vcenter{\hbox{
%
}}
\]
\caption{The knot holder for $\mathbf{4}_1$ associated with the Rampichini diagram in Figure~\ref{fig:4_1-Rampichini}}
\label{fig:4_1-knot-holder}
\end{figure}
Note that this is the same knot holder as the one studied in \cite[Example~3.8]{Park_flow-loop}, which, in turn, agrees with the ``branched covering model'' in \cite{BirmanWilliams}. 
\end{eg}

\begin{eg}[The $\mathbf{8_{20}}$ knot]
Let's now consider the $\mathbf{8_{20}}$ knot, which is our first non-braid-homogeneous example. 
A Rampichini diagram for the $\mathbf{8_{20}}$ knot is given in Figure~\ref{fig:8_20-Rampichini}. 
The corresponding movie of band words is given in Figure~\ref{fig:8_20-Rampichini-movie}. 
\begin{figure}[htbp]
\centering
\begin{gather*}
\vcenter{\hbox{

}}
\;.
\end{gather*}
\caption{The movie of band words for $\mathbf{8}_{20}$ corresponding to the Rampichini diagram in Figure~\ref{fig:8_20-Rampichini}}
\label{fig:8_20-Rampichini-movie}
\end{figure}
Applying the dictionary (Table~\ref{tab:knot-holder-dictionary-1}) to this Rampichini movie (and closing it up using the twirl in the end), we obtain the knot holder shown in Figure~\ref{fig:8_20-knot-holder}. 
\begin{figure}[htbp]
\centering
\[
\vcenter{\hbox{
%
}}
\]
\caption{The knot holder for $\mathbf{8}_{20}$ associated with the Rampichini diagram in Figure~\ref{fig:8_20-Rampichini} }
\label{fig:8_20-knot-holder}
\end{figure}

Let's test Conjecture~\ref{conj:flow-loop-count-equals-BPS} on this example. 
Labeling the strips of this knot holder as in the figure, the state sum \cite[Sec.~3.4]{Park_flow-loop} on the knot holder gives: 
\begin{align}\label{eqn:8_20-state-sum}
\Phi_{S^3 \setminus \mathbf{8}_{20}}(x,q)
&= 
\sum_{\substack{a_1, a_2, a_3, a_4, a_5, a_6, b \geq 0 \\ 0\leq \epsilon \leq 1}}
(-x^3)^{\epsilon}
(-1)^{b+a_1+a_2+a_3}
x^{a_1+a_2+a_3+a_4+a_5+a_6} \\*
&\qquad\times
q^{\frac{b^2 + a_1^2 + a_2^2 - a_3^2 - 2a_5^2}{2} + (a_3 + b - a_6) a_3 + (a_5 + b - a_6) a_5 + 2\epsilon (b - a_6)} 
\nonumber
\\*
&\qquad\times
\qbin{a_1}{b}_{q}
\qbin{a_2}{a_1}_{q}
\qbin{a_3 + b - a_6}{a_2}_{q}
\qbin{a_4 + b - a_6}{a_4 - a_3}_{q}
\qbin{a_4}{a_5}_{q^{-1}}
\qbin{b}{a_6 - a_5}_{q}
\nonumber
\\*
&\qquad\cdot
q^{\frac{b + a_1 + a_2 - a_3 - 2a_5}{2} + \frac{a_3 + (a_3 + b - a_6) + a_5 + (a_5 + b - a_6)}{2}}
\cdot q^{-(b - a_6)},
\nonumber
\end{align}
where the last two factors are from the linking with the hyperbolic framing line $\gamma_h$ and with the elliptic framing line $\gamma_e$, respectively. 
Explicitly, we compute
\[
\Phi_{S^3 \setminus \mathbf{8}_{20}}(x,q) = 
1 
+ x 
+ (1 - q - q^3) x^2
+ (-q - q^3 - q^4) x^3
+ (-q^{-1} - q - q^3 - q^4 +q^6 +q^9) x^4
+ O(x^{5}),
\]
which agrees with the BPS $q$-series for $S^3 \setminus \mathbf{8}_{20}$ computed using Verma modules of quantum groups \cite{Par_inverted-state-sum}:\footnote{For $\mathbf{8}_{20}$, $\lambda = 2$ and $g = 2$, so the monomial prefactor is $(-1)^{1+\lambda}
q^{g-\lambda}
x^{-\frac12 + g} = -x^{\frac32}$.}
\begin{align*}
\widehat{Z}_{S^3 \setminus \mathbf{8}_{20}}(x,q)
&=
-x^{\frac{3}{2}}
\left(
1 
+ x 
+ (1 - q - q^3) x^2
+ (-q - q^3 - q^4) x^3
\right. \\
&\qquad\qquad 
\left.
+ (-q^{-1} - q - q^3 - q^4 +q^6 +q^9) x^4
+ O(x^{5})
)\right.
\end{align*}
This is a special case of our main theorem (Theorem~\ref{mainthm:flow-loop-Pfibered}).

\end{eg}

\section{State sum on Rampichini diagrams}\label{sec:state-sum-Rampichini}
In Section~\ref{sec:Rampichini-knot-holders}, we described how to obtain a canonical knot holder $\mathcal{H}_R$ for each Rampichini diagram $R$ of a P-fibered knot $K$. 
Here, we briefly explain how the state sum model for $\Phi_{S^3 \setminus K}(x,q)$ on $\mathcal{H}_R$ can be thought of as a state sum model on the Rampichini diagram itself. 

Let $R$ be a Rampichini diagram. 
We orient the curves on $R$ in the positive $\varphi$-direction.\footnote{
Later, when we invert this state sum, we will invert the strands with negative slope, so that all the strands are oriented in the positive $t$-direction. 
} 
Let us first introduce some terminology: 
\begin{defn}
A \emph{state} on $R$ is an assignment of a non-negative integer to each segment of the Rampichini diagram, together with a choice of $\epsilon \in \{0, 1\}$ (i.e., the elliptic flow loop along the braid axis $A$, which can be thought of as the bottom edge of the Rampichini diagram). 

We say that a state on $R$ is \emph{admissible} if 
\begin{enumerate}
\item at each intersection point of the curves in $R$, the sum of the two numbers assigned to the incoming curves is equal to the sum of the two numbers assigned to the outgoing curves,
\item and moreover, the numbers are preserved along the curves across intersection points corresponding to slips \eqref{eqn:BKL2}. 
\end{enumerate}
\end{defn}
In the state sum of our interest, any non-admissible state will have weight $0$ by definition, so for simplicity of terminology, we will often drop the adjective ``admissible''; by a state, we always mean an admissible state. 

Let $\mathcal{S}(R)$ denote the set of all states on $R$. 
Note that, since the segments of $R$ correspond to strips of the knot holder $\mathcal{H}_R$, there is a natural bijection between the states on $R$ and the states on the knot holder $\mathcal{H}_R$ together with the elliptic flow loop along the braid axis $A$. 
Thus, we have
\[
\Phi_{S^3 \setminus K}(x,q) 
=
\sum_{\sigma \in \mathcal{S}(\mathcal{H}_R,A)} w(\sigma)
= 
\sum_{\sigma \in \mathcal{S}(R)} w(\sigma),
\]
where the first equality is the state sum model on the knot holder \cite[Sec.~3.4]{Park_flow-loop}, and the second equality is just the bijection $\mathcal{S}(\mathcal{H}_R,A) \leftrightarrow \mathcal{S}(R)$. 

In the remainder of this section, we explain how the weight $w(\sigma)$ of any state $\sigma \in \mathcal{S}(R)$ can be computed explicitly as the following product of local factors: 
\begin{align}\label{eqn:weights-after-inversion}
w(\sigma) &= 
(-x^n)^{\epsilon}
\cdot
x^{\text{sum of states at }\varphi=0}
q^{(2\epsilon-1)(\text{signed sum of states at $t=0$})}
q^{\epsilon \cdot (\text{signed number of strands at $t=0$})}
\\
&\qquad\times
\prod_{\text{slides}} (\text{slide factors})
\cdot
\prod_{\text{twirls}}
(\text{twirl factors}), \nonumber
\end{align}
where slides correspond to crossings in the Rampichini diagram, and twirls correspond to intersection points with the vertical line at $\varphi = 2\pi$. 
Here, the $q$-factor in the first line comes from the following 3 contributions:
\begin{itemize}
\item the linking between the elliptic flow loop and the hyperbolic flow loops: 
\[
q^{2\epsilon (\text{signed sum of states at $t=0$})},
\]
where a state is counted with positive (resp., negative) sign if the corresponding strand of the Rampichini diagram is oriented upward (resp., downward), 
\item the linking between the hyperbolic flow loops and the elliptic framing line: 
\[
q^{-(\text{signed sum of states at $t=0$})},
\]
\item the linking between the elliptic flow loop and the hyperbolic framing lines:
\[
q^{\epsilon \cdot (\text{signed number of strands at $t=0$})}.
\]
\end{itemize}

It remains to describe the factors associated with slides and twirls. 
For simplicity of notation, define
\[
\mathsf{T}_{\pm}(a) := (-1)^{a} q^{\pm \frac{a(a+1)}{2}},\quad
\mathsf{C}_{\pm}(a, b) := q^{\pm(ab + \frac{a+b}{2})},
\]
where $\mathsf{T}_{\pm}$ is the local factor for the half-twist of the given sign of a main strip (i.e., one containing the hyperbolic framing line), and $\mathsf{C}_{\pm}$ is the local factor for the crossing of the given sign of two main strips. 

\textbf{Slide factors.}
Each slide factor is the product of two terms: the local slide factor and the global slide factor:
\[
(\text{slide factor}) = (\text{local slide factor}) \cdot (\text{global slide factor}).
\]
\begin{itemize}
\item The local slide factor computes the linking numbers and joining contributions between the two strips involved in the slide. 
These factors are easy to determine from our dictionary between Rampichini movies and knot holders (Tables~\ref{tab:knot-holder-dictionary-1} and \ref{tab:knot-holder-dictionary-2}), and are summarized in Tables~\ref{tab:local-sliding-factors-1} and \ref{tab:local-sliding-factors-2}; they play the role of ``R-matrices'' in this Rampichini state sum. 
\begin{table}[htpb]
\centering
\begin{tabular}{|c|c|}
\hline
type of slide ($i < j < k$) & local slide factor \\
\hline\hline
$\vcenter{\hbox{
\begin{tikzpicture}
\draw[->] (0, 1) -- (1, 0);
\draw[white, line width=5] (0, 0) -- (1, 1);
\draw[->] (0, 0) -- (1, 1);

\node[below] at (0, 0){\tiny $(ij)$};
\node[above] at (0, 1){\tiny $(jk)$};

\node[below] at (1, 0){\tiny $(ik)$};
\node[above] at (1, 1){\tiny $(ij)$};

\node[darkgreen, left] at (0, 0){$a$};
\node[darkgreen, left] at (0, 1){$b$};

\node[darkgreen, right] at (1, 0){$b+c$};
\node[darkgreen, right] at (1, 1){$a-c$};
\end{tikzpicture}
}}$ 
&  
$\qbin{b+c}{b}_{q^{-1}}$
\\
\hline
$\vcenter{\hbox{
\begin{tikzpicture}[yscale=-1]
\draw[->] (0, 1) -- (1, 0);
\draw[white, line width=5] (0, 0) -- (1, 1);
\draw[->] (0, 0) -- (1, 1);

\node[above] at (0, 0){\tiny $(ij)$};
\node[below] at (0, 1){\tiny $(jk)$};

\node[above] at (1, 0){\tiny $(ik)$};
\node[below] at (1, 1){\tiny $(ij)$};

\node[darkgreen, left] at (0, 0){$a$};
\node[darkgreen, left] at (0, 1){$b$};

\node[darkgreen, right] at (1, 0){$b+c$};
\node[darkgreen, right] at (1, 1){$a-c$};
\end{tikzpicture}
}}$ 
& 
$\qbin{b+c}{b}_{q}$
\\
\hline\hline
$\vcenter{\hbox{
\begin{tikzpicture}
\draw[->] (0, 1) -- (1, 0);
\draw[white, line width=5] (0, 0) -- (1, 1);
\draw[->] (0, 0) -- (1, 1);

\node[below] at (0, 0){\tiny $(jk)$};
\node[above] at (0, 1){\tiny $(ik)$};

\node[below] at (1, 0){\tiny $(ij)$};
\node[above] at (1, 1){\tiny $(jk)$};

\node[darkgreen, left] at (0, 0){$a$};
\node[darkgreen, left] at (0, 1){$b$};

\node[darkgreen, right] at (1, 0){$b+c$};
\node[darkgreen, right] at (1, 1){$a-c$};
\end{tikzpicture}
}}$ 
&
$
\mathsf{T}_{-}(a) 
\mathsf{T}_{+}(a-c)
\qbin{b+c}{b}_{q^{-1}}$
\\
\hline
$\vcenter{\hbox{
\begin{tikzpicture}[yscale=-1]
\draw[->] (0, 1) -- (1, 0);
\draw[white, line width=5] (0, 0) -- (1, 1);
\draw[->] (0, 0) -- (1, 1);

\node[above] at (0, 0){\tiny $(jk)$};
\node[below] at (0, 1){\tiny $(ik)$};

\node[above] at (1, 0){\tiny $(ij)$};
\node[below] at (1, 1){\tiny $(jk)$};

\node[darkgreen, left] at (0, 0){$a$};
\node[darkgreen, left] at (0, 1){$b$};

\node[darkgreen, right] at (1, 0){$b+c$};
\node[darkgreen, right] at (1, 1){$a-c$};
\end{tikzpicture}
}}$ 
&
$
\mathsf{T}_{+}(a) 
\mathsf{T}_{-}(a-c)
\qbin{b+c}{b}_{q}$
\\
\hline\hline
$\vcenter{\hbox{
\begin{tikzpicture}
\draw[->] (0, 1) -- (1, 0);
\draw[white, line width=5] (0, 0) -- (1, 1);
\draw[->] (0, 0) -- (1, 1);

\node[below] at (0, 0){\tiny $(ik)$};
\node[above] at (0, 1){\tiny $(ij)$};

\node[below] at (1, 0){\tiny $(jk)$};
\node[above] at (1, 1){\tiny $(ik)$};

\node[darkgreen, left] at (0, 0){$a$};
\node[darkgreen, left] at (0, 1){$b$};

\node[darkgreen, right] at (1, 0){$b+c$};
\node[darkgreen, right] at (1, 1){$a-c$};
\end{tikzpicture}
}}$ 
&
$
\mathsf{T}_{-}(b) 
\mathsf{C}_{-}(a,b+c)
\qbin{b+c}{b}_{q^{-1}}$
\\
\hline
$\vcenter{\hbox{
\begin{tikzpicture}[yscale=-1]
\draw[->] (0, 1) -- (1, 0);
\draw[white, line width=5] (0, 0) -- (1, 1);
\draw[->] (0, 0) -- (1, 1);

\node[above] at (0, 0){\tiny $(ik)$};
\node[below] at (0, 1){\tiny $(ij)$};

\node[above] at (1, 0){\tiny $(jk)$};
\node[below] at (1, 1){\tiny $(ik)$};

\node[darkgreen, left] at (0, 0){$a$};
\node[darkgreen, left] at (0, 1){$b$};

\node[darkgreen, right] at (1, 0){$b+c$};
\node[darkgreen, right] at (1, 1){$a-c$};
\end{tikzpicture}
}}$ 
&
$
\mathsf{T}_{+}(b) 
\mathsf{C}_{+}(a, b+c)
\qbin{b+c}{b}_{q}$
\\
\hline
\end{tabular}
\caption{Dictionary of local band slide factors between curves of opposite slopes, translated from Table~\ref{tab:knot-holder-dictionary-1}}
\label{tab:local-sliding-factors-1}
\end{table}

\begin{table}[htbp]
\centering
\begin{tabular}{|c|c|}
\hline
type of slide ($i < j < k$) & local slide factor \\
\hline\hline
$\vcenter{\hbox{
\begin{tikzpicture}
\draw[->] (0, 0.4) -- (1, 0.6);
\draw[white, line width=5] (0, 0) -- (1, 1);
\draw[->] (0, 0) -- (1, 1);

\node[below] at (0, 0){\tiny $(ij)$};
\node[above] at (0, 0.4){\tiny $(jk)$};

\node[below] at (1, 0.6){\tiny $(ik)$};
\node[above] at (1, 1){\tiny $(ij)$};

\node[darkgreen, left] at (0, 0){$a$};
\node[darkgreen, left] at (0, 0.4){$b$};

\node[darkgreen, right] at (1, 0.6){$b+c$};
\node[darkgreen, right] at (1, 1){$a-c$};
\end{tikzpicture}
}}$  
& 
$q^{\frac{c}{2}} \qbin{b+c}{b}_{q}$
\\
\hline
$\vcenter{\hbox{
\begin{tikzpicture}
\draw[->] (0, 0) -- (1, 1);
\draw[white, line width=5] (0, 0.4) -- (1, 0.6);
\draw[->] (0, 0.4) -- (1, 0.6);

\node[below] at (0, 0){\tiny $(ik)$};
\node[above] at (0, 0.4){\tiny $(ij)$};

\node[below] at (1, 0.6){\tiny $(ij)$};
\node[above] at (1, 1){\tiny $(jk)$};

\node[darkgreen, left] at (0, 0){$b$};
\node[darkgreen, left] at (0, 0.4){$a$};

\node[darkgreen, right] at (1, 0.6){$a-c$};
\node[darkgreen, right] at (1, 1){$b+c$};
\end{tikzpicture}
}}$
 & 
$(-1)^{c} q^{\frac{c^2}{2}}
\qbin{b+c}{b}_{q}$
\\
\hline\hline
$\vcenter{\hbox{
\begin{tikzpicture}
\draw[->] (0, 0.4) -- (1, 0.6);
\draw[white, line width=5] (0, 0) -- (1, 1);
\draw[->] (0, 0) -- (1, 1);

\node[below] at (0, 0){\tiny $(ik)$};
\node[above] at (0, 0.4){\tiny $(ij)$};

\node[below] at (1, 0.6){\tiny $(jk)$};
\node[above] at (1, 1){\tiny $(ik)$};

\node[darkgreen, left] at (0, 0){$a$};
\node[darkgreen, left] at (0, 0.4){$b$};

\node[darkgreen, right] at (1, 0.6){$b+c$};
\node[darkgreen, right] at (1, 1){$a-c$};
\end{tikzpicture}
}}$  
&
$
\mathsf{T}_{+}(b) 
\mathsf{C}_{-}(a-c, b+c) q^{\frac{c}{2}}
\qbin{b+c}{b}_{q}
$
\\
\hline
$\vcenter{\hbox{
\begin{tikzpicture}
\draw[->] (0, 0) -- (1, 1);
\draw[white, line width=5] (0, 0.4) -- (1, 0.6);
\draw[->] (0, 0.4) -- (1, 0.6);

\node[below] at (0, 0){\tiny $(jk)$};
\node[above] at (0, 0.4){\tiny $(ik)$};

\node[below] at (1, 0.6){\tiny $(ik)$};
\node[above] at (1, 1){\tiny $(ij)$};

\node[darkgreen, left] at (0, 0){$b$};
\node[darkgreen, left] at (0, 0.4){$a$};

\node[darkgreen, right] at (1, 0.6){$a-c$};
\node[darkgreen, right] at (1, 1){$b+c$};
\end{tikzpicture}
}}$
&
$
\mathsf{T}_{-}(b) 
\mathsf{C}_{+}(a-c, b)
\qbin{b+c}{b}_{q}$
\\
\hline\hline
$\vcenter{\hbox{
\begin{tikzpicture}
\draw[->] (0, 0.4) -- (1, 0.6);
\draw[white, line width=5] (0, 0) -- (1, 1);
\draw[->] (0, 0) -- (1, 1);

\node[below] at (0, 0){\tiny $(jk)$};
\node[above] at (0, 0.4){\tiny $(ik)$};

\node[below] at (1, 0.6){\tiny $(ij)$};
\node[above] at (1, 1){\tiny $(jk)$};

\node[darkgreen, left] at (0, 0){$a$};
\node[darkgreen, left] at (0, 0.4){$b$};

\node[darkgreen, right] at (1, 0.6){$b+c$};
\node[darkgreen, right] at (1, 1){$a-c$};
\end{tikzpicture}
}}$
&
$
\mathsf{T}_{-}(a) 
\mathsf{T}_{+}(a-c) q^{\frac{c}{2}}
\qbin{b+c}{b}_{q}$
\\
\hline
$\vcenter{\hbox{
\begin{tikzpicture}
\draw[->] (0, 0) -- (1, 1);
\draw[white, line width=5] (0, 0.4) -- (1, 0.6);
\draw[->] (0, 0.4) -- (1, 0.6);

\node[below] at (0, 0){\tiny $(ij)$};
\node[above] at (0, 0.4){\tiny $(jk)$};

\node[below] at (1, 0.6){\tiny $(jk)$};
\node[above] at (1, 1){\tiny $(ik)$};

\node[darkgreen, left] at (0, 0){$b$};
\node[darkgreen, left] at (0, 0.4){$a$};

\node[darkgreen, right] at (1, 0.6){$a-c$};
\node[darkgreen, right] at (1, 1){$b+c$};
\end{tikzpicture}
}}$
&
$
q^{-(a-c)c-\frac{c}{2}}
\qbin{b+c}{b}_{q}$
 \\
\hline
\end{tabular}
\caption{Dictionary of local band slide factors between curves of positive slopes, translated from Table~\ref{tab:knot-holder-dictionary-2}; for curves of negative slopes, take the upside down mirror image and substitute $q \rightarrow q^{-1}$}
\label{tab:local-sliding-factors-2}
\end{table}
\item The global slide factor computes the linking numbers between the sliding strip and other strips that are not involved in the sliding. 
This factor depends on the states on the horizontal $t$-slice at the moment when the slide happens. 

In order to describe this linking number explicitly, we fix a total ordering on the set of all pairs $\{(i, j) \;\vert\; 1 \leq i < j \leq n\}$ as follows:
\begin{equation}\label{eqn:ordering-rule}
(i, j) < (i', j') \quad \Leftrightarrow \quad
\begin{cases}
\frac{i + j}{2} < \frac{i' + j'}{2} &\text{if } \frac{i + j}{2} \neq \frac{i' + j'}{2}, \\
i < i' &\text{if } \frac{i + j}{2} = \frac{i' + j'}{2}.
\end{cases}
\end{equation}
We will think of this ordering as the relative positions in the horizontal coordinate of the bands, in the planar projection of the resulting knot holder. 
At each generic horizontal $t$-slice, the bands are ordered according to this total ordering. 
However, across the moment when a band slide happens, the index $(i, j)$ for the sliding band jumps, i.e., the sliding band moves in the horizontal direction. 
Whenever this changes the relative ordering between this sliding band and any other bands at the $t$-slice, the sliding strip crosses that other band. 
Whether this is an over-crossing or an under-crossing can be easily determined by observing how the sliding band moves in the disk, and for each such crossing, there is a factor of $\mathsf{C}_{\pm}(a,b)$, where $a$ is the state on one of the two ends of the sliding strip (exactly which end we need to use depends on the precise type of the sliding, according to our dictionary in Tables~\ref{tab:knot-holder-dictionary-1} and \ref{tab:knot-holder-dictionary-2}), $b$ is the state on the other strip crossing the sliding strip, and $\pm$ is the sign of the crossing. 

The example shown in Figure~\ref{fig:global-slide-factor-example} should make it clear how to determine the global sliding factors using our knot holder dictionary. 
\begin{figure}[htbp]
\centering
\[
\vcenter{\hbox{
\begin{tikzpicture}
\draw (0, 0) -- (5.5, 0);
\draw[thick] (0.5, 0) -- (0.5, 0.1);
\draw[thick] (1.5, 0) -- (1.5, 0.1);
\draw[thick] (2.5, 0) -- (2.5, 0.1);
\draw[thick] (3.5, 0) -- (3.5, 0.1);
\draw[thick] (4.5, 0) -- (4.5, 0.1);
\node[above] at (1, 0){$1$};
\node[above] at (2, 0){$2$};
\node[above] at (3, 0){$3$};
\node[above] at (4, 0){$4$};
\node[above] at (5, 0){$5$};
\draw[very thick, darkgreen] (2, 0) to[out=-90, in=-90] (2.9, 0);
\draw[thick, darkgreen] (1.1, 0) to[out=-90, in=-90] (3.1, 0);
\draw[thick, darkgreen] (0.9, 0) to[out=-90, in=-90] (3.9, 0);
\draw[thick, darkgreen] (4.1, 0) to[out=-90, in=-90] (5, 0);
\node[darkgreen] at (2.5, -0.2){$-$};
\node[darkgreen] at (2.5, -0.4){$a$};
\node[darkgreen] at (2.5, -0.8){$-$};
\node[darkgreen] at (2.5, -1.1){$b$};
\node[darkgreen] at (2.0, -0.5){$+$};
\node[darkgreen] at (4.5, -0.2){$+$};
\node[darkgreen] at (4.5, -0.5){$c$};

\begin{scope}[shift={(0, 3)}]
    \draw (0, 0) -- (5.5, 0);
    \draw[thick] (0.5, 0) -- (0.5, 0.1);
    \draw[thick] (1.5, 0) -- (1.5, 0.1);
    \draw[thick] (2.5, 0) -- (2.5, 0.1);
    \draw[thick] (3.5, 0) -- (3.5, 0.1);
    \draw[thick] (4.5, 0) -- (4.5, 0.1);
    \node[above] at (1, 0){$1$};
    \node[above] at (2, 0){$2$};
    \node[above] at (3, 0){$3$};
    \node[above] at (4, 0){$4$};
    \node[above] at (5, 0){$5$};
    \draw[very thick, darkgreen] (1.1, 0) to[out=-90, in=-90] (2, 0);
    \draw[thick, darkgreen] (1.0, 0) to[out=-90, in=-90] (3, 0);
    \draw[thick, darkgreen] (0.9, 0) to[out=-90, in=-90] (3.9, 0);
    \draw[thick, darkgreen] (4.1, 0) to[out=-90, in=-90] (5, 0);
    \node[darkgreen] at (1.5, -0.2){$-$};
    \node[darkgreen] at (1.5, -0.45){$a'$};
    \node[darkgreen] at (2.5, -0.8){$-$};
    \node[darkgreen] at (2.5, -1.1){$b$};
    \node[darkgreen] at (2.0, -0.5){$+$};
    \node[darkgreen] at (4.5, -0.2){$+$};
    \node[darkgreen] at (4.5, -0.5){$c$};
\end{scope}

\draw[very thick, ->] (2.5, 0.8) -- (2.5, 1.7);
\node[right] at (2.5, 1.25){\tiny slide};
\end{tikzpicture}
}}
\rightsquigarrow
\quad
\vcenter{\hbox{
\begin{tikzpicture}[scale=1.5]
\draw[green] (0.5, 0.75) to[out=-90, in=90] (1.5, 0);
\draw (0.65, 0.75) to[out=-90, in=90] (1.65, 0.05) -- (1.65, 0);
\draw (0.35, 0.75) -- (0.35, 0.7) to[out=-90, in=90] (1.35, 0);
\filldraw[white, opacity=0.9] (0.85, 0) -- (1.15, 0) -- (1.15, 1.5) -- (0.85, 1.5) -- cycle;
\draw (0.85, 1.5) -- (0.85, 1.15) to[out=150, in=90] (0.35, 0.75);
\filldraw[white, opacity=0.8] (0.65, 0.75) to[out=90, in=-90] (0.35, 1.5) -- (0.35, 0.75) -- cycle;
\draw[green] (0.5, 1.5) -- (0.5, 0.75);
\draw (0.65, 1.5) to[out=-90, in=90] (0.35, 0.75);
\draw[white, line width=4, opacity=0.9] (0.65, 0.75) to[out=90, in=-90] (0.35, 1.5);
\draw (0.65, 0.75) to[out=90, in=-90] (0.35, 1.5);
\draw (0.85, 0) -- (0.85, 0.75) to[out=90, in=0] (0.75, 0.95) to[out=180, in=90] (0.65, 0.75);
\draw (1.15, 0) -- (1.15, 1.5);
\draw[green] (1.0, 1.5) -- (1.0, 0);
\draw[very thick] (0.35, 0.75) -- (0.65, 0.75);
\draw[darkgreen, very thick] (0.85, 0) -- (1.15, 0);
\draw[darkgreen, ->] (1.0, -0.1) -- (1.0, 0.1);
\draw[darkgreen, very thick] (0.85, 1.5) -- (1.15, 1.5);
\draw[darkgreen, ->] (1.0, 1.4) -- (1.0, 1.6);
\draw[darkgreen, ultra thick] (1.35, 0) -- (1.65, 0);
\node[below, darkgreen] at (1.5, -0.1){$a$};
\draw[darkgreen, <-] (1.5, -0.1) -- (1.5, 0.1);
\draw[darkgreen, ultra thick] (0.35, 1.5) -- (0.65, 1.5);
\node[above, darkgreen] at (0.5, 1.6){$a'$};
\draw[darkgreen, <-] (0.5, 1.4) -- (0.5, 1.6);

\draw[white, line width=4, opacity=0.9] (0.75, 0) -- (0.75, 1.5);
\draw[<-, very thick, darkgreen] (0.75, 0) -- (0.75, 1.5);
\node[below, darkgreen] at (0.75, 0){$b$};
\draw[->, very thick, darkgreen] (2, 0) -- (2, 1.5);
\node[below, darkgreen] at (2, 0){$c$};
\end{tikzpicture}
}}
\rightsquigarrow
\quad
\mathsf{C}_{+}(a', b)
\]
\caption{Global slide factor example; this slide is of the type given in the fifth row in Table~\ref{tab:knot-holder-dictionary-1}. 
The band $a_{14}^{-1}$ is placed on the left of the band $a_{23}$ according to our ordering rule \eqref{eqn:ordering-rule}.}
\label{fig:global-slide-factor-example}
\end{figure}
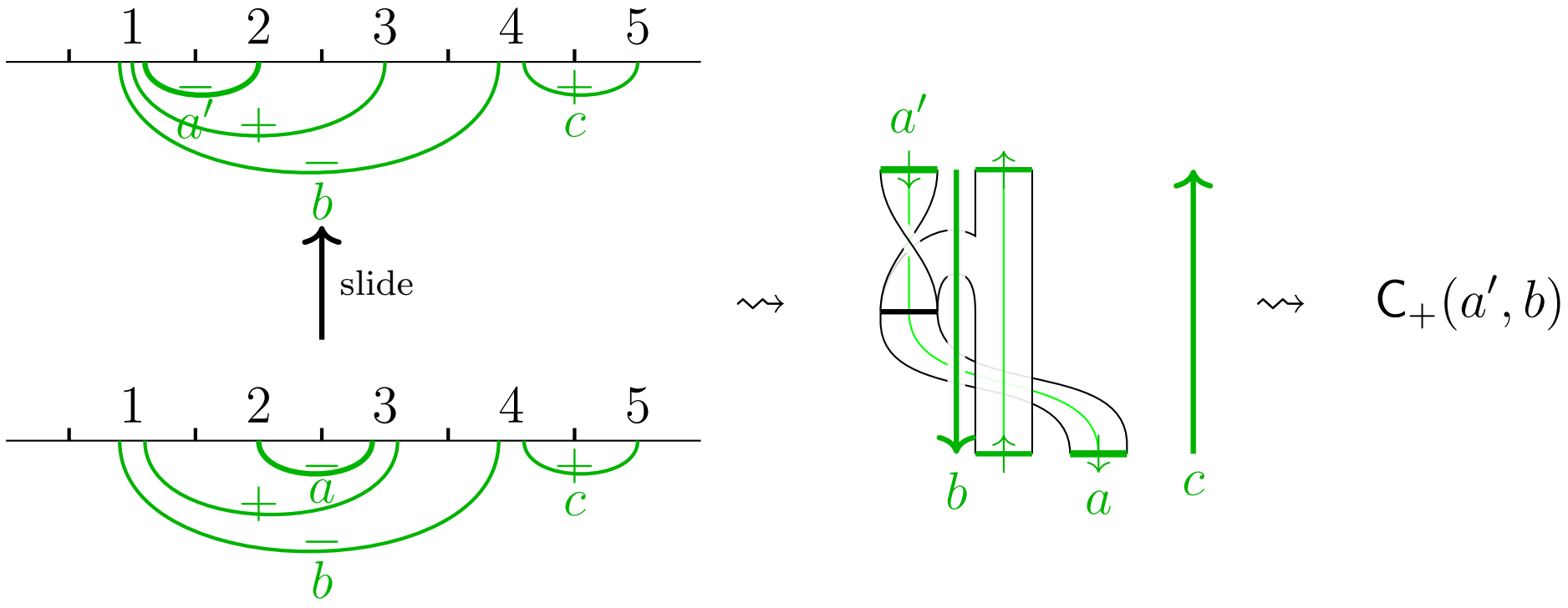
The left side of Figure~\ref{fig:global-slide-factor-example} shows two $t$-slices of a Rampichini diagram, just before and after the slide, where the disks are drawn as lower half-planes. 
The green arcs are the bands, like those in Figure~\ref{fig:singular_leaves_movie}. 
The signs correspond to the signs of the bands, i.e., whether the corresponding strand of the Rampichini diagram has positive or negative slope. 
What is shown in the middle of Figure~\ref{fig:global-slide-factor-example} is the knot holder corresponding to the slide, together with the relative positions of the bystanding strips. 
Note that their horizontal coordinates are determined according to our ordering rule, and the bystanding strip with state $b$ is closer to our eyes because that arc is drawn below the sliding arc in the lower half-plane model of the disk. 
After a small isotopy of the strip with state $b$, we see that there is a positive crossing between the strip with state $b$ and the one with state $a'$, and hence the factor $\mathsf{C}_+(a',b)$. 
Global slide factors associated with other types of slides can be determined completely analogously, using our knot holder dictionary. 
\end{itemize}

\textbf{Twirl factors. }
For each twirl (i.e., intersection points of the strands of a Rampichini diagram with the vertical line at $\varphi = 2\pi$, or equivalently at $\varphi = 0$), the twirl factor computes the associated (self) linking number. 
This factor depends on states on the horizontal $t$-slice at the moment when the twirl happens. 
The twirl factor can be determined in pretty much the same manner as we did for the global slide factor, except it is simpler: we don't need the knot holder dictionary to determine the twirl factor. 

Recall that, under a twirl, a band labeled $(i, j)$ becomes $(i\mp 1, j\mp 1)$, where the sign is $-$ (resp., $+$) if it is a positive (resp., negative) band so that it crosses the vertical line at $\varphi = 2\pi$ positively (resp., negatively). 
While the numbers $i \mp 1$ and $j \mp 1$ are understood modulo $n$, since we are drawing our knot holder in a planar projection according to the lower half-plane model of the disk, there is a qualitative difference between the case when $i \mp 1, j \mp 1 \in \{1, \cdots, n\}$ and the case when we need to use the mod $n$ relation. 
\begin{itemize}
\item In the first case, if we do not need the mod $n$ relation, the band that twirls simply moves horizontally, and the twirl factor in this case is simply the product of crossing factors; see Figure~\ref{fig:twirl-factor-example-1} for example. 
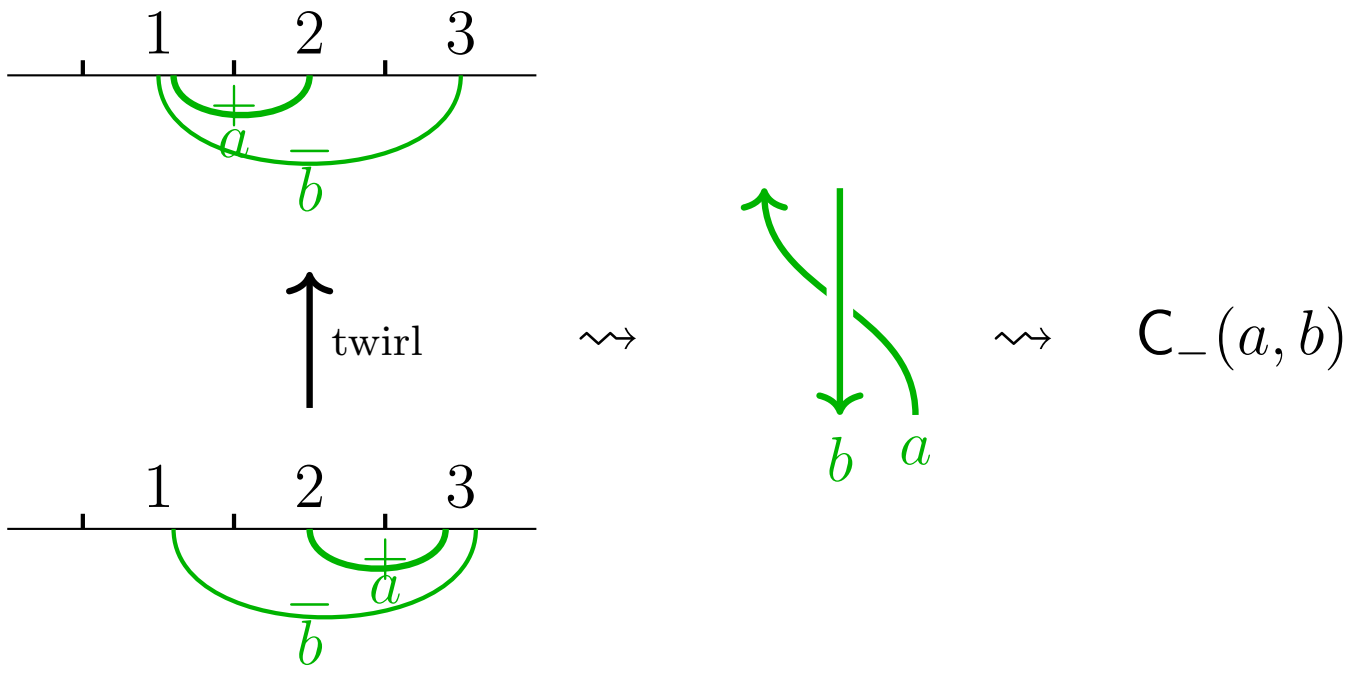
\begin{figure}[htbp]
\centering
\[
\vcenter{\hbox{
\begin{tikzpicture}
\draw (0, 0) -- (3.5, 0);
\draw[thick] (0.5, 0) -- (0.5, 0.1);
\draw[thick] (1.5, 0) -- (1.5, 0.1);
\draw[thick] (2.5, 0) -- (2.5, 0.1);
\node[above] at (1, 0){$1$};
\node[above] at (2, 0){$2$};
\node[above] at (3, 0){$3$};
\draw[very thick, darkgreen] (2, 0) to[out=-90, in=-90] (2.9, 0);
\draw[thick, darkgreen] (1.1, 0) to[out=-90, in=-90] (3.1, 0);
\node[darkgreen] at (2.5, -0.2){$+$};
\node[darkgreen] at (2.5, -0.4){$a$};
\node[darkgreen] at (2.0, -0.5){$-$};
\node[darkgreen] at (2.0, -0.75){$b$};

\begin{scope}[shift={(0, 3)}]
    \draw (0, 0) -- (3.5, 0);
    \draw[thick] (0.5, 0) -- (0.5, 0.1);
    \draw[thick] (1.5, 0) -- (1.5, 0.1);
    \draw[thick] (2.5, 0) -- (2.5, 0.1);
    \node[above] at (1, 0){$1$};
    \node[above] at (2, 0){$2$};
    \node[above] at (3, 0){$3$};
    \draw[very thick, darkgreen] (1.1, 0) to[out=-90, in=-90] (2, 0);
    \draw[thick, darkgreen] (1.0, 0) to[out=-90, in=-90] (3, 0);
    \node[darkgreen] at (1.5, -0.2){$+$};
    \node[darkgreen] at (1.5, -0.45){$a$};
    \node[darkgreen] at (2.0, -0.5){$-$};
    \node[darkgreen] at (2.0, -0.75){$b$};
\end{scope}

\draw[very thick, ->] (2.0, 0.8) -- (2.0, 1.7);
\node[right] at (2.0, 1.25){\tiny twirl};
\end{tikzpicture}
}}
\rightsquigarrow
\quad
\vcenter{\hbox{
\begin{tikzpicture}
\draw[->, very thick, darkgreen] (2.5, 0) to[out=90, in=-90] (1.5, 1.5);
\draw[white, line width=5] (2, 0) -- (2, 1.5);
\draw[<-, very thick, darkgreen] (2, 0) -- (2, 1.5);
\node[below, darkgreen] at (2, 0){$b$};
\node[below, darkgreen] at (2.5, 0){$a$};
\end{tikzpicture}
}}
\rightsquigarrow
\quad
\mathsf{C}_{-}(a,b)
\]
\caption{Twirl factor example, case 1}
\label{fig:twirl-factor-example-1}
\end{figure}
\item In the second case, if we need to use the mod $n$ relation, the band that twirls gets half-twisted, and the twirl factor in this case involves a half-twist factor on top of other crossing factors; see Figure~\ref{fig:twirl-factor-example-2} for example.  
\begin{figure}[htbp]
\centering
\[
\vcenter{\hbox{
\begin{tikzpicture}
\draw (0, 0) -- (3.5, 0);
\draw[thick] (0.5, 0) -- (0.5, 0.1);
\draw[thick] (1.5, 0) -- (1.5, 0.1);
\draw[thick] (2.5, 0) -- (2.5, 0.1);
\node[above] at (1, 0){$1$};
\node[above] at (2, 0){$2$};
\node[above] at (3, 0){$3$};
\draw[thick, darkgreen] (2, 0) to[out=-90, in=-90] (2.9, 0);
\draw[very thick, darkgreen] (1.1, 0) to[out=-90, in=-90] (3.1, 0);
\node[darkgreen] at (2.5, -0.2){$+$};
\node[darkgreen] at (2.5, -0.4){$a$};
\node[darkgreen] at (2.0, -0.5){$-$};
\node[darkgreen] at (2.0, -0.75){$b$};

\begin{scope}[shift={(0, 3)}]
    \draw (0, 0) -- (3.5, 0);
    \draw[thick] (0.5, 0) -- (0.5, 0.1);
    \draw[thick] (1.5, 0) -- (1.5, 0.1);
    \draw[thick] (2.5, 0) -- (2.5, 0.1);
    \node[above] at (1, 0){$1$};
    \node[above] at (2, 0){$2$};
    \node[above] at (3, 0){$3$};
    \draw[thick, darkgreen] (2.1, 0) to[out=-90, in=-90] (2.9, 0);
    \draw[very thick, darkgreen] (1, 0) to[out=-90, in=-90] (1.9, 0);
    \node[darkgreen] at (1.5, -0.2){$-$};
    \node[darkgreen] at (1.5, -0.45){$b$};
    \node[darkgreen] at (2.5, -0.2){$+$};
    \node[darkgreen] at (2.5, -0.4){$a$};
\end{scope}

\draw[very thick, ->] (2.0, 0.8) -- (2.0, 1.7);
\node[right] at (2.0, 1.25){\tiny twirl};
\end{tikzpicture}
}}
\rightsquigarrow
\quad
\vcenter{\hbox{
\begin{tikzpicture}
\draw[->, very thick, darkgreen] (2.5, 0) -- (2.5, 1.5);
\draw[<-, very thick, darkgreen] (2, 0) to[out=90, in=-90] (1.5, 1.5);
\draw[darkgreen, fill=white] (1.75, 0.75) circle (0.15);
\node[darkgreen] at (1.75, 0.75){\tiny $-$};

\node[below, darkgreen] at (2, 0){$b$};
\node[below, darkgreen] at (2.5, 0){$a$};
\end{tikzpicture}
}}
\rightsquigarrow
\quad
\mathsf{T}_{-}(b)
\]
\caption{Twirl factor example, case 2; the ``$-$'' in the middle figure is simply marking the negative half-twist}
\label{fig:twirl-factor-example-2}
\end{figure}
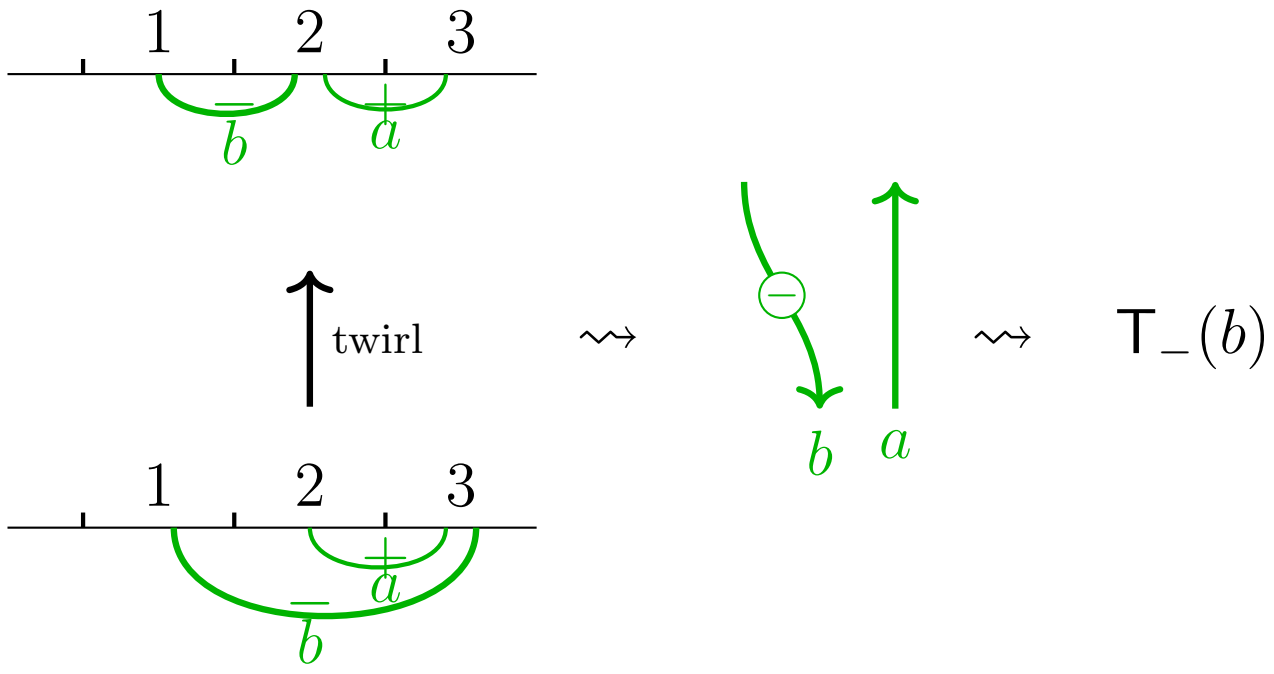
\end{itemize}

\begin{eg}
We illustrate our Rampichini state sum model through our running example, the $\mathbf{8}_{20}$ knot. 
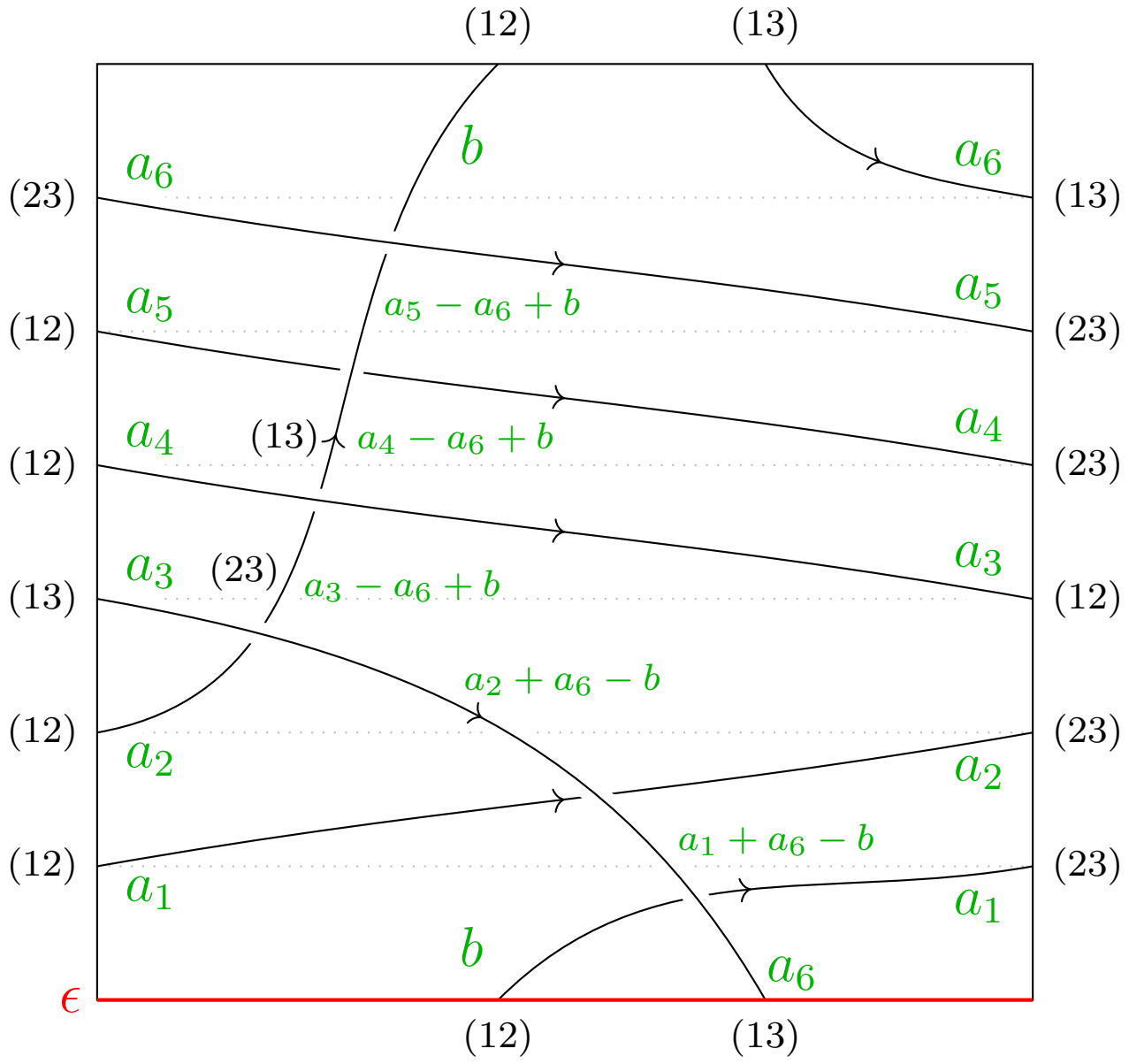
\begin{figure}[htbp]
\centering
\[
\vcenter{\hbox{
\begin{tikzpicture}[scale=2, 
    mid/.style={
        postaction={
            decorate,
            decoration={
                markings,
                mark=at position 0.5 with {\arrow{>}} 
            }
        }
    },
    midback/.style={
        postaction={
            decorate,
            decoration={
                markings,
                mark=at position 0.5 with {\arrow{<}} 
            }
        }
    },
]
\draw[lightgray, dotted] (0, 0.5) -- (3.5, 0.5);
\draw[lightgray, dotted] (0, 1.0) -- (3.5, 1.0);
\draw[lightgray, dotted] (0, 1.5) -- (3.5, 1.5);
\draw[lightgray, dotted] (0, 2.0) -- (3.5, 2.0);
\draw[lightgray, dotted] (0, 2.5) -- (3.5, 2.5);
\draw[lightgray, dotted] (0, 3.0) -- (3.5, 3.0);

\draw[mid] (0, 0.5) to[out=10, in=-170] (3.5, 1.0);
\draw[mid] (0, 2.5) to[out=-10, in=170] (3.5, 2.0);
\draw[mid] (2.5, 3.5) to[out=-60, in=170] (3.5, 3.0);
\draw[mid] (1.5, 0) to[out=45, in=-170] (3.5, 0.5);

\draw[white, line width=5] (0, 1.0) to[out=10, in=-135] (1.5, 3.5);
\draw[mid] (0, 1.0) to[out=10, in=-135] (1.5, 3.5);

\draw[white, line width=5] (0, 2.0) to[out=-10, in=170] (3.5, 1.5);
\draw[mid] (0, 2.0) to[out=-10, in=170] (3.5, 1.5);

\draw[white, line width=5] (0, 3.0) to[out=-10, in=170] (3.5, 2.5);
\draw[mid] (0, 3.0) to[out=-10, in=170] (3.5, 2.5);

\draw[white, line width=5] (0, 1.5) to[out=-10, in=120] (2.5, 0);
\draw[mid] (0, 1.5) to[out=-10, in=120] (2.5, 0);

\draw (0, 0) -- (3.5, 0) -- (3.5, 3.5) -- (0, 3.5) -- cycle;

\node[left] at (0, 0.5){\tiny $(12)$};
\node[left] at (0, 1.0){\tiny $(12)$};
\node[left] at (0, 1.5){\tiny $(13)$};
\node[left] at (0, 2.0){\tiny $(12)$};
\node[left] at (0, 2.5){\tiny $(12)$};
\node[left] at (0, 3.0){\tiny $(23)$};

\node[right] at (3.5, 0.5){\tiny $(23)$};
\node[right] at (3.5, 1.0){\tiny $(23)$};
\node[right] at (3.5, 1.5){\tiny $(12)$};
\node[right] at (3.5, 2.0){\tiny $(23)$};
\node[right] at (3.5, 2.5){\tiny $(23)$};
\node[right] at (3.5, 3.0){\tiny $(13)$};

\node[above] at (1.5, 3.5){\tiny $(12)$};
\node[above] at (2.5, 3.5){\tiny $(13)$};

\node[below] at (1.5, 0){\tiny $(12)$};
\node[below] at (2.5, 0){\tiny $(13)$};

\node at (0.55, 1.6){\tiny $(23)$};
\node at (0.7, 2.1){\tiny $(13)$};

\node[darkgreen] at (0.2, 0.4){$a_1$};
\node[darkgreen] at (0.2, 0.9){$a_2$};
\node[darkgreen] at (0.2, 1.6){$a_3$};
\node[darkgreen] at (0.2, 2.1){$a_4$};
\node[darkgreen] at (0.2, 2.6){$a_5$};
\node[darkgreen] at (0.2, 3.1){$a_6$};

\node[darkgreen] at (1.4, 0.2){$b$};
\node[darkgreen] at (2.6, 0.1){$a_6$};

\node[darkgreen] at (3.3, 3.15){$a_6$};
\node[darkgreen] at (3.3, 0.35){$a_1$};
\node[darkgreen] at (3.3, 0.85){$a_2$};
\node[darkgreen] at (3.3, 1.65){$a_3$};
\node[darkgreen] at (3.3, 2.15){$a_4$};
\node[darkgreen] at (3.3, 2.65){$a_5$};

\node[darkgreen, right] at (2.1, 0.6){\tiny $a_1+a_6-b$};
\node[darkgreen, right] at (1.3, 1.2){\tiny $a_2+a_6-b$};
\node[darkgreen, right] at (0.7, 1.55){\tiny $a_3-a_6+b$};
\node[darkgreen, right] at (0.9, 2.1){\tiny $a_4-a_6+b$};
\node[darkgreen, right] at (1.0, 2.6){\tiny $a_5-a_6+b$};
\node[darkgreen] at (1.4, 3.2){$b$};

\draw[red, thick] (0, 0) -- (3.5, 0);
\node[red] at (-0.1, 0){$\epsilon$};
\end{tikzpicture}
}}
\]
\caption{State sum on a Rampichini diagram for $\mathbf{8_{20}}$}
\label{fig:8_20-Rampichini-state-sum}
\end{figure}
Using the Rampichini diagram for $\mathbf{8}_{20}$ shown in Figure~\ref{fig:8_20-Rampichini-state-sum}, the state sum is given by
\begin{align*}
\Phi_{S^3 \setminus \mathbf{8}_{20}}(x,q)
&=
\sum_{\substack{0\leq \epsilon \leq 1 \\ a_1, \cdots, a_6, b \geq 0}}
(-x^3)^{\epsilon} x^{a_1 + a_2 + a_3 + a_4 + a_5 + a_6}
\textcolor{red}{
q^{(2\epsilon -1)(b-a_6)}
q^{\epsilon(+1-1)}
}
\\
&\qquad\times
\textcolor{olive}{
\mathsf{T}_{+}(b)
\mathsf{C}_{+}(a_1 + a_6 - b, a_1)
\qbin{a_1}{b}_{q}
}
\times
\textcolor{orange}{
\mathsf{C}_{-}(a_1, a_1 + a_6 - b)
}
\\
&\qquad\times
\textcolor{olive}{
\mathsf{T}_{+}(a_1)
\mathsf{C}_{+}(a_2 + a_6 - b, a_2)
\qbin{a_2}{a_1}_{q}
}
\times
\textcolor{orange}{
\mathsf{C}_{-}(a_2, a_2 + a_6 - b)
}
\\
&\qquad\times
\textcolor{olive}{
\mathsf{T}_{+}(a_2)
\mathsf{C}_{+}(a_3, a_3 - a_6 + b)
\qbin{a_3 - a_6 + b}{a_2}_{q}
}
\times
\textcolor{orange}{
\mathsf{T}_{-}(a_3)
}
\\
&\qquad\times
\textcolor{olive}{
\qbin{a_4 - a_6 + b}{a_3 - a_6 + b}_{q}
}
\times
\textcolor{orange}{
\mathsf{C}_{+}(a_4, a_4 - a_6 + b)
}
\\
&\qquad\times
\textcolor{olive}{
\mathsf{T}_{-}(a_5)
\mathsf{C}_{-}(a_4 - a_6 + b, a_4)
\qbin{a_4}{a_5}_{q^{-1}}
}
\textcolor{orange}{
\mathsf{C}_{+}(a_5, a_5 - a_6 + b)
}
\\
&\qquad\times
\textcolor{olive}{
\mathsf{T}_{+}(a_6)
\mathsf{T}_{-}(a_5)
\qbin{b}{a_5 - a_6 + b}_{q}
}
\textcolor{orange}{
\mathsf{T}_{-}(a_6)
}
,
\end{align*}
where the slide factors and twirl factors are highlighted in \textcolor{olive}{olive} and \textcolor{orange}{orange}, respectively. 
Note that, since there are only two strands at each horizontal slice, no global slide factors appear in this example. 
Clearly, this is equivalent to the state sum \eqref{eqn:8_20-state-sum} on the associated knot holder, simply reinterpreted as a state sum on the Rampichini diagram. 
\end{eg}

\begin{rmk}
The Rampichini state sum model described in this section can be easily implemented on a computer. 
A Python program implementing this state sum model on Rampichini diagrams is available at \cite{ParkPFiberedKnots}. 
\end{rmk}

\section{Inverted state sum on Rampichini diagrams, and Lawrence representation}\label{sec:proof-of-main-thm}

In this final section, we show Theorem~\ref{mainthm:flow-loop-Pfibered}, proving Conjecture~\ref{conj:flow-loop-count-equals-BPS} for all P-fibered knots. 
The idea for the proof is similar to that of \cite[Thm.~B]{Park_flow-loop}. 
The key observation is that, instead of reading the Rampichini diagram from left to right (i.e., along the $\varphi$-direction), we can read it from bottom to top (i.e., along the $t$-direction).
The resulting knot holder $\mathcal{H}_{\beta}$ (which is different in general from the knot holder $\mathcal{H}_R$ constructed in Section~\ref{sec:Rampichini-knot-holders}) encodes the trace of the Lawrence representation applied to the P-fibered braid $\beta$ and can be related to the Rampichini state sum of Section~\ref{sec:state-sum-Rampichini} via inverted state sum.

\textbf{Lawrence representation.}
Let $V_{n,m}$ denote the ``$m$-particle'' Lawrence representation \cite{Lawrence} of the braid group $B_n$ with $n$ strands. 
Let $w$ denote the writhe of our (P-fibered) braid $\beta$ whose closure is $K$. 
Recall from \cite[Thm.~3.1]{Ito} (as reviewed in \cite[Thm.~4.5]{Park_flow-loop}) that, thanks to Kohno's theorem \cite{Kohno} relating Lawrence representation with the braid group representation on tensor products of Verma modules of quantum $\mathrm{SL}_2$, the Melvin--Morton--Rozansky expansion can be expressed in terms of traces of Lawrence representations as
\begin{equation}\label{eqn:MMR}
(x^{\frac12} - x^{-\frac12}) \mathrm{MMR}_{K}(\hbar, x)
=
- q^{\frac{w-(n-1)}{2}} x^{-\frac12 + \frac{w-(n-1)}{2}} 
\sum_{\substack{m\geq 0 \\ 0\leq \epsilon \leq 1}} q^{2\epsilon m} \Tr_{V_{n,m}}(\beta) (-x^n)^{\epsilon} \cdot q^{\epsilon (n-1) - m},
\end{equation}
where the identity is understood in $\mathbb{Q}(x^{\frac12})[[\hbar]]$, after setting $q = e^\hbar$. 
Let us write
\begin{equation}\label{eqn:Z_beta}
Z_{\beta}(\hbar, x) := \sum_{\substack{m\geq 0 \\ 0\leq \epsilon \leq 1}} q^{2\epsilon m} \Tr_{V_{n,m}}(\beta) (-x^n)^{\epsilon} \cdot q^{\epsilon (n-1) - m}
\end{equation}
for simplicity of notation. 
As noted in \cite[Sec.~4]{Park_flow-loop}, $Z_{\beta}(\hbar, x)$ is equal to the $\mathrm{GL}_1$-skein-valued flow loop count of the fibration $S^3 \setminus (K \sqcup A) \rightarrow S^1_{t}$, after filling in the braid axis $A$ by an elliptic flow loop and an elliptic framing line; $\epsilon$ is counting this extra elliptic flow loop.  
Below, we describe a knot holder $\mathcal{H}_\beta \subset S^3 \setminus (K\sqcup A)$ for the fibration $S^3 \setminus (K \sqcup A) \rightarrow S^1_{t}$ that is canonically associated with a Rampichini diagram.

\textbf{The knot holder $\mathcal{H}_\beta$.}
Reading a Rampichini diagram from bottom to top along the $t$-direction, we obtain a movie of singular leaves; see Figure~\ref{fig:singular_leaves_movie}. 
In particular, at each generic $t$-slice, we obtain an embedded tree\footnote{This is equivalent to a combinatorial structure known as \emph{cactus}; see \cite[Sec.~2]{BodeHirasawa}.} on the disk, whose vertices are the punctures (i.e., the braid strands, or equivalently the roots of $g_t$) and whose edges are singular leaves emanating out of the saddle points which connect to some punctures; see the blue arcs in Figure~\ref{fig:singular_leaves_movie}. 
Treating the boundary of the disk as a source and the punctures as sinks, this tree gives a marking on this $n$-punctured disk. 
Across the moments where the slide happens, some arcs of the tree split and join in the standard manner.
Tracing out the movie of these arcs, we obtain a knot holder $\mathcal{H}_{\beta} \subset S^3 \setminus (K \sqcup A)$ associated with the fibration $S^3 \setminus (K \sqcup A) \rightarrow S^1_{t}$. 

By definition, $\mathcal{H}_\beta$ is constructed out of local pieces corresponding to slides and twirls. 
The twirls correspond to simple isotopies of the arcs of the marking. 
For the slides, it is easy to write down the knot holder pieces corresponding to each type of slide, and one can observe that they look exactly like the knot holders shown in Table~\ref{tab:knot-holder-dictionary-2}. 
In particular, if all the strands in the Rampichini diagram had positive slopes, then $\mathcal{H}_\beta$ would be the same knot holder as $\mathcal{H}_R$.

\textbf{Rampichini state sum for $(\mathcal{H}_\beta, A)$.}
The knot holder $\mathcal{H}_\beta$ allows us to write \eqref{eqn:Z_beta} as the state sum
\[
Z_{\beta}(\hbar, x) = \sum_{\sigma \in \mathcal{S}(\mathcal{H}_\beta, A)} w(\sigma).
\]
In a manner completely analogous to Section~\ref{sec:state-sum-Rampichini}, we can re-express this as a state sum model on the Rampichini diagram $R$ itself. 
Unlike Section~\ref{sec:state-sum-Rampichini} however, the curves on $R$ are now oriented in the positive $t$-direction. 
For each state $\sigma$, the weight $w(\sigma)$ can be computed explicitly as the following product of local factors:
\begin{align}\label{eqn:weights-before-inversion}
w(\sigma)
&=
(-x^{n})^{\epsilon} 
\cdot
x^{\text{signed sum of states at }\varphi = 0}
q^{(2\epsilon - 1)(\text{sum of states at }t=0)}
q^{\epsilon \cdot (n-1)} \\
&\qquad \times
\prod_{\text{slides}}(\text{slide factors})
\cdot
\prod_{\text{twirls}}(\text{twirl factors}), \nonumber
\end{align}
where similarly to Section~\ref{sec:state-sum-Rampichini}, each slide factor is a product of a local slide factor and a global slide factor. 
The global slide factors and twirl factors can be computed in a     manner completely analogous to Section~\ref{sec:state-sum-Rampichini}. 
Since $\mathcal{H}_\beta$ locally looks exactly like the knot holders in Table~\ref{tab:knot-holder-dictionary-2} for each slide, the local slide factors follow from Table~\ref{tab:local-sliding-factors-2}; 
this is summarized again in Table~\ref{tab:local-slide-factors-Z_beta}. 
\begin{table}[htbp]
\centering
\begin{tabular}{|c|c|}
\hline
type of slide ($i < j < k$) & local slide factor \\
\hline\hline
$\vcenter{\hbox{
\begin{tikzpicture}[scale=0.8]
\draw[->] (0, 0) -- (1, 1);
\draw[white, line width=5] (1, 0) -- (0, 1);
\draw[->] (1, 0) -- (0, 1);

\node[below] at (0, 0){\tiny $(jk)$};
\node[above] at (0, 1){\tiny $(ij)$};

\node[below] at (1, 0){\tiny $(ij)$};
\node[above] at (1, 1){\tiny $(ik)$};

\node[darkgreen, left] at (0, 0){$b$};
\node[darkgreen, left] at (0, 1){$a-c$};

\node[darkgreen, right] at (1, 0){$a$};
\node[darkgreen, right] at (1, 1){$b+c$};
\end{tikzpicture}
}}$
, 
$\vcenter{\hbox{
\begin{tikzpicture}[scale=0.8]
\draw[->] (0, 0) -- (1, 1);
\draw[white, line width=5] (0.4, 0) -- (0.6, 1);
\draw[->] (0.4, 0) -- (0.6, 1);

\node[below left] at (0, 0){\tiny $(jk)$};
\node[above] at (0.6, 1){\tiny $(ij)$};

\node[below] at (0.4, 0){\tiny $(ij)$};
\node[above right] at (1, 1){\tiny $(ik)$};

\node[darkgreen, left] at (0, 0){$b$};
\node[darkgreen, left] at (0.6, 1){$a-c$};

\node[darkgreen, right] at (0.4, 0){$a$};
\node[darkgreen, right] at (1, 1){$b+c$};
\end{tikzpicture}
}}$
, 
$\vcenter{\hbox{
\begin{tikzpicture}[scale=0.8]
\draw[->] (0.6, 0) -- (0.4, 1);
\draw[white, line width=5] (1, 0) -- (0, 1);
\draw[->] (1, 0) -- (0, 1);

\node[below] at (0.6, 0){\tiny $(jk)$};
\node[above left] at (0, 1){\tiny $(ij)$};

\node[below right] at (1, 0){\tiny $(ij)$};
\node[above] at (0.4, 1){\tiny $(ik)$};

\node[darkgreen, left] at (0.6, 0){$b$};
\node[darkgreen, left] at (0, 1){$a-c$};

\node[darkgreen, right] at (1, 0){$a$};
\node[darkgreen, right] at (0.4, 1){$b+c$};
\end{tikzpicture}
}}$
& 
$q^{\frac{c}{2}} \qbin{b+c}{b}_{q}$
\\
\hline
$\vcenter{\hbox{
\begin{tikzpicture}[scale=0.8]
\draw[->] (1, 0) -- (0, 1);
\draw[white, line width=5] (0, 0) -- (1, 1);
\draw[->] (0, 0) -- (1, 1);

\node[below] at (0, 0){\tiny $(ij)$};
\node[above] at (0, 1){\tiny $(jk)$};

\node[below] at (1, 0){\tiny $(ik)$};
\node[above] at (1, 1){\tiny $(ij)$};

\node[darkgreen, left] at (0, 0){$a$};
\node[darkgreen, left] at (0, 1){$b+c$};

\node[darkgreen, right] at (1, 0){$b$};
\node[darkgreen, right] at (1, 1){$a-c$};
\end{tikzpicture}
}}$
, 
$\vcenter{\hbox{
\begin{tikzpicture}[scale=0.8]
\draw[->] (0.4, 0) -- (0.6, 1);
\draw[white, line width=5] (0, 0) -- (1, 1);
\draw[->] (0, 0) -- (1, 1);

\node[below left] at (0, 0){\tiny $(ij)$};
\node[above] at (0.6, 1){\tiny $(jk)$};

\node[below] at (0.4, 0){\tiny $(ik)$};
\node[above right] at (1, 1){\tiny $(ij)$};

\node[darkgreen, left] at (0, 0){$a$};
\node[darkgreen, left] at (0.6, 1){$b+c$};

\node[darkgreen, right] at (0.4, 0){$b$};
\node[darkgreen, right] at (1, 1){$a-c$};
\end{tikzpicture}
}}$
, 
$\vcenter{\hbox{
\begin{tikzpicture}[scale=0.8]
\draw[->] (1, 0) -- (0, 1);
\draw[white, line width=5] (0.6, 0) -- (0.4, 1);
\draw[->] (0.6, 0) -- (0.4, 1);

\node[below] at (0.6, 0){\tiny $(ij)$};
\node[above left] at (0, 1){\tiny $(jk)$};

\node[below right] at (1, 0){\tiny $(ik)$};
\node[above] at (0.4, 1){\tiny $(ij)$};

\node[darkgreen, left] at (0.6, 0){$a$};
\node[darkgreen, left] at (0, 1){$b+c$};

\node[darkgreen, right] at (1, 0){$b$};
\node[darkgreen, right] at (0.4, 1){$a-c$};
\end{tikzpicture}
}}$
&
$(-1)^{c} q^{\frac{c^2}{2}} \qbin{b+c}{b}_{q}$
\\
\hline\hline
$\vcenter{\hbox{
\begin{tikzpicture}[scale=0.8]
\draw[->] (0, 0) -- (1, 1);
\draw[white, line width=5] (1, 0) -- (0, 1);
\draw[->] (1, 0) -- (0, 1);

\node[below] at (0, 0){\tiny $(ij)$};
\node[above] at (0, 1){\tiny $(ik)$};

\node[below] at (1, 0){\tiny $(ik)$};
\node[above] at (1, 1){\tiny $(jk)$};

\node[darkgreen, left] at (0, 0){$b$};
\node[darkgreen, left] at (0, 1){$a-c$};

\node[darkgreen, right] at (1, 0){$a$};
\node[darkgreen, right] at (1, 1){$b+c$};
\end{tikzpicture}
}}$
, 
$\vcenter{\hbox{
\begin{tikzpicture}[scale=0.8]
\draw[->] (0, 0) -- (1, 1);
\draw[white, line width=5] (0.4, 0) -- (0.6, 1);
\draw[->] (0.4, 0) -- (0.6, 1);

\node[below left] at (0, 0){\tiny $(ij)$};
\node[above] at (0.6, 1){\tiny $(ik)$};

\node[below] at (0.4, 0){\tiny $(ik)$};
\node[above right] at (1, 1){\tiny $(jk)$};

\node[darkgreen, left] at (0, 0){$b$};
\node[darkgreen, left] at (0.6, 1){$a-c$};

\node[darkgreen, right] at (0.4, 0){$a$};
\node[darkgreen, right] at (1, 1){$b+c$};
\end{tikzpicture}
}}$
, 
$\vcenter{\hbox{
\begin{tikzpicture}[scale=0.8]
\draw[->] (0.6, 0) -- (0.4, 1);
\draw[white, line width=5] (1, 0) -- (0, 1);
\draw[->] (1, 0) -- (0, 1);

\node[below] at (0.6, 0){\tiny $(ij)$};
\node[above left] at (0, 1){\tiny $(ik)$};

\node[below right] at (1, 0){\tiny $(ik)$};
\node[above] at (0.4, 1){\tiny $(jk)$};

\node[darkgreen, left] at (0.6, 0){$b$};
\node[darkgreen, left] at (0, 1){$a-c$};

\node[darkgreen, right] at (1, 0){$a$};
\node[darkgreen, right] at (0.4, 1){$b+c$};
\end{tikzpicture}
}}$
& 
$
\mathsf{T}_{+}(b)
\mathsf{C}_{-}(a-c, b+c)
q^{\frac{c}{2}}
\qbin{b+c}{b}_{q}
$
\\
\hline
$\vcenter{\hbox{
\begin{tikzpicture}[scale=0.8]
\draw[->] (1, 0) -- (0, 1);
\draw[white, line width=5] (0, 0) -- (1, 1);
\draw[->] (0, 0) -- (1, 1);

\node[below] at (0, 0){\tiny $(ik)$};
\node[above] at (0, 1){\tiny $(ij)$};

\node[below] at (1, 0){\tiny $(jk)$};
\node[above] at (1, 1){\tiny $(ik)$};

\node[darkgreen, left] at (0, 0){$a$};
\node[darkgreen, left] at (0, 1){$b+c$};

\node[darkgreen, right] at (1, 0){$b$};
\node[darkgreen, right] at (1, 1){$a-c$};
\end{tikzpicture}
}}$
, 
$\vcenter{\hbox{
\begin{tikzpicture}[scale=0.8]
\draw[->] (0.4, 0) -- (0.6, 1);
\draw[white, line width=5] (0, 0) -- (1, 1);
\draw[->] (0, 0) -- (1, 1);

\node[below left] at (0, 0){\tiny $(ik)$};
\node[above] at (0.6, 1){\tiny $(ij)$};

\node[below] at (0.4, 0){\tiny $(jk)$};
\node[above right] at (1, 1){\tiny $(ik)$};

\node[darkgreen, left] at (0, 0){$a$};
\node[darkgreen, left] at (0.6, 1){$b+c$};

\node[darkgreen, right] at (0.4, 0){$b$};
\node[darkgreen, right] at (1, 1){$a-c$};
\end{tikzpicture}
}}$
, 
$\vcenter{\hbox{
\begin{tikzpicture}[scale=0.8]
\draw[->] (1, 0) -- (0, 1);
\draw[white, line width=5] (0.6, 0) -- (0.4, 1);
\draw[->] (0.6, 0) -- (0.4, 1);

\node[below] at (0.6, 0){\tiny $(ik)$};
\node[above left] at (0, 1){\tiny $(ij)$};

\node[below right] at (1, 0){\tiny $(jk)$};
\node[above] at (0.4, 1){\tiny $(ik)$};

\node[darkgreen, left] at (0.6, 0){$a$};
\node[darkgreen, left] at (0, 1){$b+c$};

\node[darkgreen, right] at (1, 0){$b$};
\node[darkgreen, right] at (0.4, 1){$a-c$};
\end{tikzpicture}
}}$
&
$
\mathsf{T}_{-}(b)
\mathsf{C}_{+}(a-c, b)
\qbin{b+c}{b}_{q}
$
\\
\hline\hline
$\vcenter{\hbox{
\begin{tikzpicture}[scale=0.8]
\draw[->] (0, 0) -- (1, 1);
\draw[white, line width=5] (1, 0) -- (0, 1);
\draw[->] (1, 0) -- (0, 1);

\node[below] at (0, 0){\tiny $(ik)$};
\node[above] at (0, 1){\tiny $(jk)$};

\node[below] at (1, 0){\tiny $(jk)$};
\node[above] at (1, 1){\tiny $(ij)$};

\node[darkgreen, left] at (0, 0){$b$};
\node[darkgreen, left] at (0, 1){$a-c$};

\node[darkgreen, right] at (1, 0){$a$};
\node[darkgreen, right] at (1, 1){$b+c$};
\end{tikzpicture}
}}$
, 
$\vcenter{\hbox{
\begin{tikzpicture}[scale=0.8]
\draw[->] (0, 0) -- (1, 1);
\draw[white, line width=5] (0.4, 0) -- (0.6, 1);
\draw[->] (0.4, 0) -- (0.6, 1);

\node[below left] at (0, 0){\tiny $(ik)$};
\node[above] at (0.6, 1){\tiny $(jk)$};

\node[below] at (0.4, 0){\tiny $(jk)$};
\node[above right] at (1, 1){\tiny $(ij)$};

\node[darkgreen, left] at (0, 0){$b$};
\node[darkgreen, left] at (0.6, 1){$a-c$};

\node[darkgreen, right] at (0.4, 0){$a$};
\node[darkgreen, right] at (1, 1){$b+c$};
\end{tikzpicture}
}}$
, 
$\vcenter{\hbox{
\begin{tikzpicture}[scale=0.8]
\draw[->] (0.6, 0) -- (0.4, 1);
\draw[white, line width=5] (1, 0) -- (0, 1);
\draw[->] (1, 0) -- (0, 1);

\node[below] at (0.6, 0){\tiny $(ik)$};
\node[above left] at (0, 1){\tiny $(jk)$};

\node[below right] at (1, 0){\tiny $(jk)$};
\node[above] at (0.4, 1){\tiny $(ij)$};

\node[darkgreen, left] at (0.6, 0){$b$};
\node[darkgreen, left] at (0, 1){$a-c$};

\node[darkgreen, right] at (1, 0){$a$};
\node[darkgreen, right] at (0.4, 1){$b+c$};
\end{tikzpicture}
}}$
& 
$
\mathsf{T}_{-}(a)
\mathsf{T}_{+}(a-c) q^{\frac{c}{2}}
\qbin{b+c}{b}_{q}
$
\\
\hline
$\vcenter{\hbox{
\begin{tikzpicture}[scale=0.8]
\draw[->] (1, 0) -- (0, 1);
\draw[white, line width=5] (0, 0) -- (1, 1);
\draw[->] (0, 0) -- (1, 1);

\node[below] at (0, 0){\tiny $(jk)$};
\node[above] at (0, 1){\tiny $(ik)$};

\node[below] at (1, 0){\tiny $(ij)$};
\node[above] at (1, 1){\tiny $(jk)$};

\node[darkgreen, left] at (0, 0){$a$};
\node[darkgreen, left] at (0, 1){$b+c$};

\node[darkgreen, right] at (1, 0){$b$};
\node[darkgreen, right] at (1, 1){$a-c$};
\end{tikzpicture}
}}$
, 
$\vcenter{\hbox{
\begin{tikzpicture}[scale=0.8]
\draw[->] (0.4, 0) -- (0.6, 1);
\draw[white, line width=5] (0, 0) -- (1, 1);
\draw[->] (0, 0) -- (1, 1);

\node[below left] at (0, 0){\tiny $(jk)$};
\node[above] at (0.6, 1){\tiny $(ik)$};

\node[below] at (0.4, 0){\tiny $(ij)$};
\node[above right] at (1, 1){\tiny $(jk)$};

\node[darkgreen, left] at (0, 0){$a$};
\node[darkgreen, left] at (0.6, 1){$b+c$};

\node[darkgreen, right] at (0.4, 0){$b$};
\node[darkgreen, right] at (1, 1){$a-c$};
\end{tikzpicture}
}}$
, 
$\vcenter{\hbox{
\begin{tikzpicture}[scale=0.8]
\draw[->] (1, 0) -- (0, 1);
\draw[white, line width=5] (0.6, 0) -- (0.4, 1);
\draw[->] (0.6, 0) -- (0.4, 1);

\node[below] at (0.6, 0){\tiny $(jk)$};
\node[above left] at (0, 1){\tiny $(ik)$};

\node[below right] at (1, 0){\tiny $(ij)$};
\node[above] at (0.4, 1){\tiny $(jk)$};

\node[darkgreen, left] at (0.6, 0){$a$};
\node[darkgreen, left] at (0, 1){$b+c$};

\node[darkgreen, right] at (1, 0){$b$};
\node[darkgreen, right] at (0.4, 1){$a-c$};
\end{tikzpicture}
}}$
&
$
q^{-(a-c)c -\frac{c}{2}}
\qbin{b+c}{b}_{q}
$
\\
\hline
\end{tabular}
\caption{Local slide factors for the Rampichini state sum for $Z_{\beta}(\hbar, x)$}
\label{tab:local-slide-factors-Z_beta}
\end{table}

\textbf{Inverted Rampichini state sum for $(\mathcal{H}_\beta, A)$.}
\emph{Inverted state sum} \cite{Par_inverted-state-sum} refers to the new state sum obtained by changing the allowed range of states from $\mathbb{Z}_{\geq 0}$ to $\mathbb{Z}_{<0}$ in some part of the state sum model. 
We now invert the Rampichini state sum for $(\mathcal{H}_\beta, A)$ described above, by inverting all the states on curves on $R$ of negative slope; cf., \cite[Sec.~5]{Park_flow-loop}. 
Let $\mathcal{S}^{\mathrm{inv}}(\mathcal{H}_\beta, A)$ denote the set of such inverted states, and let
\[
Z_{\beta}^{\mathrm{inv}}(\hbar, x) 
:= \sum_{\sigma \in \mathcal{S}^{\mathrm{inv}}(\mathcal{H}_\beta, A)} w(\sigma)
\]
denote the resulting inverted state sum. 
One of the basic lemmas in the theory of inverted state sums is that inversion preserves the state sum up to a sign, and the sign is given precisely by $(-1)$ to the power given by the number of components of the simple multi-cycle formed by the inverted segments; see, e.g., \cite[Lem.~5.2]{Park_flow-loop} and \cite[Thm.~2]{Par_inverted-state-sum}. 
In the present setting, the number of components of the simple multi-cycle formed by inverted segments is precisely the number of components of the curves of negative slope in the Rampichini diagram. 
Thus, we have
\[
Z_{\beta}(\hbar, x)
=
(-1)^{\#\{\text{negatively sloped components}\}}
Z_{\beta}^{\mathrm{inv}}(\hbar, x),
\]
and, combined with \eqref{eqn:MMR} and \eqref{eqn:Z_beta}, 
\begin{align}
&(x^{\frac12} - x^{-\frac12}) \mathrm{MMR}_K(\hbar, x) 
\nonumber
\\
&=
- q^{\frac{w-(n-1)}{2}} x^{-\frac12 + \frac{w-(n-1)}{2}} 
Z_\beta(\hbar, x) 
\nonumber
\\
&= 
(-1)^{1 + \#\{\text{negatively sloped components}\}} 
q^{\frac{w-(n-1)}{2}} x^{-\frac12 + \frac{w-(n-1)}{2}}
Z_{\beta}^{\mathrm{inv}}(\hbar, x). \label{eqn:MMR-inv}
\end{align}

\subsection{Proof of Theorem~\ref{mainthm:flow-loop-Pfibered}}
It remains to compare \eqref{eqn:MMR-inv} with 
\[
(-1)^{1+\lambda}
q^{g - \lambda}
x^{-\frac12 + g}
\Phi_{S^3 \setminus K}(x,q).
\]
Let us first recall that both the Seifert genus $g$ and the Hopf invariant $\lambda$ have simple descriptions in terms of the P-fibered braid:
\begin{itemize}
\item The Seifert genus is given by
\begin{align*}
g 
&= \frac{1 - \chi(\Sigma)}{2}
\\
&= \frac{\#\{\text{bands at }\varphi = 0\} - (n-1)}{2} 
\\
&= \frac{w - (n-1)}{2} + \#\{\text{negative bands at }\varphi = 0\}.
\end{align*}
\item The P-fibered braid $\beta$ determines two co-oriented plane fields $\xi_{K}$ and $\xi_{A}$ on $S^3$, one extending the open book coming from $K$ and the other extending the unbook coming from the braid axis $A$. 
The orthogonal projection of the unit normal of $\xi_A$ to $\xi_K$ determines a section of the plane field $\xi_K$, whose zero locus is the oriented link $\ell_+ \sqcup \ell_-$, where $\ell_+$ (resp., $\ell_-$) is the locus where the two plane fields become positively (resp., negatively) parallel. 
From the P-fibration structure, we have
\[
\ell_- = C_-
\quad\text{and}\quad 
\ell_{+} = K \sqcup A \sqcup(-C_+), 
\]
where $C_-$ and $C_+$ denote the negative and positive saddle point braids, respectively, oriented in the positive $t$-direction. 
Then, the Hopf invariant $\lambda$ of $K$ is, by definition \cite[Thm.~2.5]{Rudolph_HopfInvariant}, 
\begin{align*}
\lambda 
&= -\mathrm{lk}(\ell_+, \ell_-) \\
&= 
\#\{\text{negative bands at }\varphi = 0\} - \#\{\text{negative bands at }t=0\} + 
\mathrm{lk}(C_-, C_+).
\end{align*}
\end{itemize}

Let us now compare the inverted state sum $Z_{\beta}^{\mathrm{inv}}(\hbar, x)$ with the Rampichini state sum for $\Phi_{S^3 \setminus K}(x,q)$ described in Section~\ref{sec:state-sum-Rampichini}. 
Observe that there is a natural bijection between the states
\begin{align*}
\mathcal{S}(\mathcal{H}_R, A) 
& \rightarrow
\mathcal{S}^{\mathrm{inv}}(\mathcal{H}_\beta, A)
\\
\sigma &\mapsto \sigma^{\mathrm{inv}},
\end{align*}
where $\sigma^{\mathrm{inv}} \in \mathcal{S}^{\mathrm{inv}}(\mathcal{H}_\beta, A)$ is the inverted state which assigns to each uninverted strip the same number as the state $\sigma \in \mathcal{S}(\mathcal{H}_R, A)$ does, and assigns $-1-a \in \mathbb{Z}_{<0}$ to each inverted strip, if $a \in \mathbb{Z}_{\geq 0}$ is the number assigned to the corresponding strip by $\sigma \in \mathcal{S}(\mathcal{H}_R, A)$. 

We would like to compare the weight \eqref{eqn:weights-before-inversion} of $\sigma^{\mathrm{inv}} \in \mathcal{S}^{\mathrm{inv}}(\mathcal{H}_\beta, A)$
with the weight \eqref{eqn:weights-after-inversion} of $\sigma \in \mathcal{S}(\mathcal{H}_R, A)$. 
\begin{itemize}
\item Firstly, comparing the first lines of \eqref{eqn:weights-after-inversion} and \eqref{eqn:weights-before-inversion}, we see that $w(\sigma^{\mathrm{inv}})$ has the following extra factor compared to $w(\sigma)$:
\begin{align*}
&x^{\#\{\text{negative bands at }\varphi = 0\}}
\cdot
q^{-(2\epsilon - 1) \#\{\text{negative bands at }t=0\}}
q^{\epsilon \cdot 2\#\{\text{negative bands at }t=0\}}
\\
&= 
x^{\#\{\text{negative bands at }\varphi = 0\}}
\cdot
q^{\#\{\text{negative bands at }t=0\}}.
\end{align*}
It remains to compare their slide factors and twirl factors. 
\item Secondly, we compare the local slide factors. 
This is tedious yet straightforward: we simply need to invert the states on the segments with negative slopes from Table~\ref{tab:local-slide-factors-Z_beta} and compare them with Tables~\ref{tab:local-sliding-factors-1} and \ref{tab:local-sliding-factors-2}. 

The following is a summary of such comparison, for a slide involving just one negatively sloped strand: 
\begin{align*}
\vcenter{\hbox{
\begin{tikzpicture}[scale=0.8]
\draw[->] (0, 0) -- (1, 1);
\draw[white, line width=5] (1, 0) -- (0, 1);
\draw[->] (1, 0) -- (0, 1);
\node[below] at (0, 0){\tiny $(jk)$};
\node[above] at (0, 1){\tiny $(ij)$};
\node[below] at (1, 0){\tiny $(ij)$};
\node[above] at (1, 1){\tiny $(ik)$};
\node[darkgreen, left] at (0, 0){$a$};
\node[darkgreen, left] at (0, 1){$-1-a'$};
\node[darkgreen, right] at (1, 0){$-1-b$};
\node[darkgreen, right] at (1, 1){$b'$};
\end{tikzpicture}
}}
&= 
q^{\frac{a'-b}{2}}
\vcenter{\hbox{
\begin{tikzpicture}[scale=0.8]
\draw[->] (0, 0) -- (1, 1);
\draw[white, line width=5] (1, 0) -- (0, 1);
\draw[<-] (1, 0) -- (0, 1);
\node[below] at (0, 0){\tiny $(jk)$};
\node[above] at (0, 1){\tiny $(ij)$};
\node[below] at (1, 0){\tiny $(ij)$};
\node[above] at (1, 1){\tiny $(ik)$};
\node[darkgreen, left] at (0, 0){$a$};
\node[darkgreen, left] at (0, 1){$a'$};
\node[darkgreen, right] at (1, 0){$b$};
\node[darkgreen, right] at (1, 1){$b'$};
\end{tikzpicture}
}}
,
\\
\vcenter{\hbox{
\begin{tikzpicture}[scale=0.8]
\draw[->] (1, 0) -- (0, 1);
\draw[white, line width=5] (0, 0) -- (1, 1);
\draw[->] (0, 0) -- (1, 1);
\node[below] at (0, 0){\tiny $(ij)$};
\node[above] at (0, 1){\tiny $(jk)$};
\node[below] at (1, 0){\tiny $(ik)$};
\node[above] at (1, 1){\tiny $(ij)$};
\node[darkgreen, left] at (0, 0){$a$};
\node[darkgreen, left] at (0, 1){$-1-a'$};
\node[darkgreen, right] at (1, 0){$-1-b$};
\node[darkgreen, right] at (1, 1){$b'$};
\end{tikzpicture}
}}
&= 
q^{\frac{a'-b}{2}}
\vcenter{\hbox{
\begin{tikzpicture}[scale=0.8]
\draw[<-] (1, 0) -- (0, 1);
\draw[white, line width=5] (0, 0) -- (1, 1);
\draw[->] (0, 0) -- (1, 1);
\node[below] at (0, 0){\tiny $(ij)$};
\node[above] at (0, 1){\tiny $(jk)$};
\node[below] at (1, 0){\tiny $(ik)$};
\node[above] at (1, 1){\tiny $(ij)$};
\node[darkgreen, left] at (0, 0){$a$};
\node[darkgreen, left] at (0, 1){$a'$};
\node[darkgreen, right] at (1, 0){$b$};
\node[darkgreen, right] at (1, 1){$b'$};
\end{tikzpicture}
}},
\\
\vcenter{\hbox{
\begin{tikzpicture}[scale=0.8]
\draw[->] (0, 0) -- (1, 1);
\draw[white, line width=5] (1, 0) -- (0, 1);
\draw[->] (1, 0) -- (0, 1);
\node[below] at (0, 0){\tiny $(ij)$};
\node[above] at (0, 1){\tiny $(ik)$};
\node[below] at (1, 0){\tiny $(ik)$};
\node[above] at (1, 1){\tiny $(jk)$};
\node[darkgreen, left] at (0, 0){$a$};
\node[darkgreen, left] at (0, 1){$-1-a'$};
\node[darkgreen, right] at (1, 0){$-1-b$};
\node[darkgreen, right] at (1, 1){$b'$};
\end{tikzpicture}
}}
&=
(q^{\frac12})\cdot 
q^{\frac{a'-b}{2}}
\vcenter{\hbox{
\begin{tikzpicture}[scale=0.8]
\draw[->] (0, 0) -- (1, 1);
\draw[white, line width=5] (1, 0) -- (0, 1);
\draw[<-] (1, 0) -- (0, 1);
\node[below] at (0, 0){\tiny $(ij)$};
\node[above] at (0, 1){\tiny $(ik)$};
\node[below] at (1, 0){\tiny $(ik)$};
\node[above] at (1, 1){\tiny $(jk)$};
\node[darkgreen, left] at (0, 0){$a$};
\node[darkgreen, left] at (0, 1){$a'$};
\node[darkgreen, right] at (1, 0){$b$};
\node[darkgreen, right] at (1, 1){$b'$};
\end{tikzpicture}
}},
\\
\vcenter{\hbox{
\begin{tikzpicture}[scale=0.8]
\draw[->] (1, 0) -- (0, 1);
\draw[white, line width=5] (0, 0) -- (1, 1);
\draw[->] (0, 0) -- (1, 1);
\node[below] at (0, 0){\tiny $(ik)$};
\node[above] at (0, 1){\tiny $(ij)$};
\node[below] at (1, 0){\tiny $(jk)$};
\node[above] at (1, 1){\tiny $(ik)$};
\node[darkgreen, left] at (0, 0){$a$};
\node[darkgreen, left] at (0, 1){$-1-a'$};
\node[darkgreen, right] at (1, 0){$-1-b$};
\node[darkgreen, right] at (1, 1){$b'$};
\end{tikzpicture}
}}
&=
(-q^{-\frac12})\cdot 
q^{\frac{a'-b}{2}}
\vcenter{\hbox{
\begin{tikzpicture}[scale=0.8]
\draw[<-] (1, 0) -- (0, 1);
\draw[white, line width=5] (0, 0) -- (1, 1);
\draw[->] (0, 0) -- (1, 1);
\node[below] at (0, 0){\tiny $(ik)$};
\node[above] at (0, 1){\tiny $(ij)$};
\node[below] at (1, 0){\tiny $(jk)$};
\node[above] at (1, 1){\tiny $(ik)$};
\node[darkgreen, left] at (0, 0){$a$};
\node[darkgreen, left] at (0, 1){$a'$};
\node[darkgreen, right] at (1, 0){$b$};
\node[darkgreen, right] at (1, 1){$b'$};
\end{tikzpicture}
}},
\\
\vcenter{\hbox{
\begin{tikzpicture}[scale=0.8]
\draw[->] (0, 0) -- (1, 1);
\draw[white, line width=5] (1, 0) -- (0, 1);
\draw[->] (1, 0) -- (0, 1);
\node[below] at (0, 0){\tiny $(ik)$};
\node[above] at (0, 1){\tiny $(jk)$};
\node[below] at (1, 0){\tiny $(jk)$};
\node[above] at (1, 1){\tiny $(ij)$};
\node[darkgreen, left] at (0, 0){$a$};
\node[darkgreen, left] at (0, 1){$-1-a'$};
\node[darkgreen, right] at (1, 0){$-1-b$};
\node[darkgreen, right] at (1, 1){$b'$};
\end{tikzpicture}
}}
&=
q^{\frac{a'-b}{2}}
\vcenter{\hbox{
\begin{tikzpicture}[scale=0.8]
\draw[->] (0, 0) -- (1, 1);
\draw[white, line width=5] (1, 0) -- (0, 1);
\draw[<-] (1, 0) -- (0, 1);
\node[below] at (0, 0){\tiny $(ik)$};
\node[above] at (0, 1){\tiny $(jk)$};
\node[below] at (1, 0){\tiny $(jk)$};
\node[above] at (1, 1){\tiny $(ij)$};
\node[darkgreen, left] at (0, 0){$a$};
\node[darkgreen, left] at (0, 1){$a'$};
\node[darkgreen, right] at (1, 0){$b$};
\node[darkgreen, right] at (1, 1){$b'$};
\end{tikzpicture}
}},
\\
\vcenter{\hbox{
\begin{tikzpicture}[scale=0.8]
\draw[->] (1, 0) -- (0, 1);
\draw[white, line width=5] (0, 0) -- (1, 1);
\draw[->] (0, 0) -- (1, 1);
\node[below] at (0, 0){\tiny $(jk)$};
\node[above] at (0, 1){\tiny $(ik)$};
\node[below] at (1, 0){\tiny $(ij)$};
\node[above] at (1, 1){\tiny $(jk)$};
\node[darkgreen, left] at (0, 0){$a$};
\node[darkgreen, left] at (0, 1){$-1-a'$};
\node[darkgreen, right] at (1, 0){$-1-b$};
\node[darkgreen, right] at (1, 1){$b'$};
\end{tikzpicture}
}}
&=
q^{\frac{a'-b}{2}}
\vcenter{\hbox{
\begin{tikzpicture}[scale=0.8]
\draw[->] (1, 0) -- (0, 1);
\draw[white, line width=5] (0, 0) -- (1, 1);
\draw[->] (0, 0) -- (1, 1);
\node[below] at (0, 0){\tiny $(jk)$};
\node[above] at (0, 1){\tiny $(ik)$};
\node[below] at (1, 0){\tiny $(ij)$};
\node[above] at (1, 1){\tiny $(jk)$};
\node[darkgreen, left] at (0, 0){$a$};
\node[darkgreen, left] at (0, 1){$a'$};
\node[darkgreen, right] at (1, 0){$b$};
\node[darkgreen, right] at (1, 1){$b'$};
\end{tikzpicture}
}}.
\end{align*}
The factors $q^{\frac{a'-b}{2}}$ will cancel each other out once everything is closed up. 
The interesting factors are the $q^{\frac12}$ and $-q^{-\frac12}$ appearing on the third and the fourth equalities. 

Likewise, the following is a summary of comparison for slides involving two negatively sloped strands:
\begin{align*}
\vcenter{\hbox{
\begin{tikzpicture}[scale=0.8]
\draw[->] (0.6, 0) -- (0.4, 1);
\draw[white, line width=5] (1, 0) -- (0, 1);
\draw[->] (1, 0) -- (0, 1);
\node[below] at (0.6, 0){\tiny $(jk)$};
\node[above left] at (0, 1){\tiny $(ij)$};
\node[below right] at (1, 0){\tiny $(ij)$};
\node[above] at (0.4, 1){\tiny $(ik)$};
\node[darkgreen, left] at (0.6, 0){$-1-a$};
\node[darkgreen, left] at (0, 1){$-1-a'$};
\node[darkgreen, right] at (1, 0){$-1-b$};
\node[darkgreen, right] at (0.4, 1){$-1-b'$};
\end{tikzpicture}
}}
&=
\vcenter{\hbox{
\begin{tikzpicture}[scale=0.8]
\draw[<-] (0.6, 0) -- (0.4, 1);
\draw[white, line width=5] (1, 0) -- (0, 1);
\draw[<-] (1, 0) -- (0, 1);
\node[below] at (0.6, 0){\tiny $(jk)$};
\node[above left] at (0, 1){\tiny $(ij)$};
\node[below right] at (1, 0){\tiny $(ij)$};
\node[above] at (0.4, 1){\tiny $(ik)$};
\node[darkgreen, left] at (0.6, 0){$a$};
\node[darkgreen, left] at (0, 1){$a'$};
\node[darkgreen, right] at (1, 0){$b$};
\node[darkgreen, right] at (0.4, 1){$b'$};
\end{tikzpicture}
}},
\\
\vcenter{\hbox{
\begin{tikzpicture}[scale=0.8]
\draw[->] (1, 0) -- (0, 1);
\draw[white, line width=5] (0.6, 0) -- (0.4, 1);
\draw[->] (0.6, 0) -- (0.4, 1);
\node[below] at (0.6, 0){\tiny $(ij)$};
\node[above left] at (0, 1){\tiny $(jk)$};
\node[below right] at (1, 0){\tiny $(ik)$};
\node[above] at (0.4, 1){\tiny $(ij)$};
\node[darkgreen, left] at (0.6, 0){$-1-a$};
\node[darkgreen, left] at (0, 1){$-1-a'$};
\node[darkgreen, right] at (1, 0){$-1-b$};
\node[darkgreen, right] at (0.4, 1){$-1-b'$};
\end{tikzpicture}
}}
&=
\vcenter{\hbox{
\begin{tikzpicture}[scale=0.8]
\draw[<-] (1, 0) -- (0, 1);
\draw[white, line width=5] (0.6, 0) -- (0.4, 1);
\draw[<-] (0.6, 0) -- (0.4, 1);
\node[below] at (0.6, 0){\tiny $(ij)$};
\node[above left] at (0, 1){\tiny $(jk)$};
\node[below right] at (1, 0){\tiny $(ik)$};
\node[above] at (0.4, 1){\tiny $(ij)$};
\node[darkgreen, left] at (0.6, 0){$a$};
\node[darkgreen, left] at (0, 1){$a'$};
\node[darkgreen, right] at (1, 0){$b$};
\node[darkgreen, right] at (0.4, 1){$b'$};
\end{tikzpicture}
}},
\\
\vcenter{\hbox{
\begin{tikzpicture}[scale=0.8]
\draw[->] (0.6, 0) -- (0.4, 1);
\draw[white, line width=5] (1, 0) -- (0, 1);
\draw[->] (1, 0) -- (0, 1);
\node[below] at (0.6, 0){\tiny $(ij)$};
\node[above left] at (0, 1){\tiny $(ik)$};
\node[below right] at (1, 0){\tiny $(ik)$};
\node[above] at (0.4, 1){\tiny $(jk)$};
\node[darkgreen, left] at (0.6, 0){$-1-a$};
\node[darkgreen, left] at (0, 1){$-1-a'$};
\node[darkgreen, right] at (1, 0){$-1-b$};
\node[darkgreen, right] at (0.4, 1){$-1-b'$};
\end{tikzpicture}
}}
&=
(-1)
\cdot
\vcenter{\hbox{
\begin{tikzpicture}[scale=0.8]
\draw[<-] (0.6, 0) -- (0.4, 1);
\draw[white, line width=5] (1, 0) -- (0, 1);
\draw[<-] (1, 0) -- (0, 1);
\node[below] at (0.6, 0){\tiny $(ij)$};
\node[above left] at (0, 1){\tiny $(ik)$};
\node[below right] at (1, 0){\tiny $(ik)$};
\node[above] at (0.4, 1){\tiny $(jk)$};
\node[darkgreen, left] at (0.6, 0){$a$};
\node[darkgreen, left] at (0, 1){$a'$};
\node[darkgreen, right] at (1, 0){$b$};
\node[darkgreen, right] at (0.4, 1){$b'$};
\end{tikzpicture}
}},
\\
\vcenter{\hbox{
\begin{tikzpicture}[scale=0.8]
\draw[->] (1, 0) -- (0, 1);
\draw[white, line width=5] (0.6, 0) -- (0.4, 1);
\draw[->] (0.6, 0) -- (0.4, 1);
\node[below] at (0.6, 0){\tiny $(ik)$};
\node[above left] at (0, 1){\tiny $(ij)$};
\node[below right] at (1, 0){\tiny $(jk)$};
\node[above] at (0.4, 1){\tiny $(ik)$};
\node[darkgreen, left] at (0.6, 0){$-1-a$};
\node[darkgreen, left] at (0, 1){$-1-a'$};
\node[darkgreen, right] at (1, 0){$-1-b$};
\node[darkgreen, right] at (0.4, 1){$-1-b'$};
\end{tikzpicture}
}}
&=
(-1)
\cdot
\vcenter{\hbox{
\begin{tikzpicture}[scale=0.8]
\draw[<-] (1, 0) -- (0, 1);
\draw[white, line width=5] (0.6, 0) -- (0.4, 1);
\draw[<-] (0.6, 0) -- (0.4, 1);
\node[below] at (0.6, 0){\tiny $(ik)$};
\node[above left] at (0, 1){\tiny $(ij)$};
\node[below right] at (1, 0){\tiny $(jk)$};
\node[above] at (0.4, 1){\tiny $(ik)$};
\node[darkgreen, left] at (0.6, 0){$a$};
\node[darkgreen, left] at (0, 1){$a'$};
\node[darkgreen, right] at (1, 0){$b$};
\node[darkgreen, right] at (0.4, 1){$b'$};
\end{tikzpicture}
}},
\\
\vcenter{\hbox{
\begin{tikzpicture}[scale=0.8]
\draw[->] (0.6, 0) -- (0.4, 1);
\draw[white, line width=5] (1, 0) -- (0, 1);
\draw[->] (1, 0) -- (0, 1);
\node[below] at (0.6, 0){\tiny $(ik)$};
\node[above left] at (0, 1){\tiny $(jk)$};
\node[below right] at (1, 0){\tiny $(jk)$};
\node[above] at (0.4, 1){\tiny $(ij)$};
\node[darkgreen, left] at (0.6, 0){$-1-a$};
\node[darkgreen, left] at (0, 1){$-1-a'$};
\node[darkgreen, right] at (1, 0){$-1-b$};
\node[darkgreen, right] at (0.4, 1){$-1-b'$};
\end{tikzpicture}
}}
&=
\vcenter{\hbox{
\begin{tikzpicture}[scale=0.8]
\draw[<-] (0.6, 0) -- (0.4, 1);
\draw[white, line width=5] (1, 0) -- (0, 1);
\draw[<-] (1, 0) -- (0, 1);
\node[below] at (0.6, 0){\tiny $(ik)$};
\node[above left] at (0, 1){\tiny $(jk)$};
\node[below right] at (1, 0){\tiny $(jk)$};
\node[above] at (0.4, 1){\tiny $(ij)$};
\node[darkgreen, left] at (0.6, 0){$a$};
\node[darkgreen, left] at (0, 1){$a'$};
\node[darkgreen, right] at (1, 0){$b$};
\node[darkgreen, right] at (0.4, 1){$b'$};
\end{tikzpicture}
}},
\\
\vcenter{\hbox{
\begin{tikzpicture}[scale=0.8]
\draw[->] (1, 0) -- (0, 1);
\draw[white, line width=5] (0.6, 0) -- (0.4, 1);
\draw[->] (0.6, 0) -- (0.4, 1);
\node[below] at (0.6, 0){\tiny $(jk)$};
\node[above left] at (0, 1){\tiny $(ik)$};
\node[below right] at (1, 0){\tiny $(ij)$};
\node[above] at (0.4, 1){\tiny $(jk)$};
\node[darkgreen, left] at (0.6, 0){$-1-a$};
\node[darkgreen, left] at (0, 1){$-1-a'$};
\node[darkgreen, right] at (1, 0){$-1-b$};
\node[darkgreen, right] at (0.4, 1){$-1-b'$};
\end{tikzpicture}
}}
&=
\vcenter{\hbox{
\begin{tikzpicture}[scale=0.8]
\draw[<-] (1, 0) -- (0, 1);
\draw[white, line width=5] (0.6, 0) -- (0.4, 1);
\draw[<-] (0.6, 0) -- (0.4, 1);
\node[below] at (0.6, 0){\tiny $(jk)$};
\node[above left] at (0, 1){\tiny $(ik)$};
\node[below right] at (1, 0){\tiny $(ij)$};
\node[above] at (0.4, 1){\tiny $(jk)$};
\node[darkgreen, left] at (0.6, 0){$a$};
\node[darkgreen, left] at (0, 1){$a'$};
\node[darkgreen, right] at (1, 0){$b$};
\node[darkgreen, right] at (0.4, 1){$b'$};
\end{tikzpicture}
}}.
\end{align*}
Note the extra sign appearing in the third and fourth equalities. 

As a result, when it comes to local slide factors, $w(\sigma^{\mathrm{inv}})$ has the following extra factor compared to $w(\sigma)$:
\[
(-1)^{
\#
\left\{
\vcenter{\hbox{
\begin{tikzpicture}[scale=0.5]
\draw[->] (1, 0) -- (0, 1);
\draw[white, line width=5] (0, 0) -- (1, 1);
\draw[->] (0, 0) -- (1, 1);
\node[below] at (0, 0){\tiny $(ik)$};
\node[above] at (0, 1){\tiny $(ij)$};
\node[below] at (1, 0){\tiny $(jk)$};
\node[above] at (1, 1){\tiny $(ik)$};
\end{tikzpicture}
}}
, 
\vcenter{\hbox{
\begin{tikzpicture}[scale=0.5]
\draw[->] (0.6, 0) -- (0.4, 1);
\draw[white, line width=4] (1, 0) -- (0, 1);
\draw[->] (1, 0) -- (0, 1);
\node[below] at (0.6, 0){\tiny $(ij)$};
\node[above left] at (0, 1){\tiny $(ik)$};
\node[below right] at (1, 0){\tiny $(ik)$};
\node[above] at (0.4, 1){\tiny $(jk)$};
\end{tikzpicture}
}}
,
\vcenter{\hbox{
\begin{tikzpicture}[scale=0.5]
\draw[->] (1, 0) -- (0, 1);
\draw[white, line width=4] (0.6, 0) -- (0.4, 1);
\draw[->] (0.6, 0) -- (0.4, 1);
\node[below] at (0.6, 0){\tiny $(ik)$};
\node[above left] at (0, 1){\tiny $(ij)$};
\node[below right] at (1, 0){\tiny $(jk)$};
\node[above] at (0.4, 1){\tiny $(ik)$};
\end{tikzpicture}
}}
\right\}
}
q^{\frac{
\#
\left\{
\vcenter{\hbox{
\begin{tikzpicture}[scale=0.5]
\draw[->] (0, 0) -- (1, 1);
\draw[white, line width=5] (1, 0) -- (0, 1);
\draw[->] (1, 0) -- (0, 1);
\node[below] at (0, 0){\tiny $(ij)$};
\node[above] at (0, 1){\tiny $(ik)$};
\node[below] at (1, 0){\tiny $(ik)$};
\node[above] at (1, 1){\tiny $(jk)$};
\end{tikzpicture}
}}
\right\}
-
\#
\left\{
\vcenter{\hbox{
\begin{tikzpicture}[scale=0.5]
\draw[->] (1, 0) -- (0, 1);
\draw[white, line width=5] (0, 0) -- (1, 1);
\draw[->] (0, 0) -- (1, 1);
\node[below] at (0, 0){\tiny $(ik)$};
\node[above] at (0, 1){\tiny $(ij)$};
\node[below] at (1, 0){\tiny $(jk)$};
\node[above] at (1, 1){\tiny $(ik)$};
\end{tikzpicture}
}}
\right\}
}{2}}
.
\]

Note that the extra sign is counting the number of crossings in the Rampichini diagram, where a negatively sloped band labeled either $(i j)$ or $(j k)$ slides under another band labeled $(i k)$, with $i < j < k$. 

Note also that the power of $q$ above is precisely the local slide contribution to $-\mathrm{lk}(C_-, C_+)$; in the planar projection, the two strips involved in a slide cross precisely when either $(i j)$ or $(j k)$ slides under $(i k)$. 
\item Lastly, we compare the global slide factors and twirl factors. 
Recall that these factors are coming from the (self) linking numbers between the sliding/twirling strip and all the bystanding strips and are always some products of $\mathsf{C}_{\pm}(a,b)$'s and $\mathsf{T}_{\pm}(c)$'s. 
In $w(\sigma)$ and in $w(\sigma^{\mathrm{inv}})$, we are computing the linking numbers between the same strips, except that the orientations of the strips corresponding to negatively sloped curves on the Rampichini diagram are reversed. 
Note that
\begin{align*}
\mathsf{T}_{\pm}(-1-c) &= (-1) \cdot \mathsf{T}_{\pm}(c), \\
\mathsf{C}_{\pm}(-1-a,b) &= (q^{\mp \frac12}) \cdot \mathsf{C}_{\mp}(a,b), \\
\mathsf{C}_{\pm}(-1-a,-1-b) &= \mathsf{C}_{\pm}(a,b).
\end{align*}
It follows that, when it comes to global slide factors and twirl factors, $w(\sigma^{\mathrm{inv}})$ has the following extra factors compared to $w(\sigma)$:
\begin{itemize}
\item A sign $(-1)^{\#\{\text{negative bands at }\varphi = 0\text{ involving strand }n\}}$ coming from the twirl factors of the second type. 
\item $q^{-\frac12}$ to the power given by the signed number of crossings between the planar projection of $C_-$ and $C_+$, except for the local slide contributions counted above. 
\end{itemize}
Thus, the extra factors coming from all the (local and global) slide factors and twirl factors combine to
\[
(-1)^{\#\{\text{half-twists in }C_-\}}
q^{-\mathrm{lk}(C_-, C_+)}.
\]
\end{itemize}
Putting all these extra factors together, we get
\[
w(\sigma^{\mathrm{inv}})
=
(-1)^{\#\{\text{half-twists in }C_-\}}
q^{\#\{\text{negative bands at }t=0\} -\mathrm{lk}(C_-, C_+) }
x^{\#\{\text{negative bands at }\varphi = 0\}}
w(\sigma).
\]
Plugging this in \eqref{eqn:MMR-inv} and using the formulas for $g$ and $\lambda$ given earlier, we conclude
\begin{align*}
(x^{\frac12} - x^{-\frac12}) \mathrm{MMR}_K(\hbar, x)
&= 
(-1)^{1 + 
\#\{\text{components of }C_-\}
+
\#\{\text{half-twists in }C_-\}
}
q^{g-\lambda}
x^{-\frac12 + g}
\Phi_{S^3 \setminus K}(x,q) \\
&=
(-1)^{1+\lambda}
q^{g-\lambda}
x^{-\frac12 + g}
\Phi_{S^3 \setminus K}(x,q),
\end{align*}
as desired.\enlargethispage{2\baselineskip}\footnote{Here, in the last equality, we have used the following mod $2$ identity:
\begin{align*}
\lambda &= -\mathrm{lk}(C_-, A) +\mathrm{lk}(C_-, C_+) -\mathrm{lk}(C_-, K) \\
&\equiv
(\#\{\text{components of }C_-\} + w(C_-)) +\mathrm{lk}(C_-, C_+) -\mathrm{lk}(C_-, K) \mod 2 \\
&\equiv \#\{\text{components of }C_-\} - \mathrm{lk}(C_-', - C_- -C_+ + K) \mod 2\\
&\equiv \#\{\text{components of }C_-\} + \#\{\text{half-twists in }C_-\} \mod 2,
\end{align*}
where $w(C_-)$ denotes the writhe of $C_-$, and $C_-'$ is a small horizontal push-off of $C_-$. 
} 
\qed

\bibliography{ref}
\bibliographystyle{alpha}

\end{document}